\documentclass[pdflatex,sn-mathphys-num]{sn-jnl}
\usepackage{amsmath,amssymb,amsthm,mathtools}
\usepackage{booktabs,longtable,array,enumitem}
\usepackage{graphicx,xcolor}
\hypersetup{hidelinks,bookmarksdepth=2,pdftitle={Density Elimination for Involutive Uninorm Logic: A Revised Proof and Lean Formalization},pdfauthor={S.-M. Wang},
  pdfsubject={Involutive uninorm logic, density elimination, and Lean formalization}}

\newcommand{\GIUL}{\mathsf{GIUL}}

\newcommand{\Par}{\operatorname{Par}}

\newcommand{\Occ}{\operatorname{Occ}}

\theoremstyle{thmstyleone}
\newtheorem{theorem}{Theorem}[section]
\newtheorem{lemma}[theorem]{Lemma}
\newtheorem{proposition}[theorem]{Proposition}
\newtheorem{corollary}[theorem]{Corollary}
\theoremstyle{thmstylethree}
\newtheorem{definition}[theorem]{Definition}
\newtheorem{construction}[theorem]{Construction}
\newtheorem{notation}[theorem]{Notation}
\theoremstyle{thmstyletwo}
\newtheorem{remark}[theorem]{Remark}
\numberwithin{equation}{section}
\setlist{itemsep=3pt,topsep=5pt}
\allowdisplaybreaks[2]
\begin{document}
\title[Density elimination for involutive uninorm logic]{Density Elimination for Involutive Uninorm Logic: A Revised Proof and Lean Formalization}
\author*[1]{\fnm{S.-M.} \sur{Wang}}\email{wangsanmin@hotmail.com}
\affil[1]{\orgdiv{Faculty of Science}, \orgname{Zhejiang Sci-Tech University},
  \orgaddress{\city{Hangzhou}, \postcode{310018}, \country{China}}}
\abstract{We revisit the density-elimination argument for involutive uninorm logic and give a corrected construction for its multiple-conclusion hypersequent calculus. The proof retains the derivation-grafting method and the two-stage, five-step separation procedure of the author's 2019 paper. We make component occurrences, closed labelled copies, complete current inputs, and their ancestry explicit. The revised extraction construction handles all permitted open inputs, while finite elimination of predecessor families preserves protected occurrences and excludes previously eliminated sources. An invariant maintained through both stages relates surviving occurrences to fixed historical outputs and supports the required crossing-intersection property. Terminal recovery yields the exact multiset conclusion of strong density, and every hypothesis-free proof using finitely many density inferences can be transformed into a density-free proof of the same end-hypersequent. We also give the passage to strong standard completeness in the full bounded signature. A Lean 4 development verifies strong density, density elimination, the corrected separation construction, and the completeness results in the specified presentations. The accompanying correspondence documentation identifies the mathematical statements represented by the formal proofs and records the remaining limits of the formalization.}
\maketitle

\section{Introduction}
\label{sec:introduction}

Density elimination connects the proof theory of hypersequent calculi
with standard completeness for substructural fuzzy logics. For
involutive uninorm logic (IUL), the interaction of contraction with the
multiple-conclusion calculus makes this connection particularly
delicate. Metcalfe and Montagna~\cite{MM2007} established the
proof-theoretic route from density to standard completeness for uninorm
logics. The author's earlier paper~\cite{Wang2019} proposed a
derivation-grafting construction for the IUL case.

The present paper develops that construction through explicit
corrections to its occurrence correspondences, extraction operations,
and separation argument, together with a Lean~4 formalization.
The derivation-grafting idea and its organization into two separation
stages originate in~\cite{Wang2019}. Each stage retains the operations
Delete, Update, Replace, Separation along $H_I^V$, and Put back.
The contributions here concern the definitions, local constructions,
and invariants needed to compose those operations on actual current
derivations. The underlying density and completeness results were
already addressed in~\cite{Wang2019}; the present contribution is a
corrected proof and its formal verification in the scope specified below.

The essential distinction is between equality of sequent expressions
and the history of their occurrences. A selected old occurrence may
have several current predecessors, and a closed current input may
contain background components that must survive a replacement.
Consequently, a local extraction must specify the complete input it
uses, the occurrences it consumes, and the ancestors of its output.
Copying must use a common renaming at both ends of a closed labelled
block. These conditions are carried through subsequent operations;
they cannot be inferred from equality of sources or sequent shapes.

Our syntactic result concerns the multiple-conclusion calculus
$\GIUL$. Throughout that argument we write $GL=\GIUL$. Its strong
density rule has the following exact multiset conclusion.

\begin{theorem}[Strong density]
\label{main:theorem1}
Let $n,m\geq1$, and suppose that $p$ does not occur in
$G',\Gamma_i,\Delta_i,\Pi_j,\Sigma_j$ for $1\leq i\leq n$ and
$1\leq j\leq m$. If
\[
 G_0\equiv G'\mid\{\Gamma_i,p\Rightarrow\Delta_i\}_{i=1}^n
                  \mid\{\Pi_j\Rightarrow p,\Sigma_j\}_{j=1}^m
\]
has a $\GIUL$ proof without additional hypotheses, then so does
\[
 D_0(G_0)\equiv G'\mid
       \{\Gamma_i,\Pi_j\Rightarrow\Delta_i,\Sigma_j\}_{1\leq i\leq n,\,1\leq j\leq m}.
\]
The passage is an effective finite transformation of proofs.
\end{theorem}

The proof is given in Section~\ref{sec:main}. All displayed collections
are multisets, including when distinct pairs of indices produce
identical component formulas.

The construction has three principal ingredients. First, preparation
and extraction distinguish component occurrences from their formulas.
Preparation assigns each component to an original terminal occurrence
or a contraction family, with permanent characteristic positions.
Extraction operates on complete current inputs, keeps declared cuts
fixed even when an input is unused, and records the actual used
frontier. It therefore supports substitution of the permitted open
inputs without a separate derivability assumption on a selected
background.

Second, finite elimination processes every active predecessor of a
selected occurrence. Scoped protection preserves the designated
background while the source-exclusion invariant is maintained.
The separation proof relates surviving occurrences to fixed historical
outputs after every completed return of both stages. Its crossing
intersection assertion concerns the relevant old principal occurrences.
Terminal recovery then converts the permitted decorations into the
exact conclusion of Theorem~\ref{main:theorem1}.

Third, the accompanying development in Lean~4~\cite{Lean4} represents
these constructions and proves their required composition properties.
It formalizes strong density, density elimination for hypothesis-free
proofs, and the stated densification and strong standard-completeness
results in the encoded presentations. Section~\ref{sec:formalization}
explains the representation, return invariant, theorem interfaces, and
verification evidence. It also specifies the algebraic exposition
that remains outside the current encoding. The effective proof
transformation uses certified finite proof search; no efficiency bound
or equality with the grafted proof tree is asserted.

The work belongs to the proof-theoretic study of density initiated by
Takeuti and Titani~\cite{Orig11} and developed through hypersequent
methods~\cite{MM2007,CM2008}. The algebraic passage used here draws on
density and densification results~\cite{MT2017} and involutive
completion~\cite{GFSTZ2020}. We use these results in the full bounded
IUL signature, keeping the monoid identity and dualizing element
distinct from the lattice endpoints.

After the calculus and a worked example,
Section~\ref{sec:preparation} prepares a closed labelled derivation.
Section~\ref{sec:density} establishes generalized density preservation,
and Sections~\ref{sec:extraction}--\ref{sec:multiple} construct extraction
and separation. Section~\ref{sec:main} proves strong density and density
elimination. The formalization is described in
Section~\ref{sec:formalization}, followed by conclusions in
Section~\ref{sec:remarks}. Appendix~\ref{app:semantics} supplies the
standard-completeness argument; Appendix~\ref{app:illustrations}
contains auxiliary calculations. Appendix~\ref{app:correspondence}
identifies the substantive changes from~\cite{Wang2019}.

\section{Preliminaries}
\label{sec:prelim}

In this section, we recall the basic definitions and results involved,
which are mainly from~\cite{MM2007}. Substructural fuzzy logics are based
on a countable propositional language with formulas built inductively as
usual from a set of propositional variables $\mathrm{VAR}$, binary
connectives $\odot,\to,\wedge,\vee$, and constants $\bot,\top,t,f$ with
definable connective $\neg A:=A\to f$. Throughout this paper, $GL=\GIUL$.

\begin{definition}[Sequents and hypersequents]\label{prelim:sequents-and-hypersequents}
A sequent is an ordered pair $(\Gamma,\Delta)$ of finite multisets
(possibly empty) of formulas, which we denote by $\Gamma\Rightarrow\Delta$.
$\Gamma$ and $\Delta$ are called the antecedent and succedents,
respectively, of the sequent and each formula in $\Gamma$ and $\Delta$
is called a sequent-formula. A hypersequent $G$ is a finite multiset of
the form $\Gamma_1\Rightarrow\Delta_1\mid\cdots\mid\Gamma_n\Rightarrow\Delta_n$,
where each $\Gamma_i\Rightarrow\Delta_i$ is a sequent and is called a
component of $G$ for each $1\leq i\leq n$. If $\Delta_i$ contains at most
one formula for $i=1\cdots n$, then the hypersequent is single-conclusion,
otherwise it is a multiple-conclusion~\cite{MM2007,Orig12}.
An empty sequent is one component; it is not an empty hypersequent.
\end{definition}
\begin{definition}[Occurrences and inclusion]\label{prelim:occurrences-and-inclusion}
Let $S$ be a sequent and $G=S_1\mid\cdots\mid S_m$ a hypersequent. We say
that $S\in G$ if $S$ is one of $S_1,\ldots,S_m$. In an occurrence-sensitive
construction, this notation specifies which occurrence is intended.
An occurrence inclusion $H'\hookrightarrow H$ is an injective map of
component occurrences preserving their sequents, including formula
multiplicities. When writing $H'\subseteq H$ in such a construction we
retain this map. Equality of sequent expressions does not identify
occurrences.
\end{definition}
\begin{notation}[Multisets]\label{prelim:multisets}
Let $G_1$ and $G_2$ be two hypersequents. We will assume from now on that
all set terminology refers to multisets, adopting the conventions of
writing $\Gamma,\Delta$ for the multiset union of $\Gamma$ and $\Delta$,
$A$ for the singleton multiset $\{A\}$, and $\lambda\Gamma$ for the
multiset union of $\lambda$ copies of $\Gamma$ for $\lambda\in\mathbb N$.
By $G_1\subseteq G_2$ we mean that $S\in G_2$ for all $S\in G_1$ and
the multiplicity of $S$ in $G_1$ is not more than that of $S$ in $G_2$.
We will use $G_1=G_2$, $G_1\cap G_2$, $G_1\cup G_2$, $G_1/G_2$ by
their standard meaning for multisets by default and we will declare when
we use them for sets. We sometimes write $S_1\mid\cdots\mid S_m$ and
$G\mid\underbrace{S\mid\cdots\mid S}_{n\text{ copies}}$ as
$\{S_1,\ldots,S_m\}$, $G\mid S^n$ (or $G\mid\{S\}^n$), respectively.
When portions of one fixed derivation are compared, intersections are
taken in their sets of occurrences. The notation $H\setminus H'$ then
removes the specified occurrences of $H'$. These operations do not
infer a subhypersequent from a proved hypersequent.
\end{notation}
\begin{definition}[Rules]\label{prelim:rules}
A hypersequent rule is an ordered pair consisting of a sequence of
hypersequents $G_1,\ldots,G_n$ called the premises (upper hypersequents)
of the rule, and a hypersequent $G$ called the conclusion (lower
hypersequent), written by $\dfrac{G_1\quad\cdots\quad G_n}{G}$.
If $n=0$, then the rule has no premise and is called an initial sequent.
The single-conclusion version of a rule adds the restriction that both
the premises and conclusion must be single-conclusion; otherwise the
rule is multiple-conclusion~\cite{Orig12}.
\end{definition}

\begin{definition}[The calculus $\GIUL$]\label{prelim:the-calculus}
The calculi $GUL$ and $GIUL$ consist of the single-conclusion and
multiple-conclusion versions of the following initial sequents and rules,
respectively~\cite{MM2007}. The initial sequents are
\[
 A\Rightarrow A\ (ID),\qquad
 \Gamma\Rightarrow\top,\Delta\ (\top_r),\qquad
 \Gamma,\bot\Rightarrow\Delta\ (\bot_l),\qquad
 \Rightarrow t\ (t_r),\qquad f\Rightarrow\ (f_l).
\]
Its external structural rules and communication rule are
\[
 \frac{G\mid S\mid S}{G\mid S}(EC),\qquad
 \frac{G}{G\mid S}(EW),
\]
\[
 \frac{G_1\mid\Gamma_1,\Pi_1\Rightarrow\Sigma_1,\Delta_1
       \qquad G_2\mid\Gamma_2,\Pi_2\Rightarrow\Sigma_2,\Delta_2}
 {G_1\mid G_2\mid\Gamma_1,\Gamma_2\Rightarrow\Delta_1,\Delta_2
                  \mid\Pi_1,\Pi_2\Rightarrow\Sigma_1,\Sigma_2}(COM).
\]
The unit rules are
\[
 \frac{G\mid\Gamma\Rightarrow\Delta}{G\mid\Gamma,t\Rightarrow\Delta}(t_l),
 \qquad
 \frac{G\mid\Gamma\Rightarrow\Delta}{G\mid\Gamma\Rightarrow f,\Delta}(f_r).
\]
The implication and product rules are
\[
 \frac{G_1\mid\Gamma_1\Rightarrow A,\Delta_1\qquad
       G_2\mid\Gamma_2,B\Rightarrow\Delta_2}
      {G_1\mid G_2\mid\Gamma_1,\Gamma_2,A\to B\Rightarrow\Delta_1,\Delta_2}(\to_l),
\]
\[
 \frac{G\mid\Gamma,A\Rightarrow B,\Delta}
      {G\mid\Gamma\Rightarrow A\to B,\Delta}(\to_r),
 \qquad
 \frac{G\mid\Gamma,A,B\Rightarrow\Delta}
      {G\mid\Gamma,A\odot B\Rightarrow\Delta}(\odot_l),
\]
\[
 \frac{G_1\mid\Gamma_1\Rightarrow A,\Delta_1\qquad
       G_2\mid\Gamma_2\Rightarrow B,\Delta_2}
      {G_1\mid G_2\mid\Gamma_1,\Gamma_2\Rightarrow A\odot B,\Delta_1,\Delta_2}(\odot_r).
\]
For $k\in\{1,2\}$, the lattice rules are
\[
 \frac{G\mid\Gamma,A_k\Rightarrow\Delta}
      {G\mid\Gamma,A_1\wedge A_2\Rightarrow\Delta}(\wedge_{lk}),
 \qquad
 \frac{G\mid\Gamma\Rightarrow A_k,\Delta}
      {G\mid\Gamma\Rightarrow A_1\vee A_2,\Delta}(\vee_{rk}),
\]
\[
 \frac{G_1\mid\Gamma\Rightarrow A,\Delta\qquad
       G_2\mid\Gamma\Rightarrow B,\Delta}
      {G_1\mid G_2\mid\Gamma\Rightarrow A\wedge B,\Delta}(\wedge_r),
\]
\[
 \frac{G_1\mid\Gamma,A\Rightarrow\Delta\qquad
       G_2\mid\Gamma,B\Rightarrow\Delta}
      {G_1\mid G_2\mid\Gamma,A\vee B\Rightarrow\Delta}(\vee_l).
\]
Finally, cut is
\[
 \frac{G_1\mid\Gamma_1,A\Rightarrow\Delta_1\qquad
       G_2\mid\Gamma_2\Rightarrow A,\Delta_2}
      {G_1\mid G_2\mid\Gamma_1,\Gamma_2\Rightarrow\Delta_1,\Delta_2}(CUT).
\]
\end{definition}

\begin{definition}[Weakening extensions]\label{prelim:weakening-extensions}
$GMTL$ and $GIMTL$ are $GUL$ and $GIUL$ plus the single-conclusion and
multiple-conclusion versions, respectively, of~\cite{MM2007}:
\[
 \frac{G\mid\Gamma\Rightarrow\Delta}
      {G\mid\Gamma,A\Rightarrow\Delta}(WL),\qquad
 \frac{G\mid\Gamma\Rightarrow\Delta}
      {G\mid\Gamma\Rightarrow A,\Delta}(WR).
\]
\end{definition}
The proofs below concern $GIUL$, whose rules do not include $WL$ or $WR$.

\begin{definition}[Focus and principal occurrences]\label{prelim:focus-and-principal-occurrences}
Write $(I)$ for a rule in
\[
 \{t_l,f_r,\to_r,\odot_l,\wedge_{l1},\wedge_{l2},\vee_{r1},\vee_{r2}\},
\]
and $(II)$ for a rule in $\{\to_l,\odot_r,\wedge_r,\vee_l,COM\}$.
By
\[
 \frac{G'\mid S'\qquad G''\mid S''}{G'\mid G''\mid H'}(II),
 \qquad
 \frac{G'\mid S'}{G'\mid H'}(I),
\]
we denote an instance of a two-premise rule $(II)$ or one-premise rule
$(I)$ of $GL$, where $S'$ and $S''$ are its focus sequents and $H'$ is
its principal sequent or hypersequent. All other occurrences are
background. In particular, $COM$ has two principal components. A rule
instance records which occurrence of each repeated formula is
transmitted to each conclusion occurrence. The generalized lattice rules
introduced in Definition~\ref{prep:generalized-lattice-rules} also have two principal components.
\end{definition}

\begin{definition}[The density extension]\label{prelim:the-density-extension}
$GL^D$ is $GL$ extended with the following density rule~\cite{MM2007}:
\[
 \frac{G\mid\Gamma_1,p\Rightarrow\Delta_1\mid\Gamma_2\Rightarrow p,\Delta_2}
      {G\mid\Gamma_1,\Gamma_2\Rightarrow\Delta_1,\Delta_2}(D),
\]
where $p$ does not occur in $G,\Gamma_1,\Gamma_2,\Delta_1$ or $\Delta_2$.
\end{definition}

\begin{definition}[Derivations]\label{prelim:derivations}
A derivation $\tau$ of a hypersequent $G$ from hypersequents
$G_1,\ldots,G_n$ in a hypersequent calculus $GL$ is a labeled tree with
the root labeled by $G$, leaves labeled initial sequents or some
$G_1,\ldots,G_n$, and for each node labeled $G'_0$ with parent nodes
labeled $G'_1,\ldots,G'_m$ (where possibly $m=0$),
$\dfrac{G'_1\quad\cdots\quad G'_m}{G'_0}$ is an instance of a rule
of $GL$~\cite{Orig12}. All derivations considered here are finite.
A proof has no hypothesis leaves. A repeated hypothesis may be used at
several leaves; in a labelled derivation each such use is a complete
fresh copy.
\end{definition}
\begin{notation}[Proof trees and their order]\label{prelim:proof-trees-and-their-order}
\begin{enumerate}[label=\textup{(\roman*)}]
\item \[\frac{G_1\quad\cdots\quad G_n}{G_0}\langle\tau\rangle\]
denotes that $\tau$ is a derivation of $G_0$ from $G_1,\ldots,G_n$.
\item Let $H$ be a hypersequent. $H\in\tau$ denotes that $H$ is a node
of $\tau$. We call $H$ a leaf hypersequent if $H$ is a leaf of $\tau$,
the root hypersequent if it is the root of $\tau$.
$\dfrac{G'_1\quad\cdots\quad G'_m}{G'_0}\in\tau$ denotes that
$G'_0\in\tau$ and its parent nodes are $G'_1,\ldots,G'_m$.
\item Let $H\in\tau$ then $\tau(H)$ denotes the subtree of $\tau$
rooted at $H$.
\item $\tau$ determines a partial order $\leq_\tau$ with the root as
the least element. $H_1\parallel H_2$ denotes $H_1\not\leq_\tau H_2$
and $H_2\not\leq_\tau H_1$ for any $H_1,H_2\in\tau$.
By $H_1=_\tau H_2$ we mean that $H_1$ is the same node as $H_2$ in
$\tau$. We sometimes write $\leq_\tau$ as $\leq$.
\item An inference of the form
$\dfrac{G'\mid S^n}{G'\mid S}\in\tau$ is called the full external
contraction and denoted by $(EC^*)$, if $n\geq2$, $G'\mid S^n$ is not
a lower hypersequent of an application of $(EC)$ whose contraction
sequent is $S$, and $G'\mid S$ not an upper one in $\tau$.
\end{enumerate}
Formula-equal nodes are distinguished by their positions. A full
external contraction is a finite sequence of ordinary contractions;
it is not an additional primitive rule.
\end{notation}

\begin{definition}[Threads]\label{prelim:threads}
Let $\tau$ be a derivation of $G$ and $H\in\tau$. The thread
$\operatorname{Th}_\tau(H)$ of $\tau$ at $H$ is a sequence
$H_0,\ldots,H_n$ of node hypersequents of $\tau$ such that $H_0=_\tau H$,
$H_n=_\tau G$,
\[
 \frac{H_k}{H_{k+1}}\in\tau
 \quad\text{or there exists }G'\in\tau\text{ such that}\quad
 \frac{H_k\quad G'}{H_{k+1}}\in\tau
 \quad\text{or}\quad
 \frac{G'\quad H_k}{H_{k+1}}\in\tau
\]
for all $0\leq k\leq n-1$.
\end{definition}
\begin{proposition}[Tree order]\label{prelim:tree-order}
Let $H_1,H_2,H_3\in\tau$. Then
\begin{enumerate}[label=\textup{(\roman*)}]
\item $H_1\leq H_2$ if and only if $H_1\in\operatorname{Th}_\tau(H_2)$;
\item $H_1\parallel H_2$ and $H_1\leq H_3$ imply $H_2\parallel H_3$;
\item $H_1\leq H_3$ and $H_2\leq H_3$ imply $H_1\not\parallel H_2$.
\end{enumerate}
\end{proposition}
\begin{proof}
The nodes on the unique path from $H_3$ to the root are linearly
ordered. This gives (i) and (iii). If $H_2$ and $H_3$ were comparable
in (ii), transitivity or (iii) would make $H_1$ and $H_2$ comparable.
\end{proof}
Focus positions on different premise edges of a binary inference are
distinct. Identity positions may be inserted to record those edges.

\begin{definition}[Position names]\label{prelim:position-names}
Let $H\in\tau$ and $\operatorname{Th}(H)=(H_0,\ldots,H_n)$.
Let $b_n:=1$ and, for $0\leq k<n$, let $b_k:=1$ when
$\dfrac{G'\quad H_k}{H_{k+1}}\in\tau$, and $b_k:=0$ when
$\dfrac{H_k}{H_{k+1}}\in\tau$ or
$\dfrac{H_k\quad G'}{H_{k+1}}\in\tau$.
Then $P(H):=\sum_{k=0}^n2^kb_k$ is the position of $H$ in $\tau$.
Equivalently, one can use the finite address from the root, with distinct
symbols for the two premise edges of a binary inference and a fixed
symbol for a unary premise edge. In later complete copies, append a
fresh copy index to the address. Comparisons $\leq$ always refer to
positions in the fixed original tree; no order of arbitrary copy indices
is intended.
\end{definition}

\begin{definition}[Theorem admissibility]\label{prelim:theorem-admissibility}
A rule is theorem-admissible when proofs of its premises without
undischarged hypotheses yield a proof of its conclusion without
undischarged hypotheses. This is the meaning of admissibility in the
strong density theorem. Relative derivations used in the intervening
constructions retain their expressly indicated hypotheses.
\end{definition}
\begin{lemma}[Ordinary cut elimination]\label{prelim:cut}
Cut-elimination holds for $GL$, i.e., proofs using $(CUT)$ can be
transformed syntactically into proofs not using $(CUT)$.
\end{lemma}
This is the established cut-elimination theorem of~\cite{MM2007}.
Here a proof has no additional hypersequent hypotheses, as in
Definition~\ref{prelim:derivations}. Relative derivations below keep all their indicated
hypotheses and are constructed directly.

\section{A worked example}
\label{sec:example}

In this section, we present an example to illustrate the proof of the main
theorem. Let
\[
 G_0=(\Rightarrow p,B)\mid(B\Rightarrow p,\neg A\odot\neg A)
       \mid(p\Rightarrow C)\mid(C,p\Rightarrow A\odot A).
\]
Its strong-density target is
\begin{align*}
 D_0(G_0)={}&(\Rightarrow C,B)
 \mid(B\Rightarrow C,\neg A\odot\neg A)\\
 &\mid(C\Rightarrow A\odot A,B)
 \mid(C,B\Rightarrow A\odot A,\neg A\odot\neg A).
\end{align*}
The antecedent $G_0$ has a cut-free proof. To see this, first derive
$A\Rightarrow p\mid p\Rightarrow A$ by $COM$ on $A\Rightarrow A$
and $p\Rightarrow p$. Two complete copies give
\[
 \frac{A\Rightarrow p\mid p\Rightarrow A
       \qquad A\Rightarrow p\mid p\Rightarrow A}
      {A\Rightarrow p\mid A\Rightarrow p
                         \mid p,p\Rightarrow A\odot A}(\odot_r).
\]
Contract the two occurrences of $A\Rightarrow p$ and apply $f_r$ followed
by $\to_r$ to their survivor. This derives
$K:=\Rightarrow p,\neg A\mid p,p\Rightarrow A\odot A$.
Use two complete copies of this derivation in
\[
 \frac{\Rightarrow p,\neg A\mid p,p\Rightarrow A\odot A
       \qquad\Rightarrow p,\neg A\mid p,p\Rightarrow A\odot A}
      {\Rightarrow p,p,\neg A\odot\neg A
       \mid p,p\Rightarrow A\odot A
       \mid p,p\Rightarrow A\odot A}(\odot_r).
\]
Contract the two identical product-succedent components. Communication
of $\Rightarrow p,p,\neg A\odot\neg A$ with $B\Rightarrow B$ gives
$\Rightarrow p,B\mid B\Rightarrow p,\neg A\odot\neg A$.
Communication of the remaining $p,p\Rightarrow A\odot A$ with
$C\Rightarrow C$ gives $p\Rightarrow C\mid C,p\Rightarrow A\odot A$.
The complete conclusion is $G_0$.

A transformation of a complete labelled hypersequent proof must preserve
the two occurrences carrying each label, and every contraction must use
one common renaming on both sides. Section~\ref{sec:density} constructs
such a density transformation.

A smaller example exhibits the occurrence information needed in
preprocessing. For this example put $A=\top\wedge\top$ and $B=A\odot t$. The following rules give an
actual cut-free proof:
\[
 \frac{p\Rightarrow p\qquad\Rightarrow\top}
      {p\Rightarrow\top\mid\Rightarrow p}(COM),
 \qquad
 \frac{p\Rightarrow\top\mid\Rightarrow p\qquad p\Rightarrow\top}
      {p\Rightarrow A\mid\Rightarrow p}(\wedge_r),
\]
\[
 \frac{p\Rightarrow A\mid\Rightarrow p\qquad\Rightarrow t}
      {p\Rightarrow B\mid\Rightarrow p}(\odot_r).
\]
Here the separate premise $p\Rightarrow\top$ is a bound initial sequent.
Generalize the lattice inference by Lemma~\ref{prep:lattice}. At its
following contraction, choose the component from this bound initial
sequent as the active representative and retain the component from
$p\Rightarrow p$ as background. Their common future focus is the
premise of the last product rule. After replacing the characteristic
thread from the bound initial sequent and labelling the identity pair,
that premise and the prepared root are
\[
 (\top\Rightarrow A)_{\rm act}\mid(p_a\Rightarrow A)_{\rm fr}
       \mid\Rightarrow p_a,
 \qquad
 G\mid G^*=(\top\Rightarrow B)\mid\Rightarrow p_a
                         \mid(p_a\Rightarrow A)_{\rm fr}.
\]
The words active and frozen indicate designated occurrences, not new
inference rules. Section~\ref{sec:preparation} supplies their general
construction.

Using the frozen occurrence as the focus of the same product-right
continuation gives the legal inference on the complete current root
\[
 \frac{\top\Rightarrow B\mid\Rightarrow p_a\mid p_a\Rightarrow A
                      \qquad\Rightarrow t}
      {\top\Rightarrow B\mid\Rightarrow p_a\mid p_a\Rightarrow B}
                  (\odot_r).
\]
The occurrence $p_a\Rightarrow B$ is not a label-renamed component of
the fixed prepared root: renaming changes neither $\top$ into $p_a$
nor $A$ into $B$. It is, however, a permitted decoration of the original
terminal sequent $p\Rightarrow B$. Its preserved property is therefore membership in the decorated family
of Definition~\ref{prep:interfaces}.

For this small example the only nonterminal family has already disappeared
after the displayed extraction. The live pair has density image
$\Rightarrow B$, while the inactive terminal component
$\top\Rightarrow B$ remains unchanged. Hence the generalized density
image is
\[
                       (\top\Rightarrow B)\mid(\Rightarrow B).
\]
The exact strong-density target is $\Rightarrow B$. It follows by the
explicit restoration
\[
 \frac{\top\Rightarrow B\mid\Rightarrow B
                         \qquad\overline{\Rightarrow\top}^{(\top_r)}}
      {\Rightarrow B\mid\Rightarrow B}(CUT),
 \qquad
 \frac{\Rightarrow B\mid\Rightarrow B}{\Rightarrow B}(EC).
\]
The example exhibits both permitted terminal decorations and exact
restoration after density. Sections~\ref{sec:onebranch} and~\ref{sec:multiple}
give the finite treatment of all current copies and the two-stage
construction for arbitrary finite sets of branches.

\section{Preparation of labelled derivations}
\label{sec:preparation}\label{prep:section}

Let $\tau$ be a cut-free proof, supplied by Lemma~\ref{prelim:cut}, of
\begin{equation}\label{prep:original-root}
 G_0=G'\mid\{\Gamma_i,p\Rightarrow\Delta_i\}_{i=1}^{n}
       \mid\{\Pi_j\Rightarrow p,\Sigma_j\}_{j=1}^{m},
       \qquad n,m\geq1,
\end{equation}
where $p$ is absent from all ordinary contexts. The subformula property
makes every occurrence of $p$ a bare sequent formula. It is never a logical
principal formula. We construct a proof $\tau^*$ of $G\mid G^*$, recording the original
occurrence to which every component belongs.

Preprocessing proceeds in the following order:
\[
 \tau\ \longmapsto\ \tau^-\ \longmapsto\ \tau^1
 \ \longmapsto\ \tau^2\ \longmapsto\ \tau^4
 \ \longmapsto\ \tau^*.
\]
The first arrow removes external weakening while ordinary lattice rules
and contraction remain. The next arrows are the operations of
generalizing lattice rules, inserting the contracted sequents, replacing
characteristic occurrences from bound initials, and assigning labels.
Set $\tau^3:=\tau^2$; no further removal of external weakening is needed.

\subsection{Removal of external weakening}

\begin{lemma}[Prior removal of external weakening]
\label{prep:prune}
A finite cut-free $GIUL$ proof of a nonempty hypersequent $H$ can be
transformed into a proof $\tau^-$ of a nonempty $H^-$, without $CUT$ or
$EW$, together with an occurrence inclusion $H^-\hookrightarrow H$.
Ordinary $EC$, $\wedge_r$ and $\vee_l$ are retained at this point.
\end{lemma}
\begin{proof}
Induct on the proof height, specifying the occurrence inclusion at each
returned root. An initial sequent is retained. At an $EW$ inference
$K/(K\mid S)$, return the induction proof for $K$ and compose its inclusion
with $K\hookrightarrow K\mid S$.

At a unary logical inference, replay it when its focus survives the
induction. If the focus does not survive, the entire returned root is
old external background; retain that whole proof and its background
inclusion into the old conclusion.

At a binary logical inference, first transform both complete premise
proofs. If both old foci survive, replay the rule. If a focus is absent
on one side, retain that side's entire returned proof and discard the
competing proof. Its root consists of old background occurrences and
therefore embeds into the conclusion. If both foci are absent, either
whole proof may be retained. For the ordinary lattice rules the retained
foci still have their original internal contexts, so a replay satisfies
the required shared-context equality. We have not inferred a component
projection from a proved hypersequent.

At $B\mid S_1\mid S_2\,/\,B\mid S$, fix the old matchings of both
contraction operands to the survivor. If both operands survive, contract
them. If exactly one survives, omit $EC$ and map that occurrence to $S$.
If neither survives, retain the returned background. Other formula-equal
occurrences do not enter this case distinction.

Each root remains nonempty: a retained rule has a nonempty principal
conclusion, while an omitted rule leaves a whole nonempty induction
root. All returned embeddings preserve multiplicities. The induction
adds neither cut nor weakening.
\end{proof}
Apply the lemma to the given proof and write its root as
$G_0^-\hookrightarrow G_0$. The final restoration will refer to $G_0$;
we do not assume that both kinds of characteristic terminal have survived
this pruning.

\subsection{Generalizing the lattice rules}

\begin{lemma}[Generalized lattice inferences]\label{prep:lattice}
The following rules are derivable in $GIUL$, with independent internal
contexts and arbitrary complete external backgrounds:
\[
 \frac{G_1\mid\Gamma_1\Rightarrow A,\Delta_1
        \qquad G_2\mid\Gamma_2\Rightarrow B,\Delta_2}
      {G_1\mid G_2\mid\Gamma_1\Rightarrow A\wedge B,\Delta_1
                    \mid\Gamma_2\Rightarrow A\wedge B,\Delta_2},
\]
\[
 \frac{G_1\mid\Gamma_1,A\Rightarrow\Delta_1
        \qquad G_2\mid\Gamma_2,B\Rightarrow\Delta_2}
      {G_1\mid G_2\mid\Gamma_1,A\vee B\Rightarrow\Delta_1
                    \mid\Gamma_2,A\vee B\Rightarrow\Delta_2}.
\]
\end{lemma}
\begin{proof}
Communication on $A\Rightarrow A$ and $B\Rightarrow B$ gives
$A\Rightarrow B\mid B\Rightarrow A$. Using fresh identity premises,
two ordinary $\wedge_r$ inferences give
$A\Rightarrow A\wedge B\mid B\Rightarrow A\wedge B$.
Cut the two given complete premises into its $A$ and $B$ antecedents.
This gives the first displayed rule, using each given premise once.
Dually, two ordinary $\vee_l$ inferences on the crossing identities and
fresh identities give
$A\vee B\Rightarrow A\mid A\vee B\Rightarrow B$.
Cut its two succedents against the given premises to obtain the second
rule. Every given external background is transmitted unchanged.
\end{proof}
\begin{definition}[Generalized lattice rules]\label{prep:generalized-lattice-rules}
The two displayed rules, denoted by $(\wedge_{rw})$ and $(\vee_{lw})$,
are called the generalized $(\wedge_r)$ and $(\vee_l)$ rules, respectively.
They are treated as primitive in the auxiliary proof presentation.
Thus absence of a primitive $CUT$ below does not assert that expansion
of every generalized-rule derivation is cut-free.
\end{definition}

In $\tau^-$ replace each ordinary lattice inference by its generalized
version followed by contraction of the two equal principal components.
For example,
\[
 \frac{G_1\mid\Gamma\Rightarrow A,\Delta\qquad
       G_2\mid\Gamma\Rightarrow B,\Delta}
      {G_1\mid G_2\mid\Gamma\Rightarrow A\wedge B,\Delta
                   \mid\Gamma\Rightarrow A\wedge B,\Delta}(\wedge_{rw}),
\]
followed by $EC$, replaces $\wedge_r$. The resulting $\tau^1$ has root
$G_0^-$. It has no $EW$ or primitive $CUT$.

\begin{definition}[Identity boundaries]\label{prep:identity-boundaries}
We sometimes may regard $\dfrac{G'}{G'}$ as a structural rule of $GL$
and denote it by $(ID_\Omega)$ for convenience.
The focus sequent for $(ID_\Omega)$ is undefined. Here it marks a boundary at an unchanged complete
hypersequent and adds no object-level inference.
\end{definition}

\subsection{Sequent insertion with a fixed family correspondence}

Determine the future focus of each contraction family before unfolding
any contraction. The resulting assignment will be preserved when a later
contraction chooses a different active representative.
\begin{definition}[Endpoints of contraction families]
\label{prep:threads}
Give every component occurrence of $\tau^1$ an identifier. Connect a
background occurrence to its corresponding occurrence in the conclusion.
At $EC$, connect both designated operands to the survivor, using the
fixed formula-occurrence matchings. Stop a thread at the premise focus
of any non-contraction inference, and also at every occurrence of the
root $G_0^-$. Each principal conclusion begins a new thread.

For a contraction occurrence $c$ in $\tau^1$, let $\varepsilon(c)$ be the
unique endpoint reached from its survivor by these connections. Partition
contractions by equality of $\varepsilon(c)$. A class with a non-root
focus endpoint is a source family. A class whose endpoint is an occurrence
of $G_0^-$ is terminal, with that specified original-root occurrence.
\end{definition}
The successor of every nonendpoint occurrence is unique and the tree is
finite, so $\varepsilon$ is defined for every contraction. Threads may
merge, but do not branch toward the root. They preserve the sequent and
the position and side of every bare $p$. Several contractions can therefore
belong to one source family. A source family is allowed to have no $p$.

\begin{lemma}[Sequent insertion with active representatives]
\label{prep:unfold}
There is a finite proof $\tau^2$ with no primitive $CUT$, $EW$ or $EC$.
At each old node of $\tau^1$, an occurrence inclusion into its rebuilt
node specifies one active representative of each old component. Every
additional component is frozen background and retains the endpoint of
its contraction family. At the new root, every component is either an
active representative of $G_0^-$ or a frozen component with its assigned
source or terminal endpoint.
\end{lemma}
\begin{proof}
Rebuild from the leaves. At a non-contraction inference, apply the old
rule to the designated active foci. Carry all active background and all
previously frozen components; designate the new principal occurrences
as representatives of the old principal conclusion. The generalized
lattice rules have separate internal contexts, so this operation never
requires equality between independently changed premise contexts.

At an $EC$ boundary the two designated operands have different active
representatives. Choose one for the old survivor and freeze the other.
Carry every earlier frozen component. The complete rebuilt hypersequent
is unchanged across this boundary; it is marked by $ID_\Omega$.
For a multiple contraction repeat this binary operation finitely often.

If a later contraction chooses a different active representative, an
earlier frozen occurrence still has its already determined endpoint
$\varepsilon(c)$. It is not declared terminal merely because its new
background path never becomes a focus. When that endpoint is a non-root
focus, it has an active representative at the prescribed position.
When it is a root occurrence, it retains its map into $G_0^-$. These two
possibilities are exhaustive. The construction uses finitely many old
nodes and introduces none of the three excluded rules.
\end{proof}
\begin{definition}[Sequent-inserting operation]\label{prep:sequent-inserting-operation}
The manipulation described in Lemma~\ref{prep:unfold} is called a sequent-inserting
operation. It carries the contracted copies downward with designated
active representatives and the fixed endpoint map.
\end{definition}

The following construction takes an expressly supplied hypothesis.
It constructs a relative derivation; it does not infer an arbitrary
subhypersequent from a proved node.
\begin{construction}[Pruning an original suffix]\label{prep:pruning-template}
Let $H$ be a node of the contraction-free $\tau^2$ and let $H'$ be a
nonempty specified submultiset of its occurrences. Put
$\langle H\rangle_{H:H'}=H'$ and start with the hypothesis $H'$.
Along the original thread from $H$ to the root, proceed as follows.
If the original focus is retained, apply its old unary rule, or its old
binary rule together with the whole original proof of the other premise.
If the focus is absent, retain the whole current derivation as passive
background, using $ID_\Omega$ as a marker. The resulting original
occurrence submultisets are denoted $\langle H_k\rangle_{H:H'}$.
\end{construction}
There is no $EW$ case in $\tau^2$. The removal of $EW$ has already been
carried out by the proof-height induction of Lemma~\ref{prep:prune}.

\begin{lemma}[Occurrence inclusion along the suffix]\label{prep:pruning}
For Construction~\ref{prep:pruning-template},
$\langle H_k\rangle_{H:H'}\hookrightarrow H_k$ at every position and
there is an auxiliary derivation from $H'$ to
$\langle H_k\rangle_{H:H'}$ with no contraction or weakening.
\end{lemma}
\begin{proof}
At the starting node this is the given inclusion. If a unary focus is
retained, removing that focus leaves only old external background and
replaying the rule supplies precisely its old principal conclusion.
If it is absent, the entire current submultiset embeds through the
background correspondence. At a binary inference with retained focus,
combine with the complete other original premise, whose occurrences are
disjoint; the old inference again gives a submultiset of the conclusion.
With absent focus, retain the whole passive derivation. These alternatives
establish both the inclusion and the actual rule instance by induction
along the finite thread.
\end{proof}
\begin{definition}[Derivation pruning]\label{prep:derivation-pruning}
The manipulation described in Construction~\ref{prep:pruning-template} is called a
derivation-pruning operation.
\end{definition}
\begin{notation}[The resulting relative derivation]\label{prep:the-resulting-relative-derivation}
Write $G^2_{H:H'}$ for its final root and $\tau^2_{H:H'}$ for its derivation
from $H'$. A selected $H'$ need not be closed. Accordingly this relative
construction alone need not be a derivation of the restricted labelled
system defined below. Section~\ref{sec:extraction} supplies the separate
instantiation argument for complete closed current inputs.
\end{notation}

Set $\tau^3:=\tau^2$. Every frozen family therefore retains its
designated active representative at the assigned endpoint.

\subsection{Eigenvariable replacement}

Mark every bare $p$-position in $\tau^3$ before replacing any such formula.
The position remembers its side and its correspondence to other
occurrences of the same sequent along a family thread. It remains marked
when its value becomes a constant; an ordinary occurrence of $\top$ or
$\bot$ is not thereby a marked position.

Every characteristic formula occurrence in $\tau^3$ has a unique
side-preserving successor, since contractions have been unfolded and the
generalized lattice rules keep the two contexts separate. If its thread
starts in the context of a bound initial sequent, replace that whole
thread by $\top$ on the left, or $\bot$ on the right. The distinguished
bound formula making the initial sequent valid is unchanged. Every later
rule transports the modified formula as context, so each rule remains
legal. Denote the resulting proof by $\tau^4$.
\begin{definition}[Eigenvariable-replacing operation]\label{prep:eigenvariable-replacing-operation}
The preceding side-sensitive replacement is the eigenvariable-replacing
operation. Its component forms remain
$\sigma_l(\Gamma,p\Rightarrow\Delta)=\Gamma,\top\Rightarrow\Delta$
and
$\sigma_r(\Gamma\Rightarrow p,\Delta)=\Gamma\Rightarrow\bot,\Delta$,
acting on specified formula occurrences and all of their successors.
\end{definition}
Replacement changes the value of a marked position and preserves the
source or terminal family of its component.

\subsection{Eigenvariable labelling and the prepared root}

Every remaining characteristic thread starts in an identity
$p\Rightarrow p$. Choose a different index $a$ for every such identity
and propagate $p_a$ along both of its threads. Denote the result by
$\tau^*$. At unary rules the indices are transmitted unchanged; at binary
rules they are distributed according to the specified occurrence maps
of the rule. Different complete premise subtrees have disjoint sets of
identity leaves and therefore disjoint labels.
\begin{definition}[Eigenvariable-labelling operation]\label{prep:eigenvariable-labelling-operation}
This propagation of one common index from each characteristic identity
is the eigenvariable-labelling operation. The symbols $p_a$ are annotations
of occurrences of $p$, not distinct propositional variables of the object
calculus. Erasure removes the indices.
\end{definition}

\begin{notation}[Terminal components and source families]
\label{prep:sources}
Write the root of $\tau^*$ as $G\mid G^*$. Here $G$ consists of all
occurrences assigned to terminal endpoints, including frozen copies with
root endpoints. $G^*$ consists of the other frozen occurrences.

Reindex the distinct non-root endpoints of $\varepsilon$ as
$\mathcal N=\{H_1^c,\ldots,H_N^c\}$. At $H_i^c$ write $S_{i1}^c$ for
its designated active focus and $S_{iu}^c$ for its frozen family members.
Thus $H_i^c$ denotes the common future focus of a contraction family,
fixed before unfolding.
If two old contractions have the same endpoint under $\varepsilon$,
they receive one family index. If their endpoint lies in $G_0^-$, they
are assigned to $G$, not to $\mathcal N$.
\end{notation}
All comparisons between $H_i^c$ use their positions in the one fixed
prepared tree. The old contraction boundaries can be retained as identity
positions, and distinct premise edges are separated when necessary.
No identification of different tree nodes is performed. If a frozen
occurrence $S_{iu}^c$ is introduced at the old contraction boundary
$b(S_{iu}^c)$, its thread runs downward to $H_i^c$; hence
\begin{equation}\label{prep:freeze-order}
                         H_i^c\leq b(S_{iu}^c).
\end{equation}
Every such frozen occurrence remains passive below its insertion point.
This assertion concerns newly supplied occurrences of $\tau^*$; arbitrary
current input backgrounds are not assigned fictitious insertion histories.

Members of a family retain their marked positions and ordinary formulas.
At a marked position different members may have different live-label or
constant values.
\begin{definition}[Permitted decorated sequents]
\label{prep:interfaces}
The type of $S_{iu}^c$ consists of its family index $i$, its noncharacteristic
formulas, and the position and side of every originally marked $p$.
A terminal type instead records a specified occurrence of $G_0$ and its
marked positions. A permitted decoration fills each marked left position
with $p_a$ or $\top$, and each marked right position with $p_a$ or $\bot$;
all unmarked formulas remain fixed.

Let $\mathcal E(G\mid G^*)$ consist of finite nonempty hypersequents of
these types with arbitrary finite multiplicities and permitted
decorations, in which each live label occurs exactly once on the left
and exactly once on the right. Each component retains its type record.
We may write $F\subseteq_d G\mid G^*$ for
$F\in\mathcal E(G\mid G^*)$. This relation permits changes between live
and constant values at the marked positions; it does not assert literal
multiset inclusion.
\end{definition}
The notation describes the complete roots and premises of later
elimination derivations. It does not require every intermediate logical
principal sequent to have a root or source type. A source with all its
marked positions filled by constants remains a source of type $i$.
It is not made terminal by the disappearance of its live labels.

\begin{definition}[Restricted labelled calculus]
\label{calc:strict-class}
A derivation in $GL_\Omega$ is a finite derivation in the generalized
auxiliary presentation subject to these requirements.
\begin{enumerate}[label=(\roman*)]
\item Characteristic occurrences are bare context formulas and never
logical principal formulas. The only initial sequent containing them is
$p_a\Rightarrow p_a$; contexts of bound initial sequents have no such
occurrences.
\item In each node, a label appears at most once on each side. Write
$v_l(H),v_r(H)$ for the sets of left and right indices. Each node and
each additional hypothesis is closed: $v_l(H)=v_r(H)$.
\item The complete premises of every binary rule have disjoint label
sets. Generalized $\wedge_{rw},\vee_{lw}$ replace ordinary two-premise
lattice rules. Primitive $CUT$ and $EW$ are forbidden.
\item Every actual contraction is
\[
                  \frac{B\mid U\mid\sigma(U)}{B\mid U}(EC_\Omega),
\]
where $U$ and $\sigma(U)$ are nonempty, closed, disjoint complete
subhypersequents and $\sigma$ is one bijection on their label sets,
applied simultaneously to left and right occurrences. It preserves
all ordinary formulas and component multiplicities. The component
correspondence is part of the specified contraction.
\end{enumerate}
\end{definition}
On erasing the labels, the contraction in clause (iv) expands into
ordinary componentwise contractions. Its density
image will be justified in Section~\ref{sec:density}. No assertion that
the conclusion is fully contracted is imposed. An $ID_\Omega$ boundary
is allowed wherever no suitable contraction is used.

\begin{definition}[Protected occurrences and preserved correspondences]
\label{prep:protection}
A protected submultiset $P$ of a complete current hypersequent is a set of
specified component occurrences, each carrying the index of the
construction which protects it. It need not itself be closed. A later
construction carries those occurrences as background and may copy or
omit a whole input containing them, but does not use them as its selected
foci. A copy retains every inherited protection index. On completion a
construction removes only its own temporary indices, never an inherited
one. Historical indices of a completed construction are not active
protection for a new invocation.

Write $GL_\Omega^+$ when, in addition, every actual contraction
correspondence preserves the source or terminal types, the marked
formula positions, all currently inherited protection indices, and any
already specified correspondence with occurrences of an earlier
derivation. All contractions introduced below are between untouched
complete copies, so these additional correspondences are supplied by
copying. Equality of the displayed formulas alone would not supply them.
\end{definition}
These decorations of derivations impose conditions on their subsequent
use; they do not change the object-level rule. Protection begins at the
current complete hypothesis and does not retroactively constrain its
already supplied prefix proof. Every fresh complete proof copy renames
all labels in the proof, including labels absent from its root.

\begin{lemma}[The prepared proof]
\label{prep:prepared}\label{prep:closed}\label{prep:terminal}
The preceding construction yields a finite proof $\tau^*$ of the nonempty
closed hypersequent $G\mid G^*$ in $GL_\Omega$, containing no external
contraction. It has the following further properties.
\begin{enumerate}[label=(\roman*)]
\item Unary inferences preserve the complete label set; binary inferences
form its disjoint union from the two complete premises. Each label is
unique on each side. If a node contains label $a$, it lies below the
unique initial sequent $p_a\Rightarrow p_a$. Incomparable nodes have
disjoint label sets.
\item Every root component has either a specified original terminal
occurrence or a source index $i\in\{1,\ldots,N\}$. Its ordinary formulas
and marked positions agree with that type. Every newly frozen source
occurrence satisfies~\eqref{prep:freeze-order}.
\item Every terminal type has at most one marked position. Its permitted
forms are
\[
 S\in G',\quad \Gamma_i,p_a\Rightarrow\Delta_i,\quad
 \Gamma_i,\top\Rightarrow\Delta_i,\quad
 \Pi_j\Rightarrow p_a,\Sigma_j,\quad
 \Pi_j\Rightarrow\bot,\Sigma_j.
\]
\end{enumerate}
\end{lemma}
\begin{proof}
At a characteristic identity both endpoints have the same fresh label;
all other initial sequents have no labels after eigenvariable replacement. Each live
characteristic occurrence has one side-preserving successor and is
neither duplicated nor deleted. Thus the two endpoints of an identity
occur together at every subsequent node containing its leaf subtree.
Different binary premise subtrees have different such leaves, proving
closure, uniqueness and disjointness by induction. If two incomparable
nodes shared a label, both would lie below its identity leaf and would
be comparable, a contradiction.

Lemma~\ref{prep:unfold} classifies all components of the unfolded root. The active
root representatives map through $G_0^-\hookrightarrow G_0$. Frozen
root-ending classes retain that same root type; the remaining frozen
classes have exactly the source endpoints already enumerated. Side-
sensitive replacement and labelling change the values of marked
positions, not the unmarked formulas or the endpoint assignments.
Every component of the original strong-density premise
\eqref{prep:original-root} has at most one such position. This proves
the stated terminal forms and bound. The order inequality for a source
follows from its preassigned endpoint thread. The absence of $CUT$, $EW$
and $EC$ follows from the individual construction steps, so all conditions
of $GL_\Omega$ hold, its contraction condition being vacuous.
\end{proof}
For later counting, make a graph with component occurrences as vertices
and paired live labels as edges, allowing loops. A terminal vertex has
degree at most one, because its bound concerns the original marked
positions, not merely its current number of live labels. This bound is
preserved under every permitted decoration. Section~\ref{sec:example} illustrates the distinction between a permitted
decoration and a uniform renaming of labels.

\section{Generalized density}
\label{sec:density}

Throughout this section $GL=\GIUL$. Every hypersequent to which $D$ is
applied is closed, and each label occurs once on each side. Initial
sequents containing a label have the form $p_a\Rightarrow p_a$.
The source derivations contain neither cut nor external weakening;
their two-premise lattice rules are the generalized rules. Constants
occupying permanent characteristic positions are treated as ordinary
formulas by $D$ and are not deleted.

\begin{definition}[Minimal closed units]\label{den:units}
Let $G$ be a closed hypersequent of $GL_\Omega$ and $S\in G$.
Define
\[
 [S]_G=\bigcap\{H:S\in H\subseteq G,\ v_l(H)=v_r(H)\},
\]
i.e., $[S]_G$ is the minimal closed unit of $G$ containing $S$.
In general, for $G'\subseteq G$, define
\[
 [G']_G=\bigcap\{H:G'\subseteq H\subseteq G,\ v_l(H)=v_r(H)\}.
\]
All intersections and inclusions refer to the actual occurrences in $G$.
\end{definition}

Clearly, $[S]_G=S$ if $v_l(S)=v_r(S)$ or $p$ does not occur in $S$.
The following construction gives a procedure to construct $[S]_G$
for any given $S\in G$.

Represent the occurrences of sequents in $G$ by vertices, and each
label by an edge joining its left and right occurrences. Loops and
parallel edges are allowed. A subhypersequent is closed precisely when
it is a union of connected components. Therefore $[S]_G$ is the
connected component containing $S$; a label-free sequent is an isolated
vertex. This also includes an empty sequent, which is one component
and is not the empty hypersequent.

\begin{construction}[Construction of a closed unit]\label{den:construction-of-a-closed-unit}
Let $G$ and $S$ be as above. A sequence $G_1,G_2,\ldots,G_n$ of
hypersequents is constructed recursively as follows.
\begin{enumerate}[label=(\roman*)]
\item $G_1=\{S\}$;
\item Suppose that $G_k$ is constructed for $k\geq1$.
If $v_l(G_k)\neq v_r(G_k)$ then there exists
$i_{k+1}\in v_l(G_k)\setminus v_r(G_k)$ (or
$i_{k+1}\in v_r(G_k)\setminus v_l(G_k)$), thus there exists
the unique $S_{k+1}\in G\setminus G_k$ such that
$i_{k+1}\in v_r(S_{k+1})\setminus v_l(S_{k+1})$ (or
$i_{k+1}\in v_l(S_{k+1})\setminus v_r(S_{k+1})$)
by $v_l(G)=v_r(G)$ and Definition~\ref{calc:strict-class}; then let
$G_{k+1}=G_k\mid S_{k+1}$.
Otherwise the procedure terminates and $n:=k$.
\end{enumerate}
\end{construction}
The uniqueness follows from the occurrence conditions in $GL_\Omega$.
Each step adds one component, so the construction is finite.

\begin{lemma}[Properties of closed units]\label{den:unit-properties}
Construction~\ref{den:construction-of-a-closed-unit} has the following properties.
\begin{enumerate}[label=(\roman*)]
\item $G_n=[S]_G$.
\item If $S'\in[S]_G$, then $[S']_G=[S]_G$.
\item Suppose $G\mid H'$ and $G\mid H''$ are closed and use the same
specified background $G$. If the unmatched label sets of $H'$ and
$H''$ agree, then
\[
 [H']_{G\mid H'}\setminus H'
       =[H'']_{G\mid H''}\setminus H''.
\]
Here the unmatched set is $v_l(H')\mathbin{\triangle}v_r(H')$,
and similarly for $H''$; no independent renaming is implicit.
\item $|v_l(G_k)\cap v_r(G_k)|+1\geq |G_k|$ for every $k$.
\item $|v_l([S]_G)|-|[S]_G|+1\geq0$.
\end{enumerate}
\end{lemma}
\begin{proof}
(i) Since $G_k\subseteq G_{k+1}$ for $1\leq k\leq n-1$ and
$S\in G_1$ then $S\in G_n\subseteq G$ thus $[S]_G\subseteq G_n$
by $v_l(G_n)=v_r(G_n)$. We prove $G_k\subseteq[S]_G$ for
$1\leq k\leq n$ by induction on $k$ in the following. Clearly,
$G_1\subseteq[S]_G$. Suppose that $G_k\subseteq[S]_G$ for some
$1\leq k\leq n-1$. Since
$i_{k+1}\in v_l(G_k)\setminus v_r(G_k)$ (or
$i_{k+1}\in v_r(G_k)\setminus v_l(G_k)$) and
$i_{k+1}\in v_r(S_{k+1})$ (or $i_{k+1}\in v_l(S_{k+1})$)
then $S_{k+1}\in[S]_G$ by $G_k\subseteq[S]_G$ and
$v_l([S]_G)=v_r([S]_G)$ thus $G_{k+1}\subseteq[S]_G$.
Then $G_n\subseteq[S]_G$ thus $G_n=[S]_G$.

(ii) The graph description gives $[S']_G=[S]_G$ for
every $S'\in[S]_G$.

For (iii), the unmatched labels specify exactly the edges from the
displayed part to the fixed background. The components of $G$ belonging
to its closure are exactly those reached from these background ends
along edges entirely inside $G$. This set is unchanged when $H'$ is
replaced by $H''$. Internal edges of the displayed part need not agree;
the assertion concerns the closure of its \emph{whole} occurrence set.

(iv) Let $v_{lr}(G_k)=v_l(G_k)\cap v_r(G_k)$.
The proof is by induction on $k$. For the base step, let $k=1$
then $|G_k|=1$ thus $|v_{lr}(G_k)|+1\geq|G_k|$ by
$|v_{lr}(G_k)|\geq0$. For the induction step, suppose that
$|v_{lr}(G_k)|+1\geq|G_k|$ for some $1\leq k<n$. Then
$|v_{lr}(G_{k+1})|\geq|v_{lr}(G_k)|+1$ by
$i_{k+1}\in v_{lr}(G_{k+1})\setminus v_{lr}(G_k)$ and
$v_{lr}(G_k)\subseteq v_{lr}(G_{k+1})$. Then
$|v_{lr}(G_{k+1})|+1\geq|G_{k+1}|$ by
$|G_{k+1}|=|G_k|+1=k+1$.

(v) It holds by (iv) and $v_{lr}([S]_G)=v_l([S]_G)$.
\end{proof}

\begin{definition}[The generalized density operation]\label{den:definition}
Let $U=[S]_G=S_1\mid\cdots\mid S_r$, where
\[
 S_l=\Gamma_l,\{p_a:a\in L_l\}\Rightarrow
                  \{p_a:a\in R_l\},\Delta_l
\]
and the contexts $\Gamma_l,\Delta_l$ contain no live labels. Put
\[
 \beta(U)=|v_l(U)|-|U|+1,
 \qquad
 D_G(S)=\Gamma_1,\ldots,\Gamma_r\Rightarrow
                \Delta_1,\ldots,\Delta_r,t^{[\beta(U)]}.
\]
Here $t^{[k]}$ means $k$ separate succedent occurrences of $t$.
If $[S_{q_1}]_G,\ldots,[S_{q_v}]_G$ are the distinct closed units,
define
\[
                   D(G)=D_G(S_{q_1})\mid\cdots\mid D_G(S_{q_v}).
\]
The generalized density rule has premise $G$ and conclusion $D(G)$.
For the purpose of displaying external contexts, set
$D(\varnothing)=\varnothing$. This convention supplies no derivation
of an empty hypersequent.
\end{definition}
Lemma~\ref{den:unit-properties}(v) makes every exponent nonnegative. In graph notation,
$\beta(U)=e(U)-v(U)+1$. The value does not depend on the chosen
representative of the closed unit. In particular,
$D(p_a\Rightarrow p_a)=\Rightarrow t$, whereas a label-free
sequent is unchanged. Inserted occurrences of $t$ are distinguished
from any $t$ already present in the contexts.

\begin{lemma}[Joining two distinct closed units]\label{den:merge}
Suppose $G'=G\mid S$ and $G''=G\mid S_1\mid S_2$ are closed,
$[S_1]_{G''}\cap[S_2]_{G''}=\varnothing$, and $S$ is obtained
by combining the antecedents and succedents of $S_1,S_2$.
If $D_{G''}(S_w)=\Lambda_w\Rightarrow\Theta_w$ for $w=1,2$,
including all the inserted $t$ occurrences in $\Theta_w$, then
\[
                  D_{G'}(S)=\Lambda_1,\Lambda_2
                                  \Rightarrow\Theta_1,\Theta_2.
\]
\end{lemma}
\begin{proof}
The closed unit containing $S$ is obtained from the two distinct
input units by identifying their distinguished vertices. Edges are
unchanged, and the number of vertices decreases by one. Consequently
\[
 \beta([S]_{G'})=
 \beta([S_1]_{G''})+\beta([S_2]_{G''}).
\]
All ordinary contexts are their multiset unions. Definition~\ref{den:definition} gives
the asserted equality, including the multiplicity of $t$.
\end{proof}

\begin{lemma}[Admissibility of generalized density]\label{den:transformation}
If $\vdash_{GL_\Omega}G$, then $\vdash_{\GIUL}D(G)$.
The resulting proof may contain cuts.
\end{lemma}
\begin{proof}
Induct on the height of the given proof. At an initial sequent
$p_a\Rightarrow p_a$, use $\Rightarrow t$; every other initial
sequent is label-free and is unchanged. At each induction step,
closed units not containing a focus are retained as complete external
background. We do not assume that the displayed background of a rule
is itself closed or separately derivable.

\emph{Case 1: one-premise rules.}
For $(\to_r)$, the distinguished ordinary formulas $A$ and $B$
in the density component are replaced by $A\to B$ using the same
rule. The label graph, its units and their indices remain unchanged.
The identical argument treats $(\odot_l)$, the one-premise lattice
rules, $(t_l)$ and $(f_r)$. The inserted $t$ occurrences are context
formulas. An $ID_\Omega$ boundary changes nothing.

\emph{Case 2: $(\odot_r)$ and $(\to_l)$.}
Let $G_1\mid S_1,G_2\mid S_2$ be the complete premises and let
$U_w=[S_w]_{G_w\mid S_w}$. Their label sets are disjoint. The
inference combines the two focus vertices, so
\[
 e=e(U_1)+e(U_2),\quad v=v(U_1)+v(U_2)-1,\quad
 \beta=\beta(U_1)+\beta(U_2).
\]
For example, $(\odot_r)$ applies to the two distinguished density
components as follows:
\[
 \frac{\Lambda_1\Rightarrow A,\Theta_1,t^{[\beta(U_1)]}
       \qquad
       \Lambda_2\Rightarrow B,\Theta_2,t^{[\beta(U_2)]}}
      {\Lambda_1,\Lambda_2\Rightarrow
       A\odot B,\Theta_1,\Theta_2,t^{[\beta(U_1)+\beta(U_2)]}}.
\]
The unshown density components of both complete premises remain in
the external background. The $(\to_l)$ case uses the corresponding
ordinary rule and the same index equality.

\emph{Case 3: $(\wedge_{rw})$ and $(\vee_{lw})$.}
The two focus components remain distinct, and each keeps its original
label ends. Its unit and index therefore remain unchanged except for
the ordinary principal formula. To derive the required generalized
rule in $\GIUL$, first apply communication to $A\Rightarrow A$
and $B\Rightarrow B$, obtaining
\[
                         A\Rightarrow B\mid B\Rightarrow A.
\]
An ordinary $(\wedge_r)$ with a fresh $A\Rightarrow A$, followed
by another with a fresh $B\Rightarrow B$, gives
\[
                   A\Rightarrow A\wedge B
                     \mid B\Rightarrow A\wedge B.
\]
Cut the two complete density premises into the displayed antecedent
$A$ and $B$ occurrences. This yields the two required principal
components with their independent internal contexts, using each
complete premise once. Dually, ordinary $(\vee_l)$ gives
\[
                   A\vee B\Rightarrow A
                     \mid A\vee B\Rightarrow B;
\]
cutting its two displayed succedents against the two given premises
derives $(\vee_{lw})$. All other density components are carried
through these cuts.

\emph{Case 4: communication.}
Write its complete premises as $G_1\mid S_1,G_2\mid S_2$ and
its conclusion as $G_1\mid G_2\mid S_3\mid S_4$. Put
$U_w=[S_w]_{G_w\mid S_w}$. Split the focus vertex of each $U_w$
according to the actual formula distribution of communication, and
identify corresponding halves from the two premises to obtain
$S_3,S_4$. An empty half is still a vertex. The affected conclusion
contains $e(U_1)+e(U_2)$ edges and $v(U_1)+v(U_2)$ vertices.
Every other vertex has a path to at least one of the two output
vertices; hence the affected region has either one or two closed units.

\emph{Case 4.1: $S_3\in[S_4]_{G_1\mid G_2\mid S_3\mid S_4}$.}
The affected region is connected and its index is
\[
                         \beta=\beta(U_1)+\beta(U_2)-1\geq0.
\]
At least one input index is positive. Select one \emph{inserted}
succedent $t$ in that density component; without loss of generality,
write the two components as $\Lambda_1\Rightarrow\Theta_1,t$
and $\Lambda_2\Rightarrow\Theta_2$. Use
\[
 \frac{\Lambda_1\Rightarrow\Theta_1,t\qquad
       \dfrac{\Lambda_2\Rightarrow\Theta_2}
              {\Lambda_2,t\Rightarrow\Theta_2}(t_l)}
      {\Lambda_1,\Lambda_2\Rightarrow\Theta_1,\Theta_2}(CUT).
\]
The remaining closed units are carried as external background. This
removes exactly the one inserted occurrence required by the index
calculation; no ordinary context occurrence of $t$ is deleted.

\emph{Case 4.2: $S_3\notin[S_4]_{G_1\mid G_2\mid S_3\mid S_4}$.}
Splitting either focus vertex must disconnect its two halves; a path
between them would connect $S_3$ and $S_4$ in the conclusion. The split
of $U_w$ therefore consists of exactly two connected graphs
$U_{3w},U_{4w}$. Identifying their half-vertices recovers $U_w$, so
\[
                   \beta(U_w)=\beta(U_{3w})+\beta(U_{4w}).
\]
Partition the ordinary contexts accordingly, assigning
$\beta(U_{jw})$ inserted occurrences of $t$ to $\Theta_{jw}$.
The \emph{given} density component of the $w$th complete premise is
\[
       \Lambda_{3w},\Lambda_{4w}\Rightarrow
                         \Theta_{3w},\Theta_{4w}\qquad(w=1,2).
\]
One communication inference gives
\[
 \Lambda_{31},\Lambda_{32}\Rightarrow\Theta_{31},\Theta_{32}
 \quad\mid\quad
 \Lambda_{41},\Lambda_{42}\Rightarrow\Theta_{41},\Theta_{42}.
\]
Each output unit identifies the corresponding half-vertices and has
the sum of their indices. These are exactly the required density
components. The argument covers loops, parallel edges and empty halves;
no sequent of a split graph was asserted to be derivable separately.

\emph{Case 5: external contraction.}
The actual contraction is
\[
             \frac{B\mid U\mid U'}{B\mid U}(EC_\Omega),
\]
where $U,U'$ are closed and one specified common bijection maps
$U$ to $U'$, preserving all ordinary formulas and component
multiplicities. The three blocks have disjoint labels. Their graphs
are isomorphic under that common bijection, and therefore
\[
 D(B\mid U\mid U')=D(B)\mid D(U)\mid D(U'),\qquad D(U')=D(U).
\]
Ordinary componentwise external contraction derives $D(B)\mid D(U)$.
Repeated equal units within a block cause no problem, since their
multiplicities are included. These cases exhaust the rules of
$GL_\Omega$, completing the induction.
\end{proof}

\begin{remark}[Common label bijections]\label{den:weak-copy}
Consider
\begin{align*}
 B&=(p_1\Rightarrow a)\mid(t\Rightarrow p_1)
                  \mid(p_2\Rightarrow f)\mid(a\Rightarrow p_2),\\
 B'&=(p_3\Rightarrow a)\mid(t\Rightarrow p_4)
                  \mid(p_4\Rightarrow f)\mid(a\Rightarrow p_3).
\end{align*}
Both are closed. Independent left and right bijections make them
copies with respect to their separate left and right label sets, but
\[
 D(B)=(t\Rightarrow a)\mid(a\Rightarrow f),\qquad
 D(B')=(a\Rightarrow a)\mid(t\Rightarrow f).
\]
The hypersequent $D(B\mid B')$ is provable by identity and external
weakening. In the three-element \L ukasiewicz chain, with
$a=\tfrac12,t=1,f=0$, both components of $D(B)$ are false. Thus the
density image of unrestricted copy-contraction is not admissible.
This is an obstruction to translating that rule instance; the argument
does not require a hypothesis-free labelled proof of $B\mid B'$.
The simultaneous bijection required in Case~5 excludes this configuration.
\end{remark}

\begin{lemma}[Derivations from hypotheses]\label{den:relative}
If a finite $GL_\Omega$ derivation derives $G_0$ from complete
copies of closed hypersequents $G_1,\ldots,G_r$, then
\[
                    D(G_1),\ldots,D(G_r)\vdash_{\GIUL}D(G_0).
\]
\end{lemma}
\begin{proof}
Repeat the induction of Lemma~\ref{den:transformation}. At a hypothesis leaf, the common
renaming on its complete copy preserves $D$, so the required leaf is
the corresponding $D(G_i)$. Every inference is one of the cases
already proved. The hypotheses in the transformed derivation are exactly the displayed
density images $D(G_i)$.
\end{proof}

\begin{lemma}[Density of the prepared proof]\label{den:prepared}
For the prepared proof $\tau^*$ of $G\mid G^*$ obtained in
Section~\ref{sec:preparation}, one has
\[
                          \vdash_{\GIUL}D(G\mid G^*).
\]
\end{lemma}
\begin{proof}
The preparation result~\ref{prep:prepared} gives an actual
$GL_\Omega$ proof. Apply Lemma~\ref{den:transformation}.
\end{proof}

\begin{lemma}[Preservation under proof constructions]\label{den:closure}
Fresh copying of complete derivations, substitution at identical
complete hypotheses, and legal extraction preserve $GL_\Omega$.
Extension by a complete passive closed background is permitted under
the complete-input, actual-use, and freshness conditions of
Lemma~\ref{ext:composition}. The occurrence
correspondences required in $GL_\Omega^+$ do not weaken any of
these conditions.
\end{lemma}
\begin{proof}
A fresh copying renames the entire finite label set of a proof,
including labels already absent from its root, and transports each
common-bijection witness. Complete substitution joins proof trees at
exactly matching hypersequents. Legal extraction uses disjoint
complete inputs, adds no cut or weakening, and acts on no characteristic
principal formula.

For a passive-background extension, let $U$ be the designated complete
input. Require at least one actual use of $U$, and choose the closed
background fresh for the entire labelled derivation as specified in
Lemma~\ref{ext:composition}. Carry a fresh copy of that whole
background through every use of $U$. Existing
contractions continue to act only on their original specified blocks.
All added background copies are untouched. Copies reaching the
conclusion are related by the common bijections preserving their
actual decorations, and only these complete copies are contracted.
Thus every new contraction satisfies Definition~\ref{calc:strict-class}. The same
construction transports component sources, protected occurrences
and their specified correspondences when those data are required.
\end{proof}

\section{Extraction of elimination rules}
\label{sec:extraction}

Fix the prepared proof $\tau^*$ of $G\mid G^*$ supplied by
Lemma~\ref{prep:prepared}. Its source positions are
$H_1^c,\ldots,H_N^c$. For an occurrence $S_{ju}^c$, write
$h(S_{ju}^c)=H_j^c$. If it was frozen at an original position $b$, the
preparation gives
\begin{equation}\label{ext:freeze}
                         H_j^c\leq b.
\end{equation}
The index $u$ distinguishes actual occurrences, not just sequent formulas.
A terminal occurrence instead refers to a specified original component
of $G_0$. These assignments remain attached when a marked $p$-position
contains $\top$ or $\bot$.

\begin{construction}[Distinguished occurrences]\label{ext:distinguished-occurrences}
An original sequent occurrence is distinguished by its introducing
node and, when necessary, by the number of the principal component
at that node. A copy of a
complete derivation receives a new copy index, in addition to these
original identifiers. At a later contraction, specify the correspondence
from each operand to the retained block. Thus equal formulas do not
identify distinct occurrences.
\end{construction}
Distinct displayed component occurrences are disjoint, even when
their underlying sequents are equal. Likewise, the two parts of a
specified occurrence decomposition are disjoint. For a source occurrence retained from the
original proof, its source endpoint and its current original position
are comparable along its original thread. No such comparison with a
fictitious original position is imposed on an arbitrary substituted
background.

\begin{lemma}[Original occurrence submultisets]\label{ext:masks}
Let $H$ be one fixed node of the contraction-free $\tau^*$, and let
$A_1,A_2$ be occurrence submultisets of $H$. Apply Construction~\ref{prep:pruning-template} to
the original suffix below $H$, recording the retained original
occurrences as $\langle K\rangle_{H:A}$ at a later original node $K$.
For the empty occurrence submultiset, set
$\langle K\rangle_{H:\varnothing}=\varnothing$ at every such $K$.
This convention records a retained submultiset only; it supplies no
derivation or hypothesis consisting of an empty hypersequent.
Then
\[
 \langle K\rangle_{H:A_1\cap A_2}
 =\langle K\rangle_{H:A_1}\cap\langle K\rangle_{H:A_2}.
\]
If $A_1,A_2$ are disjoint, then
\[
 \langle K\rangle_{H:A_1\mid A_2}
 =\langle K\rangle_{H:A_1}\mid\langle K\rangle_{H:A_2}.
\]
These equalities concern retained original occurrences only.
\end{lemma}
\begin{proof}
Induct along the fixed suffix. At a unary rule the principal occurrence
is retained exactly when its unique original focus is retained. If that
focus is absent, only background is transferred. At a binary rule on
this suffix, the other complete original premise is imported exactly
when the focus on the suffix is retained. Its occurrences and the new
principal occurrences are disjoint from all background on that suffix.
For intersection, they therefore belong to both outputs exactly when
the focus belongs to both input submultisets. For disjoint union, the
focus belongs to at most one of the two submultisets, so the imported
premise and the principal output are counted once. Background
occurrences have their fixed one-to-one correspondences. These
observations prove both induction steps.
\end{proof}

\begin{corollary}[Decomposition of an original extraction]\label{ext:decomposition-of-an-original-extraction}
For disjoint original occurrence submultisets $A_1,A_2\subseteq H$,
the original retained conclusions decompose as in Lemma~\ref{ext:masks}.
In particular, the extractions belonging to an original focus and
its original complementary background are disjoint and together
account for the original root. The assertion is not an inference
from a proved closed hypersequent to either of its two parts.
\end{corollary}
\begin{proof}
Apply Lemma~\ref{ext:masks} to the two complementary submultisets of
the original node. Their union retains every inference of the original
suffix, hence the entire original root.
\end{proof}

Write $\tau_{S_{i1}^c}^*$ for the original single-focus extraction
beginning at $H_i^c$. Its logical rule pattern is fixed. When it is
applied to a current occurrence $S_{iu}^c$, its premise is a complete
closed hypersequent
\[
                              B=G_b\mid S_{iu}^c.
\]
The displayed $G_b$ need not be closed. The current values at the
marked characteristic positions, and every occurrence of $G_b$, are
part of the data of this application.

\begin{lemma}[Current single-focus and multiple-focus instances]
\label{ext:open}
Take an original extraction rule pattern with distinguished focus
occurrences. At each used input, supply a complete closed hypersequent
containing an occurrence of the required source type and allowed
decoration. Choose fresh disjoint label sets for distinct complete
inputs and complete original auxiliary proofs. Propagating the current
values at the marked positions through the retained rules gives a
legal closed derivation in $GL_\Omega$.
\end{lemma}
\begin{proof}
A marked position at the cut boundary is a bare context-formula
position. Its value follows its original formula occurrence through
the retained suffix. It is never a logical principal formula. The
unary, multiplicative and implication rules preserve the required
context correspondences, as does communication.

For $\wedge_{rw}$ and $\vee_{lw}$ the two premise contexts are carried
to different principal components. Thus no equality between two
independently decorated current contexts is required. Ordinary
shared-context lattice rules would not permit this argument.

The complete auxiliary proofs retain all their internal decorations.
Their characteristic identities are copied by one renaming of both
ends, and their labels are fresh from the current inputs. An original
mate removed above a cut cannot enter through an auxiliary subtree
below that cut. The current complete input supplies the mate of each
of its live labels, possibly in $G_b$.

A $\top$ or $\bot$ occupying a marked position may therefore be
replaced at that boundary by another allowed value: its old
introducing initial sequent is above the cut and is not retained.
No internal initial sequent is changed. An ordinary unmarked
constant cannot be changed this way. Induction through the retained
rules proves legality, closure and disjointness of binary premises.
The side and number of marked positions, and all other formulas,
are preserved. The terminal one-position bound is consequently
preserved as well.
\end{proof}

\begin{lemma}[Position of a newly supplied source]\label{ext:position-of-a-newly-supplied-source}
In an extraction below a cut at $H$, any newly supplied source
$H_j^c$ satisfies $H_j^c\leq H$ or $H_j^c\parallel H$.
If a retained left extraction is passive at a binary rule
\[
             \frac{G'\mid S'\qquad G''\mid S''}
                  {G'\mid G''\mid H'} ,
\]
it supplies no source strictly above that rule in the right subtree.
\end{lemma}
\begin{proof}
A frozen occurrence newly met on the retained continuation has
source at most its freezing position, by \eqref{ext:freeze}; this
position is below $H$. An occurrence coming from an auxiliary
subtree is either of this kind or has a source incomparable with
$H$. A source strictly above $H$ would have frozen in the region
removed by the cut, so cannot be newly supplied.
For the second assertion, a passive left part imports no right
premise at the displayed rule. A frozen occurrence with a source
strictly above that rule on the right must have its freezing
position there as well. Auxiliary subtrees imported farther down
are disjoint from that region.
\end{proof}

Write $H_i^c\rightsquigarrow H_j^c$ if the original single-focus
extraction at $H_i^c$ supplies an original frozen occurrence of
source $H_j^c$. Write $H_i^c\leftrightsquigarrow H_j^c$ when
both directed relations hold. These relations concern the original
retained occurrences.

If an extraction from the left supplies a source strictly above
the common binary inference in its right subtree, it retains the
left focus at that inference. This follows by contraposition from
Lemma~\ref{ext:position-of-a-newly-supplied-source}. Mutual association therefore certifies the two retained
crossings; incomparability alone supplies no such certificate.

For a nonempty antichain
$I=\{H_{i_1}^c,\ldots,H_{i_m}^c\}$, write $H_I^V$ for its common
intersection node. For a singleton, $H_I^V=H_i^c$. For $m>1$,
the two premise subtrees of its common binary inference give
$I=I_l\mathbin{\dot\cup}I_r$.

\begin{construction}[Extraction with fixed selected cuts]
\label{ext:construction}
Declare the whole set $I$ of selected cuts. At each
$H_i^c\in I$, supply
$B_i=G_{bi}\mid S_{iu_i}^c$ with its distinguished current focus.
Every $B_i$ is a complete closed member of
$\mathcal E(G\mid G^*)$.
Maintain separately the original occurrences retained from
$\tau^*$ and the added current background $G_{bi}$.

At a unary inference, replay the rule if its original focus is
retained; otherwise keep the whole passive derivation. At a binary
inference where selected derivations arrive from both sides, replay
the rule when both original foci are retained. If one side's
original focus is absent, retain that side's whole passive
derivation and leave the competing whole derivation unused.
When selected cuts occur on only one side, import the other
complete original premise only if the selected side retains
its focus.

The original declared cuts remain recorded when a selected
derivation is left unused. A subtree containing any declared cut
is never subsequently re-imported as an unselected auxiliary proof.
Write $\tau_{I'}^*$ for the resulting actual derivation, where
$I'$ lists its used complete premises, and write $G_{I'}^*$ for
its root.
\end{construction}

If two actual retained extractions cross the same binary inference,
their combined original principal occurrences have the local
intersection property proved in Lemma~\ref{stage:intersection}.
This is the precise intersection statement needed in Section~\ref{sec:multiple}.
No intersection is taken between their additional complete input
backgrounds.
The inputs of an extraction are the complete used premises of
Construction~\ref{ext:construction}. Its label balance is the closure assertion of
Lemma~\ref{ext:joint}. The original position of a retained inference is recorded
only on the domain of retained original rule positions.

\begin{lemma}[Elimination at the declared cuts]\label{ext:joint}
Construction~\ref{ext:construction} is a finite derivation without contraction. Each
used input $G_{bi}\mid S_{iu_i}^c$ contributes $G_{bi}$ once, and
its distinguished focus is consumed once. An unused input
contributes nothing. Every newly supplied source occurrence
$S_{jv}^c$ satisfies
\begin{equation}\label{ext:upper-exclusion}
             H_i^c\not\leq H_j^c\qquad\text{for every }H_i^c\in I.
\end{equation}
The result belongs to $\mathcal E(G\mid G^*)$ and is closed. The
exclusion includes declared cuts whose inputs have become unused.
\end{lemma}
\begin{proof}
Construction~\ref{ext:construction} processes a finite subtree of the prepared proof.
Every retained inference is legal by Lemma~\ref{ext:open}. Whole-side
selection retains an existing complete closed derivation. No used
input is duplicated. Its added background follows its unique
retained path; its focus, at a nonstructural source endpoint, is
consumed at its first retained active step.

Suppose a newly supplied frozen occurrence has source
$H_j^c\geq H_i^c$ for a declared cut. Its freezing position $b$
satisfies $H_i^c\leq H_j^c\leq b$. It therefore lies in the
region removed at that cut, not in the new continuation of the
selected focus. Its only possible alternative entry would be
through an imported original subtree containing that cut.
Construction~\ref{ext:construction} excludes that import even when its originally
selected side is now unused. This proves
\eqref{ext:upper-exclusion} for the entire declaration.

The preparation classifies every original root occurrence as
terminal or source. The marked-position correspondences of
Lemma~\ref{ext:open} carry this classification and its allowed
decorations to every newly supplied occurrence. Added backgrounds
retain their own classification. Thus the complete output lies
in the stated family and is closed.
\end{proof}

\begin{corollary}[Current single-focus elimination]\label{ext:current-single-focus-elimination}
The case $I=\{H_i^c\}$ of Lemma~\ref{ext:joint} gives
\[
 \frac{G_b\mid S_{iu}^c}
      {G_b\mid G^*_{S_{iu}^c}}\,
          \langle\tau^*_{G_b\mid S_{iu}^c}\rangle,
 \qquad
 S_{jv}^c\in G^*_{S_{iu}^c}\Longrightarrow H_i^c\not\leq H_j^c .
\]
Here $G^*_{S_{iu}^c}$ denotes the current principal conclusion of
this particular application. It is not required to be a
label-renamed subhypersequent of the fixed decorated $G\mid G^*$.
\end{corollary}
\begin{proof}
Apply Lemma~\ref{ext:joint} to the singleton declared cut.
\end{proof}

\begin{definition}[Current elimination rules]
An elimination rule is a complete instance of Construction~\ref{ext:construction},
together with its declared cuts and its distinguished input
occurrences. List only used premises in its actual displayed rule:
\begin{equation}\label{ext:actual-rule}
 \frac{\{G_{bk}\mid S_{j_k u_k}^c\}_{k\in U}}
      {\{G_{bk}\}_{k\in U}\mid G_{\mathbf j}^{*,\mathrm{new}}}
           \ \langle\tau^*_{I_{\mathbf j}}\rangle .
\end{equation}
$U$ is the actual used index set. The separately retained declared
cut set proves \eqref{ext:upper-exclusion}; it may be larger than
the actual focus set.
\end{definition}
Formula \eqref{ext:actual-rule} fixes the meaning of side and
principal occurrences by their origin. In particular, an equal
sequent in $G_{bk}$ is not counted as a newly supplied principal
occurrence. Every listed background really has a continuation in
the actual derivation. Coverage of an outer antichain, used below,
is a property of the declared cuts, not necessarily of this used
set. For every retained inference in an original rule pattern, let
$O(H)$ be its original rule position. This is a partial map whose
domain consists of those retained inferences. All current source
occurrences also carry the assignment $h$ and their occurrence
correspondences, including when their decorations have changed.

\begin{lemma}[Substitution and complete background]
\label{ext:composition}
Substitution of a complete fresh proof at each used complete
hypothesis leaf is legal in $GL_\Omega^+$.
Moreover, let $C,U$ be disjoint closed hypersequents, fresh for the
distinguished variable, and let $\sigma$ be a derivation from
$U,\mathcal B$ to $R$ that uses $U$ at least once. Require that the
labels of $C$ are disjoint from the entire finite label set of
$\sigma$, including its used complete boundary hypotheses and conclusion.
Alternatively, one may first choose a fresh copy $C^\eta$ with this
property and use that same copy in both displayed boundaries below.
Then there is a derivation
\[
                         C\mid U,\mathcal B\ \vdash\ C\mid R .
\]
All additional contractions identify complete passive copies by
one simultaneous label bijection and preserve their occurrence data.
\end{lemma}
\begin{proof}
Match the complete conclusion at each substituted leaf. Extend
its prescribed boundary renaming to all labels of its finite
prefix, choosing the other images fresh. Existing contraction
correspondences are copied along with their two complete operands.

For the second assertion, use the stipulated global disjointness
from $C$; any further freshening fixes the complete boundary
hypersequents. At every used $U$ leaf carry a fresh
complete copy of $C$ passively through the suffix. Existing
contractions still act only on their old specified blocks.
If there are $r\geq1$ uses, the final conclusion is
$R\mid C_1\mid\cdots\mid C_r$. The $C_k$ are untouched complete
copies, with all source and protection marks copied. Their common
bijections justify $r-1$ contractions to one copy of $C$.
If a proof of $C\mid U$ is supplied, substitute it at the complete
input leaves. No inference from $C\mid U$ to $U$ has been made.
\end{proof}
If $\sigma$ never uses $U$, this argument cannot add $C$.
Below, such an independent result is returned only when it
already satisfies the entire current elimination requirement.

\begin{lemma}[Labels of a newly supplied incomparable source]
\label{ext:good-origin}
Suppose the selected source positions of an extraction lie below
members of $I$. A newly supplied occurrence $S_{jv}^c$ with
$H_j^c\parallel H_i^c$ for every $H_i^c\in I$ has all its live
labels in one fresh complete auxiliary proof. None is a label
of a current open input.
\end{lemma}
\begin{proof}
If its freezing point $b$ lies on the retained continuation below
a selected position $H_k^c\leq H_i^c$, then
$H_j^c\leq b\leq H_k^c\leq H_i^c$, a contradiction. Thus this
occurrence was already frozen inside one complete imported
auxiliary subtree. It enters as a passive whole component and
its labels belong to that auxiliary copy. Fixed declared cuts
prevent re-importing a removed boundary background. Later
operations that leave this occurrence passive preserve the
assertion; copying gives it a fresh complete-copy index.
\end{proof}

For later proofs abbreviate
\[
 \downarrow I=\{H_j^c:(\exists H_i^c\in I)\ H_j^c\leq H_i^c\},
 \qquad
 \Par(I)=\{H_j^c:(\forall H_i^c\in I)\ H_j^c\parallel H_i^c\}.
\]
If an antichain $J$ covers $I$ from below, meaning that every
$H_i^c\in I$ has some $H_k^c\in J$ with $H_k^c\leq H_i^c$, then
\begin{equation}\label{ext:cover}
                              \Par(J)\subseteq\Par(I).
\end{equation}
Indeed, a source comparable with $H_i^c$ is comparable with
$H_k^c\leq H_i^c$, since the positions below one tree position
form a chain.

\section{Separation of one branch}
\label{sec:onebranch}

Throughout the remaining syntactic construction, $G_0$ has the form
of Theorem~\ref{main:theorem1}. Every terminal component of $G\mid G^*$ has at most
one marked characteristic position, even when its present value
is an extreme constant. A source component may have several such
positions, or none.

The notation $\subseteq_c$ means literal copying. The current
conclusions belong to $\mathcal E(G\mid G^*)$: an occurrence keeps
its source or terminal type and the sides of its marked positions,
while different occurrences of a type may have different allowed
decorations.

\begin{definition}[Complete relative branches]\label{one:branch}
Let $I$ be an antichain of source positions. A branch
at $H_i^c\in I$ is a specified complete closed hypersequent
$B_i\in\mathcal E(G\mid G^*)$, together with a protected
submultiset $P_i$ of its component occurrences, such that an
unprotected $S_{iu}^c$ occurs and
\[
 S_{jv}^c\in B_i\setminus P_i
 \quad\Longrightarrow\quad
 H_j^c\leq H_i^c
 \ \text{or}\ 
 (\forall H_k^c\in I)\ H_j^c\parallel H_k^c .
\]
We may write $B_i=\lceil S_i^c\rceil_I$ when no ambiguity results.
The protected submultiset need not be closed; it is never a
separate premise. Its occurrences remain background in the
current operation, including in each complete copy. Protection
inherited from an enclosing operation cannot be removed by an
inner operation.
\end{definition}
No restriction on the source names of inherited protected
occurrences is imposed. This is necessary when the same current
closed root contains both an occurrence due for elimination
now and a different occurrence of the same source assigned to
a later part of the proof.

\begin{construction}[One branch on its complete current root]
\label{one:single}
Let $I=\{H_i^c\}$ and $B_i$ satisfy Definition~\ref{one:branch}.
Set
\[
                 G_I^{\star(0)}=B_i,\qquad
                 \tau_I^{\star(0)}=\operatorname{Id}_{B_i}.
\]
At stage $q$, if no unprotected occurrence $S_{ju}^c$ has
$H_j^c\leq H_i^c$, stop. Otherwise choose the highest such
source $H_{i_q}^c$ and distinguish one of its current occurrences
$S_{i_q u_q}^c$.
\end{construction}

Write the \emph{actual} current hypersequent as
$G_I^{\star(q)}=G_b^{(q)}\mid S_{i_q u_q}^c$.
Apply the single-focus instance of Lemma~\ref{ext:joint} and compose its
complete premise with $\tau_I^{\star(q)}$:
\begin{equation}\label{one:step}
 \frac{G_b^{(q)}\mid S_{i_q u_q}^c}
      {G_b^{(q)}\mid G_{S_{i_q u_q}^c}^{*,(q)}}
          \langle\tau^*_{G_b^{(q)}\mid S_{i_q u_q}^c}\rangle,
 \qquad
 G_I^{\star(q+1)}
       =G_b^{(q)}\mid G_{S_{i_q u_q}^c}^{*,(q)} .
\end{equation}
Every other current occurrence is carried once. Newly supplied
sources incomparable with $H_i^c$ are left passive. If another
occurrence of source $H_{i_q}^c$ remains, it is considered at a
later stage. Thus the update is an actual rule instance at the
current complete root; it is not a simultaneous substitution
performed inside an old contracted conclusion.

\begin{lemma}[Termination and the one-branch conclusion]
\label{one:termination}
Construction~\ref{one:single} terminates after finitely many steps. Its final
derivation $\tau_I^{\star(J)}$ has a nonempty closed root in
$\mathcal E(G\mid G^*)$, and
\[
 S_{ju}^c\in G_I^{\star(J)}\setminus\operatorname{Desc}(P_i)
       \quad\Longrightarrow\quad H_j^c\parallel H_i^c .
\]
All inherited protected occurrences that survive have their
specified passive occurrence correspondences.
\end{lemma}
\begin{proof}
Choose an injective rank $r:\{H_1^c,\ldots,H_N^c\}\to
\{1,\ldots,N\}$ extending the tree order. Let $c_a(B)$ count
the currently active source occurrences of rank $a$ and put
\[
                        \mu(B)=(c_N(B),\ldots,c_1(B)).
\]
Here active means unprotected and at most $H_i^c$. In
\eqref{one:step}, a newly supplied $H_j^c$ satisfies
$H_{i_q}^c\not\leq H_j^c$. If it is comparable with $H_i^c$,
then it is strictly below $H_{i_q}^c$: the alternative
$H_i^c\leq H_j^c$ is excluded, and two positions below
$H_i^c$ are comparable. Exactly one occurrence of
$H_{i_q}^c$ was consumed, all others were carried once, and
no source of that rank or higher was added. Thus $\mu$
strictly decreases lexicographically. This order on
$\mathbb N^N$ is well-founded, so the construction terminates.

Each step is a complete closed instance of Lemma~\ref{ext:joint}, with fresh
auxiliary labels. All roots are therefore nonempty and closed.
Allowed decorations and source identities are preserved.
At termination every unprotected source is incomparable with
$H_i^c$. Protected occurrences have never been selected as foci,
and their passive correspondences compose.
\end{proof}
The selected source need not decrease after a single update:
the same source can be selected several times while its distinct
current occurrences are being consumed. The count vector decreases
at every update.

\begin{construction}[Separation along an original node]
\label{one:relative}
Let $H$ be an original node and $B$ a complete closed current
hypersequent. Keep any inherited protected submultiset $P$.
Repeatedly select one highest unprotected source $H_j^c\leq H$
and apply \eqref{one:step} to the whole current root.
Write the resulting derivation and root as
$\tau_{H:B}^{\star(J)}$ and $G_{H:B}^{\star(J)}$.
\end{construction}
\begin{lemma}[Relative separation along a node]\label{one:low}
Construction~\ref{one:relative} is finite and leaves no unprotected source at
most $H$. Sources above $H$ or incomparable with $H$ already
present in $B$ are carried passively. Every new source
comparable with $H$ is eliminated. If $H\leq H_i^c$ for all
$H_i^c\in I$, every surviving newly supplied source is
incomparable with every member of $I$.
\end{lemma}
\begin{proof}
Use the count vector of Lemma~\ref{one:termination}, counting only the
unprotected sources at most $H$. At a selected source
$H_j^c\leq H$, Lemma~\ref{ext:joint} excludes all new sources at least
$H_j^c$. Any new source comparable with $H$ is therefore
strictly below $H_j^c$. This proves strict decrease and
termination. Other current occurrences remain background.
If a new surviving $H_k^c$ is incomparable with $H$ and
$H\leq H_i^c$, then $H_k^c$ cannot be comparable with
$H_i^c$: otherwise the tree-order property would make it
comparable with $H$. This proves the last assertion.
\end{proof}

Closed units are the sets $[S]_B$ of Section~\ref{sec:density}. Equivalently,
put a vertex at each component occurrence and an edge at each
paired live label. The connected components are the closed
units. An occurrence without live labels is an isolated unit.
Every terminal vertex has degree at most one; this bound is
on its marked positions and is preserved when decorations change.

\begin{lemma}[Finite elimination of all current copies]
\label{batch:finite}
Let $I$ be a nonempty source antichain. For each $H_i^c\in I$,
let $B_i$ be a complete closed hypersequent in
$\mathcal E(G\mid G^*)$ with specified protected occurrences.
Every unprotected source in $B_i$ is at most $H_i^c$, and an
unprotected occurrence of source $H_i^c$ is present.
Then there is a finite derivation from fresh complete uses of
the $B_i$ to a nonempty closed $F$ such that
\begin{equation}\label{batch:conclusion}
 S_{ju}^c\in F
 \quad\Longrightarrow\quad
 \begin{cases}
 S_{ju}^c\text{ descends from an initially protected occurrence},\\
 \text{or }H_j^c\parallel H_i^c\text{ for every }H_i^c\in I .
 \end{cases}
\end{equation}
The actual focus sets of its new elimination rules are antichains
in $\downarrow I$ of size at most $|I|$. Every new principal source
of each such rule satisfies $H_i^c\not\leq H_j^c$ for all
$H_i^c\in I$. All new contractions are between complete passive
copies with the required occurrence correspondences.
\end{lemma}
\begin{proof}
Use the rank $r$ fixed above, and now let $\mu(B)$ count
\emph{all} unprotected sources in $B$. Induct lexicographically on
\begin{equation}\label{batch:measure}
                     \left(|I|,\ \sum_{H_i^c\in I}\mu(B_i)\right).
\end{equation}
The induction ranges over all allowed decorations and all
initial protected backgrounds, whose sources may be arbitrary.
It is independent of Theorem~\ref{stage:separation}.

\paragraph{The case of one selected source.}
For $I=\{H_i^c\}$, use Construction~\ref{one:single}. Temporarily mark each
new source incomparable with $H_i^c$ as passive. Lemma~\ref{one:termination}
proves termination. Removing only these temporary marks
gives \eqref{batch:conclusion}; the original protection remains.

\paragraph{The first joint elimination.}
Suppose $|I|>1$. Distinguish one unprotected source-$H_i^c$
occurrence in each $B_i$ and apply Construction~\ref{ext:construction}.
Call its result $F_0$, and temporarily protect its newly
supplied $\Par(I)$ occurrences. Every other active source
lies in $\downarrow I$. Put
\[
 K_i=\max_{H_j^c\in I\setminus\{H_i^c\}}H_{\{H_i^c,H_j^c\}}^V,
 \qquad
 L_i=\{H_k^c:K_i<H_k^c\leq H_i^c\}.
\]
The maximum exists on the path below $H_i^c$.
The $L_i$ are the portions belonging to just one selected
branch. Every source in $\downarrow I$ outside their union
lies below at least two selected members.

Give the labels of each used complete $B_i$, and of complete
auxiliary proofs attached to its path strictly above $K_i$,
one branch index $i$. Give other auxiliary proofs separate
indices. If an auxiliary at position $v$ supplies a source
in $L_i$, then that source is at most $v\leq H_i^c$, so
$v>K_i$ and the assignment is correct. Distinct selected
paths meet only at or below their corresponding $K_i$.
Consequently an active source vertex containing labels of
different branch indices must lie below at least two members
of $I$.

Let $n_i$ be the number of unprotected source-$H_i^c$
occurrences in $B_i$. In the portion of $F_0$ with index $i$,
at most $n_i-1$ remain. One was consumed, all other input
occurrences were carried once, and Lemma~\ref{ext:joint} supplied no
source at least $H_i^c$.

\paragraph{Sources below two selected members.}
If the current $F'$ has such an active source $H_q^c$, set
\[
             J_q=\{H_q^c\}\cup\{H_i^c\in I:H_q^c\parallel H_i^c\}.
\]
This antichain covers $I$ from below and has size strictly
less than $|I|$. Use the entire current $F'$ as the
$H_q^c$ premise, making active exactly its currently active
sources at most $H_q^c$. Temporarily protect its other
occurrences, while retaining all inherited protection.
For the other members of $J_q$ use fresh copies of the
original complete $B_i$, with their original active and
protected occurrences.

The smaller-size induction hypothesis applies. Substitute the
complete current proof at every used $F'$ leaf, and remove
only this invocation's temporary marks. By
\eqref{ext:cover}, newly supplied sources belong to $\Par(I)$.
Any remaining active bad source descends from an occurrence
of $F'$ protected temporarily for this invocation. The bad
part of each reused original $B_i$ was eliminated inside the
invocation; its original protected part remains protected.
Thus the set of active bad source names does not increase
and loses $H_q^c$. Repetition terminates.

A source in $L_i$ cannot be at most $H_q^c$, for it would
then lie below two members of $I$. Hence all these original
active occurrences remain passive through this part of the
construction. A temporarily protected occurrence below two
members is made active again on return and must be treated
in a subsequent invocation; it is not declared permanently
protected.

\paragraph{Multiplicity in a particular complete copy.}
The preceding recursive calls may copy $F'$ many times.
The required bound is therefore proved for one complete-copy
index, not for the total number of occurrences in the new proof.
In any completed smaller-size invocation, give each complete
input leaf its own index $a$. By its already proved conclusion,
every output source vertex is an initially protected descendant
or a new incomparable source. The former retains the labels
of one input leaf; the latter, by Lemma~\ref{ext:good-origin},
has only labels of one fresh auxiliary proof. Terminal vertices
have degree at most one. Thus no vertex of degree at least two
can have edges from two complete-copy indices. A connected
closed unit cannot contain edges of both indices: a path
changing indices would contain just such a vertex.

Name each active occurrence in an $L_i$ portion of $F_0$ by
$o$. Its descendants have records $(a,i,o)$, where $a$
records the entire sequence of complete copies. For fixed
$(a,i)$ their map to $o$ is injective. A passive occurrence
is carried once, a new copy changes $a$, and contraction
deletes one complete operand instead of combining histories
in the survivor. The closed-unit separation just proved
prevents collecting occurrences from several complete copies
of $F'$ in the same unit. Only smaller-size induction results
have been used here.

Let $F_1$ be the result after all active sources below two
selected members have been eliminated. The same argument
now works with the finer branch indices inside each complete
copy. Initially protected vertices have one branch index
from the outset and remain passive. New incomparable source
vertices have one fresh auxiliary index. All active vertices
with more than one branch index were below two selected
members and have been removed. A terminal vertex cannot
join different indices. Therefore every closed unit containing
an active bad occurrence belongs to one particular complete
copy of one $L_i$ portion. An edgeless unit has the index
of its single occurrence.

If $U$ is such a bad unit belonging to branch $i$, there is
no active source above $H_i^c$, and the count of source
$H_i^c$ is at most $n_i-1$. The injection to the named
occurrences of $F_0$ therefore gives
\begin{equation}\label{batch:unit-decrease}
                             \mu(U)<_{\rm lex}\mu(B_i).
\end{equation}
Arbitrarily many lower-rank sources do not affect this
strict comparison. Counts from different complete-copy
indices are not added in \eqref{batch:unit-decrease}.

\paragraph{The remaining individual closed units.}
Choose such a unit $U$ belonging to branch $i$, and let
$H_k^c$ be its highest active source. All active sources of
$U$ lie on $L_i$ and are at most $H_k^c$. Moreover,
$H_k^c\parallel H_j^c$ for every other member of $I$. Put
\[
                        J=\{H_k^c\}\cup(I\setminus\{H_i^c\}).
\]
Use $U$ as the complete $H_k^c$ premise, retaining inherited
protection and protecting its good occurrences. Use fresh
original $B_j$ for the remaining premises. The antichain
size is unchanged, but the vector sum in
\eqref{batch:measure} strictly decreases by
\eqref{batch:unit-decrease}. The inner induction gives a
finite derivation $\sigma$ with no new active bad output,
because $J$ covers $I$ from below.

Write the entire current root as $C\mid U$. If $\sigma$
uses $U$, Lemma~\ref{ext:composition} lifts it to a derivation
from $C\mid U$ and retains one complete copy of $C$.
Every other bad unit is retained exactly once. If $\sigma$
does not use $U$, its independent conclusion already has
only initially protected descendants and sources in
$\Par(I)$; return that whole conclusion. Otherwise process
the finite remaining list of bad units of $F_1$. Each
operation removes one member of that list and adds none.

Finally remove this invocation's temporary good-source marks.
The recursive calls decrease either antichain size or the
vector at fixed size; the intervening loops decrease finite
source supports or finite lists of units. All constructions
are finite. Every recursively declared cut set lies in
$\downarrow I$ and covers $I$ from below. Descendant cut
sets inherit this property. The used focus set may be
smaller, but its complete declaration still proves
\eqref{ext:upper-exclusion}. All contractions were the
passive complete-copy contractions of
Lemma~\ref{ext:composition} or already certified recursive
ones. Every retained root is nonempty and closed. This
proves the lemma.
\end{proof}

\begin{corollary}[Completion of the current selected set]
\label{batch:cover}
Fix complete $B_i$ as in Lemma~\ref{batch:finite}.
Let $F_0'\subseteq\downarrow I$ be an antichain, and for
each $H_k^c\in F_0'$ give a complete current input with a
nonempty set of distinguished source-$H_k^c$ occurrences.
Make those occurrences active and temporarily protect the
others. Then
\[
 J=F_0'\cup
     \{H_i^c\in I:(\forall H_k^c\in F_0')\
                              H_i^c\parallel H_k^c\}
\]
is an antichain covering $I$ with $|J|\leq|I|$.
The finite construction of Lemma~\ref{batch:finite}, using the original
$B_i$ for the added members, eliminates all the distinguished
occurrences and all active control occurrences, and supplies
new sources only in $\Par(I)$.
\end{corollary}
\begin{proof}
An original $H_i^c$ not added is comparable with some
$H_k^c\leq H_j^c\in I$. Antichainhood of $I$ forces
$H_k^c\leq H_i^c$, so $J$ covers $I$. Distinct members
of $F_0'$ cannot lie below the same $H_i^c$, since the
positions below $H_i^c$ form a chain. This proves the
cardinality bound. Apply Lemma~\ref{batch:finite} and
\eqref{ext:cover}.
\end{proof}

\begin{lemma}[Elimination of a specified current submultiset]
\label{batch:scoped-clearing}
Fix an antichain $I$ and the complete branch inputs $B_i$.
Every source of $B_i$ outside inherited protection $P$ is
at most $H_i^c$ or belongs to $\Par(I)$, and an occurrence
of source $H_i^c$ outside $P$ is present. Let $B$ be a complete current
closed hypersequent, and let $W$ be a finite specified
submultiset of its source occurrences, disjoint from all
inherited protected occurrences, with $h(W)\subseteq
\downarrow I$. There is a finite derivation from $B$ and
the fixed complete $B_i$ whose root contains no descendant
of any occurrence of $W$. Every output source is one of the following:
\begin{enumerate}[label=(\roman*)]
\item a descendant of an occurrence of $B\setminus W$;
\item an inherited protected descendant from a $B_i$;
\item a source incomparable with every $H_i^c\in I$.
\end{enumerate}
All inherited protection and all specified passive occurrence
correspondences are preserved. Only temporary marks introduced
by this construction are removed.
\end{lemma}
\begin{proof}
For $W=\varnothing$ retain the whole input. Otherwise choose
$H_s^c\in h(W)$ and put
\[
 W_s=\{o\in W:h(o)=H_s^c\},\qquad
 J_s=\{H_s^c\}\cup\{H_i^c\in I:H_s^c\parallel H_i^c\}.
\]
This antichain covers $I$. Use the entire $B$ as its
$H_s^c$ premise, activating exactly $W_s$ and temporarily
protecting all other occurrences. Do not remove inherited
marks. The other inputs are fresh copies of the fixed
original $B_i$, with every non-$P$ bad occurrence active.
Temporarily protect every remaining control occurrence whose
source belongs to $\Par(I)$, keeping all inherited $P$ marks.
Thus every unprotected control source is at most its own
selected source, as required by Lemma~\ref{batch:finite}.
Lemma~\ref{batch:finite} applies to these complete inputs.

The output has only descendants of $B\setminus W_s$,
descendants of the control inputs' initial protection,
and sources in $\Par(J_s)\subseteq\Par(I)$. The middle
class lies in inherited $P$ or in $\Par(I)$. Transfer the
current selection mark only to descendants of
$W\setminus W_s$ and remove this invocation's temporary
protection, including the temporary marks on good control
sources. Those sources and their passive descendants remain
in $\Par(I)$. The next selected submultiset $W'$ satisfies
\begin{equation}\label{batch:duty-support}
                       h(W')\subseteq h(W)\setminus\{H_s^c\}.
\end{equation}
This does not claim that every occurrence of source $H_s^c$
has vanished from the whole root. A different future or
inherited occurrence of that source may remain.

After at most the initial $|h(W)|$ applications,
\eqref{batch:duty-support} leaves no selected occurrence.
Every constituent application is finite by the independent
double induction. Reused control inputs cannot reintroduce
a discharged current occurrence: their bad sources are
eliminated inside that application, and their inherited
protected occurrences never acquire its selection mark.
If the current $B$ input is unused, none of its selected
occurrences has an output descendant and the independent
whole result already satisfies the conclusion.

The possibly nonclosed $W_s$ is never a hypothesis. All
substitutions use the entire closed $B$. Complete-copy
contractions preserve the actual occurrence and protection
correspondences, so a discharged occurrence cannot be
identified with a different future occurrence of the same
source. This proves every assertion.
\end{proof}
In Stage~1, the inherited $P$ and the present right-background
mark $Q$ are both protected in the current $B$. The fixed
control inputs $B_i$ carry only their actual inherited $P$,
not an artificially added $Q$ on their bad occurrences.
This is why the $B_i$ must remain explicit permitted inputs;
they cannot be recovered by reversing a contraction on $B$.
When an outer protection is eventually removed, its surviving
occurrences receive their outer responsibilities afresh.
Expired temporary marks are not inherited protection.

\begin{construction}[The final boundary of one branch]\label{one:the-final-boundary-of-one-branch}
At the root returned by Construction~\ref{one:single}, contract only complete
passive closed copies related by one common label bijection
and the required occurrence correspondence. When there is
no such contraction, insert the transparent $(ID_\Omega)$
boundary. Denote the result and derivation by
$G_I^\star,\tau_I^\star$.
\end{construction}
\begin{lemma}[Conclusion of one-branch separation]\label{one:conclusion-of-one-branch-separation}
The derivation $\tau_I^\star$ has the conclusion of
Lemma~\ref{one:termination} and consists of the elimination rules and
the witnessed contractions or identities of Construction~\ref{one:the-final-boundary-of-one-branch}.
\end{lemma}
\begin{proof}
This follows
from the construction: the contractions remove passive copies
without changing any surviving source or decoration.
\end{proof}

For a current derivation, the descendants of a specified occurrence
are defined by composing its actual occurrence correspondences.
The notation $\tau_{I\{G':H'\}}$ denotes an original rule-pattern
extraction together with its actual complete premise. The occurrence
submultiset $H'$ specifies retained positions inside that premise;
it is not itself a premise unless it is the specified complete
closed hypersequent.

Lemma~\ref{one:low} removes all unprotected lower sources. Lemma~\ref{batch:finite}
handles all current copies, and Lemma~\ref{batch:scoped-clearing} clears precisely the
actual occurrences currently due at one boundary. Whenever a closed
unit is processed inside a larger complete root, Lemma~\ref{ext:composition}
retains one complete passive copy of its closed complement.

\begin{definition}[Skeleton and transparent boundaries]\label{one:skeleton-and-transparent-boundaries}
Collapse each complete actual elimination derivation to
one rule with its used complete premises, retaining its
declared-cut record separately. Keep actual contractions
as boundaries and insert a transparent identity boundary
after every elimination rule and at the root.
The resulting finite tree is denoted $\overline{\tau_I^\star}$.
\end{definition}
For Construction~\ref{one:single} followed by Construction~\ref{one:the-final-boundary-of-one-branch} this skeleton
is linear because all its elimination rules
have one premise. The supplementary finite construction
of Lemma~\ref{batch:finite} can have several premises. In either case each module
between successive refined boundaries contains at most
one elimination rule.

Constructions~\ref{one:single} and~\ref{one:the-final-boundary-of-one-branch} constitute the \emph{separation algorithm
of one branch}; Construction~\ref{one:relative} is \emph{separation along $H$}.
The finite procedures of Lemma~\ref{batch:finite}, Corollary~\ref{batch:cover}, and Lemma~\ref{batch:scoped-clearing} are used within
the Replace step of the two-stage construction in Section~\ref{sec:multiple}.

\section{Separation of multiple branches}
\label{sec:multiple}

In this section, let $I=\{H_{i_1}^c,\cdots,H_{i_m}^c\}\subseteq\{H_1^c,\cdots,H_N^c\}$ such that $H_{i_k}^c\parallel H_{i_l}^c$ for all $1\leq k<l\leq m$.
We will generalize the separation algorithm of one branch to that of multiple branches. Roughly speaking, we give an algorithm to eliminate all $S_j^c\in G\mid G^*$ satisfying $H_j^c\leq H_{i_k}^c$ for some $H_{i_k}^c\in I$.
Throughout this section, $I$ is nonempty.
\begin{definition}[The sources to be separated]
\label{stage:downset}
\[
 \overline I:=\{H_j^c:H_j^c\leq H_i^c\text{ for some }H_i^c\in I\}.
\]
A source occurrence $S_{ju}^c$ is \emph{separated from $I$} if
$H_j^c\parallel H_i^c$ for every $H_i^c\in I$. A terminal occurrence has no source to be separated. An inherited protected submultiset is denoted by $P$; it consists of specified occurrences, with marks transferred to their actual copies. Statements about sources being separated will concern occurrences outside $P$ unless otherwise stated.
\end{definition}
The same source may occur in $P$ and outside $P$. These are distinct occurrences with distinct roles. Protection does not make a source incomparable with $I$.

\subsection{Separation of multiple branches}

\begin{theorem}[Separation of multiple branches]
\label{stage:separation}
For each $H_i^c\in I$, let $B_i$ be a nonempty complete closed hypersequent in $\mathcal E(G\mid G^*)$. Outside its specified inherited protected occurrences $P$, suppose that every source in $B_i$ either is at most $H_i^c$ or is incomparable with every member of $I$, and that $B_i$ contains an unprotected occurrence of source $H_i^c$.
There are a nonempty closed hypersequent $G_I^\star\in\mathcal E(G\mid G^*)$ and a finite derivation
\[
             \frac{(B_i)_{H_i^c\in I}}{G_I^\star}
                         \langle\tau_I^\star\rangle
\]
in $GL_\Omega^+$, with arbitrary finite fresh uses of the complete displayed premises, satisfying the following four conditions.
\begin{enumerate}[label=(\roman*)]
\item Every elementary elimination used in the new derivation has an actual nonempty set of used source positions $I_{\mathbf j}\subseteq\overline I$, with $|I_{\mathbf j}|\le |I|$. These positions are pairwise incomparable. Its separately recorded original declared cuts certify that every newly supplied principal source satisfies
\begin{equation}
            H_i^c\not\le H_j^c\qquad(H_i^c\in I).
            \label{stage:upper-exclusion}
\end{equation}
Every actual contraction identifies complete passive closed copies by a common label bijection preserving the source, permanent-position and current occurrence data.
\item The derivation has a finite tree of elementary eliminations and structural boundaries. Each used input background has its specified occurrence correspondence through its elimination. The current predecessor and background occurrences needed for a continuation are related to old occurrences by source- and permanent-position-preserving maps; these maps may be many-to-one. Newly supplied separated occurrences need no old continuation address. Identity boundaries are placed after elementary eliminations, and no inverse contraction is used.
\item In the induction step, with $K=H_I^V$, the fourth operation separates all currently unprotected sources at most $K$ at each processed boundary. Protected parameters are carried unchanged by that operation and are dealt with in the stage where their protection is released.
\item Every source occurrence $S_{ju}^c$ of $G_I^\star$ is either an actual descendant of an inherited $P$-occurrence, or satisfies
\begin{equation}
                    H_j^c\parallel H_i^c
                          \qquad(H_i^c\in I).
                    \label{stage:final-exclusion}
\end{equation}
Every occurrence retains its source or original terminal type, including when all its permanent positions contain constants.
\end{enumerate}
The construction is the two-stage construction with the five operations given below.
\end{theorem}

In particular, the actual premise list of an elementary elimination contains only inputs used in its derivation. Its declared cut set may be larger. Coverage of $I$ from below is a property of that declaration; it is not asserted of a list from which unused premises have been removed. This distinction will be used both in replacement formulas and in proving~\eqref{stage:upper-exclusion}.

The maps below assign an occurrence in a completed smaller derivation to each specified current occurrence. Several current occurrences can have the same image. Each substitution uses the complete current root, its actual derivation and its occurrence correspondence.

The relative form is needed later in the proof of Lemma~\ref{global:source-empty}: an input already separated from one family may contain sources that must remain protected during separation from another family. The unprotected version is the special case $P=\varnothing$.

\subsection{Induction, the three cases, and the structural lemmas}

We prove Theorem~\ref{stage:separation} by induction on $|I|$, with all four clauses as induction requirements. For $I=\{H_i^c\}$, use the relative single-branch construction of Section~\ref{sec:onebranch}. At each step select a highest current unprotected source $H_s^c\le H_i^c$ and one actual occurrence. The new comparable sources are strictly below $H_s^c$, so the high-rank-first count vector strictly decreases. Inherited protection is retained, and newly supplied incomparable sources are carried passively. The construction terminates with~\eqref{stage:final-exclusion}.
Moreover, $H_s^c\not\le H_j^c$ implies $H_i^c\not\le H_j^c$, since $H_s^c\le H_i^c$. This proves clause~(i). Insert identity boundaries after these elementary eliminations; clauses~(ii) and~(iii) then have the stated relative interpretation.

For $|I|\ge2$, let
\begin{equation}
 \frac{G'\mid S'\qquad G''\mid S''}{G'\mid G''\mid H'}(II)
       \quad\text{in }\tau^*,\qquad K:=H_I^V=G'\mid G''\mid H'.
       \label{stage:common-rule}
\end{equation}
The source positions in the left and right premise subtrees give a partition
$I=I_l\mathbin{\dot\cup}I_r$, with both parts nonempty. The induction hypothesis gives actual derivations $\tau_{I_l}^\star$ and $\tau_{I_r}^\star$ from their respective complete branch premises. Their permitted initial background outside their own downward source sets is already incomparable with all of $I$.
An elementary elimination is called \emph{high} if all its actual used source positions are strictly above $K$; it is \emph{low} if some such position is at most $K$.

For a high elimination on the left, the condition
\[
                    S'\in\langle G'\mid S'\rangle_{I_{\mathbf j_l}}
\]
means that the left focus of the prepared tree is retained by its extracted derivation at~\eqref{stage:common-rule}. We call this a \emph{crossing elimination}. Define the right-hand condition symmetrically. Crossing is determined by the retained focus in this extraction. Additional current input background has no effect on this condition.

\begin{lemma}[Exclusion for a noncrossing elimination]
\label{stage:noncrossing}
A high left elimination not retaining $S'$ at~\eqref{stage:common-rule} supplies no new source in the right subtree strictly above $K$. The symmetric assertion holds on the right.
\end{lemma}
\begin{proof}
At $K$, the retained left part is background and the complete right premise is not imported. If a frozen occurrence of source $H_j^c$ is supplied from the right subtree, its freezing position $b$ satisfies $H_j^c\le b$. For $H_j^c$ strictly above $K$ in the right subtree, $b$ also belongs to that discarded region. It cannot enter from an auxiliary subtree attached below $K$, because that subtree is disjoint from the discarded region. A frozen occurrence first encountered on the common path below $K$ has source at most its freezing position, hence at most $K$. These possibilities exhaust the new supplies.
\end{proof}

\begin{lemma}[Intersection for two actual crossing eliminations]
\label{stage:intersection}
Suppose that legal left and right eliminations retain $S'$ and $S''$, respectively, at~\eqref{stage:common-rule}. The original occurrences in the principal part of their joint elimination are contained in the intersection of the principal occurrence sets of the two separate eliminations. Actual input backgrounds are transported separately.
\end{lemma}
\begin{proof}
Let the retained original premise backgrounds at $K$ be $L\subseteq G'$ and $R\subseteq G''$. The two separate retained conclusions at that inference are
\[
          L\mid G''\mid H',\qquad G'\mid R\mid H',
\]
and the joint conclusion is $L\mid R\mid H'$, their intersection as sets of original occurrences.
Follow the common contraction-free suffix of $\tau^*$. At a unary rule the focus is in the intersection exactly when it is retained on both sides; otherwise only common background passes. At a binary rule the auxiliary premise lies outside the current path. If both retained parts contain the focus, they import the same original auxiliary region and principal conclusion. If one omits the focus, it passes only background and imports neither. Induction along the suffix gives the assertion; any later selection of a whole passive branch can only reduce the original principal set.
Fresh labels and allowed changes at permanent positions preserve the correspondence to original occurrences. The complete supplied backgrounds have their own occurrence correspondence and are not intersected. The two displayed crossing conditions ensure that the joint extraction uses the same common suffix.
\end{proof}
A noncrossing left elimination satisfies~\eqref{stage:upper-exclusion} for $I_l$ by induction and for $I_r$ by Lemma~\ref{stage:noncrossing}. A joint crossing elimination satisfies it for both sides by Lemma~\ref{stage:intersection}. Consequently, any newly supplied source comparable with $I$ in these cases belongs to $\overline I$.

\paragraph{Uniform treatment of the three cases.}
The three crossing configurations are distinguished for source-exclusion
arguments. In the present construction all of them use the same two-stage construction
below, with Delete, Update, Replace, Separation along $H_I^V$, and Put back
in each stage. There is no separate instruction to return either smaller
derivation unchanged.

\paragraph{Case 1.}
If no high elimination of $\tau_{I_l}^\star$ crosses $K$, the left
noncrossing lemma supplies the exclusion facts needed for the right
subtree. The corresponding local steps of the uniform construction use
the noncrossing branch. Low, absent-predecessor and structural modules
still return complete current inputs through the stated five operations.

\paragraph{Case 2.}
If no high elimination of $\tau_{I_r}^\star$ crosses $K$, use the symmetric
noncrossing exclusion facts. The same uniform construction is used;
no equality with the unchanged right derivation is required.

\paragraph{Case 3 and the uniform construction.}
When both smaller derivations have crossing high eliminations, their
actual joint replacements use Lemma~\ref{stage:intersection}.
For each crossing right elimination $\tau_{I_{\mathbf j_r}}^*$ encountered
by Stage~2, Stage~1 constructs the complete relative derivation denoted by
$\tau_{I_l}^\star(\tau_{I_{\mathbf j_r}}^*)$. Stage~2 then constructs
\[
 \tau_I^\star:=\tau_{I_r}^\star
       \bigl(\tau_{I_l}^\star(\tau_{I_{\mathbf j_r}}^*)\bigr).
\]
This notation denotes the actual recursive construction and also applies
to the noncrossing configurations above. A joint crossing branch is used
only when its actual retained foci are present; all other branches follow
the noncrossing, low, missing or structural clauses below.
Each construction takes current complete right premises and the fixed
complete controls $(B_i)_{H_i^c\in I}$ as explicit arguments. Old trees,
incoming maps and completed smaller histories are generated by the
induction, not additional assumptions concerning future returns.

\begin{notation}[Current premises and predecessor families]
\label{stage:current-premises}
At a current use of an old elementary elimination with focus occurrences $f_1,\ldots,f_v$, write its complete current premises as
\begin{equation}
 B_k^{(q)}
   =G_{bk}^{(q)}\mid\{S_{j_k u}^c:u\in A_k^{(q)}\},
 \qquad
 A_k^{(q)}=\{u:\alpha_k^{(q)}(S_{j_k u}^c)=f_k\}.
 \label{stage:current-input}
\end{equation}
Here $\alpha_k^{(q)}$ is the current occurrence correspondence, the displayed family is the entire current family of predecessors of $f_k$, and the complement $G_{bk}^{(q)}$ contains all other occurrences. The \emph{whole} $B_k^{(q)}$ is closed. Neither its displayed predecessor family nor its complement is assumed closed. Different $u$ may have different permitted decorations of the same source type.
\end{notation}
If $A_k^{(q)}$ is empty, we retain the entire proved premise $B_k^{(q)}$ as specified below. If it is nonempty, one occurrence is used as the focus and all other members are processed as current obligations. The replacement is a derivation on the complete premises~\eqref{stage:current-input}.

\begin{lemma}[Used frontiers]
\label{stage:frontier}
The tree of elementary eliminations is finite. Each actual used frontier is an antichain in $\overline I$ of size at most $|I|$. If it contains $H_s^c\le K$, then it is the singleton $\{H_s^c\}$. In particular, an elementary elimination with at least two used premises is high.
\end{lemma}
\begin{proof}
Finiteness and the frontier bounds are induction requirements and hold for the elementary and finite supplementary constructions. For the singleton assertion, take another frontier member $H_f^c\le H_i^c\in I$. Both $H_s^c\le K\le H_i^c$ and $H_f^c\le H_i^c$ lie on the same root path, so they are comparable. Antichainhood forces $H_f^c=H_s^c$.
\end{proof}

\begin{definition}[Refined modules]
\label{stage:modules}
Expand a completed smaller derivation into its finite tree of elementary eliminations, common-copy contractions and identities. Place an identity boundary after each elementary elimination and at the root; every contraction is also a boundary. A module $\tau_{I:H}^\star$ is the part between one such lower boundary and its immediate upper boundaries. It contains at most one elementary elimination. Consecutive structural boundaries give a module with none.
\end{definition}
All boundary insertions are identities on whole hypersequents. They do not alter the logical derivation. The finite boundary set is fixed when a stage begins; it is processed in postorder. A newly inserted complete local separation is not added to the same processing list. In a later parent induction step, the completed finite derivation may be expanded and refined again.

\begin{lemma}[Deletion of a low module]
\label{stage:low}
A low refined module has one complete input. Removing its elementary elimination retains that entire input derivation. Relative separation along $K$ gives a finite replacement eliminating all unprotected sources at most $K$. Any surviving high occurrence comparable with $I$ is an input-background descendant and retains its old continuation correspondence.
\end{lemma}
\begin{proof}
The unique input follows from Lemma~\ref{stage:frontier}. Repeatedly apply single-source extraction to one occurrence of a highest unprotected source $H_u^c\le K$. A new source $H_v^c$ satisfies $H_u^c\not\le H_v^c$. If comparable with $K$, it must satisfy $H_v^c<H_u^c$; otherwise it is incomparable with every member of $I$. Thus the high-rank-first count vector strictly decreases. Protected occurrences remain background, and the procedure is the relative separation of Construction~\ref{one:relative}.
The deleted elimination could not newly supply a source $H_v^c\ge K$, since its selected source $H_s^c\le K$ would then satisfy $H_s^c\le H_v^c$. Therefore a surviving high comparable occurrence was background already and has its original background correspondence.
\end{proof}

\begin{lemma}[Continuation of a current occurrence]
\label{stage:continuation}
In a completed smaller derivation, an unprotected source occurrence comparable with one of its target branches has a unique finite background route to a later focus. If a contraction is encountered, its specified source-preserving occurrence correspondence is used. The route cannot end at the old root.
\end{lemma}
\begin{proof}
Follow the occurrence towards the root while it remains background; at a contraction follow its chosen matching to the survivor. Each step has one specified successor, and the derivation is finite. If no later focus is reached, the route ends in an unprotected root occurrence of the same source. This contradicts clause~(iv) for the completed smaller derivation. The common-copy maps preserve protection marks and source types, including types with no marked positions, so the contradiction also applies after repeated contraction.
\end{proof}
Thus every remaining current predecessor has a future distinguished occurrence. For each newly supplied comparable occurrence, the construction below specifies an old principal occurrence as the starting point of its continuation route.

\subsection{Stage 1: construction of \texorpdfstring{$\tau_{I_l}^\star(\tau_{I_{\mathbf j_r}}^*)$}{the modified left derivation}}
\label{stage:first}

Fix one crossing right elimination $\tau_{I_{\mathbf j_r}}^*$ from the completed $\tau_{I_r}^\star$. Its current complete inputs are denoted by $B_{rk}$ and their nonempty predecessor sets by $A_{rk}$, for $1\le k\le v$. Empty sets will be dealt with before a Stage~1 call. The full notation for the construction is
\begin{equation}
 \tau_{I_l}^\star(\tau_{I_{\mathbf j_r}}^*;
          (B_{rk},A_{rk})_{k=1}^{v};(B_i)_{H_i^c\in I}).
 \label{stage:signature}
\end{equation}
The left branch premises are those of the fixed derivation $\tau_{I_l}^\star$. Repeated appearances of a complete premise mean fresh copies of that permitted hypothesis. The right inputs in~\eqref{stage:signature} are the current inputs supplied by Stage~2, while the last family consists of the fixed original controls.

At each actual use of $B_{rk}$, mark as $Q$ precisely its non-predecessor background
\begin{equation}
               Q_{rk}=B_{rk}\setminus
                       \{S_{j_{rk}u}^c:u\in A_{rk}\}.
               \label{stage:right-parameter}
\end{equation}
Inherited $P$-marks remain present. The predecessor occurrences are outside $P$ and are never assigned the new $Q$-mark. Each fresh use has its own copying index. These markings describe component occurrences; $Q_{rk}$ is not used as a separate closed hypothesis.

Let $\tau_{I_l}^{\star(q)}$ denote the partially rebuilt tree after $q$ original refined boundaries have been processed. Completed upper parts are actual derivations. Unprocessed lower parts are retained extraction descriptions awaiting their new premises; they are not asserted to be legal derivations with their old conclusion formulas unchanged. At a completed old node $H$, let $B_H^{(q)}$ be the actual returned root. Its unprotected, non-$Q$ occurrences not separated from $I$ carry a map
\begin{equation}
 \alpha_H^{(q)}:
 \{o\in\Occ(B_H^{(q)}):o\notin P\cup Q,
                  \ o\text{ is not separated from }I\}
        \longrightarrow\Occ(H).
 \label{stage:left-map}
\end{equation}
Their sources lie in $\overline {I_l}$, their images are outside $P$, and the map preserves source and permanent positions. Lemma~\ref{stage:continuation} supplies their later distinguished occurrences. Current roots may have several occurrences with the same image.

Number the fixed finite boundary list in postorder, including the identity boundaries of Definition~\ref{stage:modules}. A mark records completion of a selected boundary. Contractions created inside a completed local separation do not receive new positions in this list.

\paragraph{Step 1 (Delete).}
Choose the next old refined boundary $H_{q+1}$ in postorder and remove its module $\tau_{I_l:H_{q+1}}^\star$ from the part awaiting reconstruction. Retain the actual complete derivations already returned at its upper boundaries:
\[
             \bigl\{\Pi_k^{(q)}:\ \mathcal B_k
                       \vdash B_k^{(q)}\bigr\}_{k=1}^{w}.
\]
Here $\mathcal B_k$ denotes the complete hypotheses actually used by that prefix. If the module is low, Lemma~\ref{stage:low} gives $w=1$; retain the input proof $\Pi_1^{(q)}$ in its entirety and set $R_q^{\mathrm{cl}}=B_1^{(q)}$. Update records this complete root, and Replace makes no further inference before Step~4. If the module is high, retain its old elementary elimination and its original occurrence correspondence for Step~3. A zero-elimination module is handled by Step~2.

\paragraph{Step 2 (Update).}
Replace every old upper-premise formula of the removed module by the corresponding actual $B_k^{(q)}$ and its proof $\Pi_k^{(q)}$. At an old contraction boundary
\[
        \frac{H^-}{H^+}\langle EC_\Omega\rangle,
             \qquad \kappa:\Occ(H^-)\longrightarrow\Occ(H^+),
\]
we always have the legal current alternative
\begin{equation}
 \frac{B^{(q)}}{B^{(q)}}\langle ID_\Omega\rangle,
       \qquad \alpha^+=\kappa\circ\alpha^-.
       \label{stage:update-identity}
\end{equation}
We perform a current contraction only if its actual operands are complete closed common copies and the common correspondence also preserves their source, permanent-position, protection and continuation records. Then the current quotient map is included in~\eqref{stage:update-identity}. It is not inferred from the old formula that the two rebuilt operands still coincide.

For an elementary elimination, write each actual input as in~\eqref{stage:current-input}. These complete roots, their occurrence maps, and their current predecessor sets are the updated data. Step~3 constructs the new root. For a zero-elimination module, let $R_q^{\mathrm{cl}}$ be the whole root supplied by the structural operation just described; Replace makes no further inference before Step~4. Throughout, the inherited $P$-marks and this Stage~1 call's $Q$-marks are preserved.

\paragraph{Step 3 (Replace).}
\emph{An absent current focus.}
For a high module, if some predecessor set $A_k^{(q)}$ of the old left elementary elimination is empty, return the whole proof $\Pi_k^{(q)}$ of $B_k^{(q)}$, set $R_q^{\mathrm{cl}}=B_k^{(q)}$, and leave the competing input proofs unused in this replacement. Every current nonparameter occurrence not separated from $I$ maps to an old background occurrence, because none maps to the old focus on that selected side. Its old background correspondence gives the output map~\eqref{stage:left-map}. No new right input is used in this case. Only actual used premises were included in the stored elementary elimination, so the selected background has an old output correspondence.

\emph{Present current foci.}
For a high module with every current predecessor set nonempty, choose one $u_k\in A_k^{(q)}$ at each left input. If the old left elimination is noncrossing, replay that elimination on these actual occurrences. If it crosses $K$, join it with the fixed right elimination at~\eqref{stage:common-rule}, choosing one predecessor at each used right input. Use fresh labels for whole inputs and whole auxiliary proofs.

Let $U_l$ and $U_r$ be the left and right inputs actually used by the resulting extraction; $U_r=\varnothing$ in a noncrossing replacement. With $N_q$ its newly supplied principal part, the actual rule has the form
\begin{equation}
 \frac{(B_k^{(q)})_{k\in U_l}\qquad(B_{rk}^{[a_k]})_{k\in U_r}}
 {R_q:=
   \mathop{\mid}_{k\in U_l}
       \bigl(B_k^{(q)}\setminus\{S_{j_k u_k}^c\}\bigr)
   \mid
   \mathop{\mid}_{k\in U_r}
       \bigl(B_{rk}^{[a_k]}\setminus\{S_{j_{rk}u_k}^c\}\bigr)
   \mid N_q}
       \langle\tau_{I_{\mathbf j}}^*\rangle .
 \label{stage:raw-left}
\end{equation}
The superscript $[a_k]$ records the fresh use of a complete right input. The difference notation in this displayed conclusion means that a focus is consumed by this actual legal inference; it is not an inference projecting that difference as an independent premise. All remaining background of every used input occurs once. A wholly unused input contributes no occurrences.

For a crossing replacement, Lemma~\ref{stage:intersection} gives a correspondence from its new principal occurrences to old principal occurrences on the left. For a noncrossing replacement the original correspondence is immediate. Lemma~\ref{stage:noncrossing} and the induction hypotheses give~\eqref{stage:upper-exclusion} for $I$ in both cases.

Let $W_q$ consist of the following actual occurrences in $R_q$:
\begin{enumerate}[label=(\alph*)]
\item every unchosen predecessor of a used old focus, on either side, for each actual copying index;
\item every new unprotected principal source occurrence in $N_q$ which is not separated from $I$ and whose source is not in $\overline {I_l}$.
\end{enumerate}
All their sources lie in $\overline I$. The occurrences in (b) have no left continuation and must be dealt with at this producing boundary. A new unprotected principal source in $\overline {I_l}$ instead has the old left principal occurrence supplied by the preceding correspondence; Lemma~\ref{stage:continuation} gives its later distinguished occurrence.
Apply the finite relative clearing lemma to the \emph{whole} $R_q$:
\begin{equation}
 \frac{R_q\qquad(B_i)_{H_i^c\in I}}{R_q^{\mathrm{cl}}}
          \langle\mathcal L_{I,W_q}\rangle .
 \label{stage:left-clearing}
\end{equation}
The notation $\mathcal L_{I,W_q}$ denotes the already proved derivation of Lemma~\ref{batch:scoped-clearing}; it introduces no new primitive rule. The fixed controls are explicit, and every non-$P$ bad control occurrence is active within the corresponding finite batch call. Temporarily retain the other future occurrences, together with all $P$- and $Q$-occurrences.

Every surviving comparable source outside $P\cup Q$ in $R_q^{\mathrm{cl}}$ is consequently a copying descendant of an old left occurrence with its recorded continuation. Newly supplied unprotected sources are incomparable with every member of $I$. No descendant of a used current obligation in $W_q$ remains. These conclusions hold even when the number of copies grows; the finite source support of the current obligations strictly decreases in the local clearing lemma.

\paragraph{Step 4 (Separation along \texorpdfstring{$H_I^V$}{the common boundary}).}
Apply relative separation along $K=H_I^V$ to the actual root returned by Step~3, or to the entire unique input retained from a low module:
\begin{equation}
 \frac{R_q^{\mathrm{cl}}}{\widehat G_{q+1}}
          \langle\tau_{K:R_q^{\mathrm{cl}}}^{\star}\rangle_P^{\,Q}.
 \label{stage:left-low}
\end{equation}
The subscripts here only record that the inherited $P$ and this call's right parameters $Q$ stay protected. The operation removes all other sources at most $K$ by Lemma~\ref{stage:low}. Its new unprotected source occurrences are incomparable with $I$, and every surviving high comparable occurrence retains its old background correspondence. It may remove a future low focus early; its predecessor set is then empty when that later boundary is reached.

\paragraph{Step 5 (Put back).}
Insert the completed derivation with actual root $\widehat G_{q+1}$ at the removed module. End it by identity, or by a currently verified common-copy contraction:
\begin{equation}
 \mathcal B\ \vdash\ \widehat G_{q+1}
       \quad\longmapsto\quad
 \mathcal B\ \vdash\ G_{q+1}^{(q+1)}.
 \label{stage:left-putback}
\end{equation}
The latter is the new complete root supplied to the next unprocessed part. A proof is substituted only at a leaf with the same actual root, and all its internal labels are freshened as necessary. Mark this old boundary processed and denote the partial reconstruction by $\tau_{I_l}^{\star(q+1)}$. Lower formulas awaiting reconstruction are allowed to change; the old contracted conclusion is not held fixed while its premise changes.

The three induction assertions now read as follows:
\begin{enumerate}[label=(\alph*)]
\item The next selected old module has been rebuilt from its actual complete upper proofs. The remaining old boundary order is unchanged; unprocessed lower formulas are descriptions awaiting their inputs.
\item The inserted part, including its current final identity or witnessed contraction, is an actual $GL_\Omega^+$ derivation of $G_{q+1}^{(q+1)}$.
\item Every occurrence in $G_{q+1}^{(q+1)}$ outside $P\cup Q$ whose source is not separated from $I$ lies in the domain of the source-preserving map $\alpha_{H_{q+1}}^{(q+1)}$ of~\eqref{stage:left-map}. Its source lies in $\overline {I_l}$ and its image has the old continuation just proved.
\end{enumerate}
Step~2 proves the structural transfer, Step~3 proves the exhaustion of current focus predecessors, and Step~4 proves the low-source assertion. These verifications establish all three assertions after the next boundary has been processed.

\begin{proposition}[The conclusion supplied by Stage 1]
\label{stage:first-interface}
Construction~\eqref{stage:signature} terminates in a finite complete derivation in $GL_\Omega^+$. Every source occurrence in its root is either a descendant of inherited $P$, a descendant of a non-predecessor background occurrence of an actually used right input, or has source incomparable with every member of $I$. Every predecessor in a used right focus family is consumed; an unused right input contributes none.
\end{proposition}
\begin{proof}
Induct over the fixed refined boundaries of the old left derivation. At its branch inputs, every unprotected comparable source is at most a member of $I_l$, and the identity map starts~\eqref{stage:left-map}. Update transports the maps through old source-preserving contraction correspondences, even when the actual boundary becomes identity. A missing predecessor family selects a whole input and retains only old background correspondences. A present family is consumed once in~\eqref{stage:raw-left}; all its other current predecessors are in $W_q$ and are removed by~\eqref{stage:left-clearing}. New principal sources outside the left domain are cleared at the same boundary, while those inside it receive old left principal occurrences and finite continuation routes. Step~4 removes the remaining low comparable sources.
Thus~\eqref{stage:left-map} holds after every completed boundary. At the old left root, a remaining source in its domain would map to an unprotected old root occurrence of source in $\overline {I_l}$. Clause~(iv) for $\tau_{I_l}^\star$ excludes this. Every right input use has separately registered its predecessor family, so such an occurrence cannot be hidden among the right parameters $Q$. This proves the asserted root classification and consumption.
The boundary list is finite. Each local clearing terminates by its finite source support and the independent batch induction; each low separation terminates by its source-count vector. Inserted completed derivations are not re-enqueued in this stage. Common fresh copying and complete substitution preserve legality and all required occurrence correspondences. Hence the whole construction is finite.
\end{proof}

A convenient schematic rule is
\begin{equation}
 \frac{(B_i)_{H_i^c\in I_l}\qquad
       (B_{rk},A_{rk})_{k=1}^{v}\qquad(B_i)_{H_i^c\in I}}
      {G_{I_l}^\star(\tau_{I_{\mathbf j_r}}^*;
                    (B_{rk},A_{rk})_k;(B_i)_i)}
 \Bigl\langle\tau_{I_l}^\star(\tau_{I_{\mathbf j_r}}^*)\Bigr\rangle .
 \label{stage:encapsulated}
\end{equation}
Its meaning is a finite derived rule with the output classification of Proposition~\ref{stage:first-interface}. The new elimination rules satisfy~\eqref{stage:upper-exclusion}: replayed or joint rules do so by the two local exclusion lemmas; local clearing rules do so because their declared cuts cover $I$ from below; low rules do so because their source is at most $K$. Complete supplied prefixes retain their own data and are not new principal supplies of this suffix.

\subsection{Stage 2: construction of \texorpdfstring{$\tau_{I_r}^\star(\tau_{I_l}^\star(\tau_{I_{\mathbf j_r}}^*))$}{the final right derivation}}
\label{stage:second}

Process the refined boundaries of the completed right derivation $\tau_{I_r}^\star$ in postorder. At an old node $H$, let $B_H^{(q)}$ be its actual current root. Maintain a map
\begin{equation}
 \rho_H^{(q)}:
 \{o\in\Occ(B_H^{(q)}):o\notin P,
                   \ o\text{ is not separated from }I\}
              \longrightarrow\Occ(H),
 \label{stage:rho}
\end{equation}
preserving sources and permanent positions, with image outside $P$. Every source in its domain lies in $\overline {I_r}$. Safe new occurrences need no old address; inherited protected occurrences are recorded separately. At branch inputs the actual identity maps satisfy these conditions.

\paragraph{Step 1 (Delete).}
Remove the next old module $\tau_{I_r:H_{q+1}}^\star$ and retain all complete proofs returned at its upper boundaries. Their actual roots and maps are
\[
                 (B_k^{(q)},\rho_k^{(q)})_{k=1}^{w}.
\]
For a low module, retain its unique complete input as $R_q$; Update records this root and Replace makes no further inference before Step~4. For a zero-elimination module, use Step~2. A high module retains its original elementary elimination description, including its actually used premise list and declared cuts.

\paragraph{Step 2 (Update).}
Use the current roots $B_k^{(q)}$ in place of the old upper hypersequents. At an old contraction with occurrence quotient $\kappa$, identity is always an available actual boundary, with
\begin{equation}
                   B^{(q)}\longmapsto B^{(q)},
                         \qquad \rho^+=\kappa\circ\rho^-.
                   \label{stage:right-update}
\end{equation}
A current contraction requires a current complete common-copy witness. For a zero-elimination module, set $R_q$ to the resulting complete root; Replace makes no further inference before Step~4. For a high elementary elimination with old foci $f_k$, compute the full current predecessor families
\begin{equation}
 A_k^{(q)}=\{u:\rho_k^{(q)}(S_{j_k u}^c)=f_k\},
 \qquad B_k^{(q)}=G_{bk}^{(q)}\mid\{S_{j_k u}^c:u\in A_k^{(q)}\}.
 \label{stage:right-families}
\end{equation}
Every old focus under consideration has source in $\overline {I_r}$ and is outside $P$. Therefore all its actual unprotected predecessors are in the domain of~\eqref{stage:rho}; none is omitted by this definition.

\paragraph{Step 3 (Replace).}
\emph{An empty predecessor family.}
For a high module, if $A_k^{(q)}=\varnothing$ for some used old premise, use the entire proof of $B_k^{(q)}$, set $R_q=B_k^{(q)}$, and leave all competing input proofs unused in this replacement. Every remaining unprotected comparable source maps to an old background occurrence. Let $\beta_k$ be that old background correspondence into the old conclusion of the elementary elimination. The new map is
\begin{equation}
                          \rho_{\mathrm{out}}
                                  =\beta_k\circ\rho_k^{(q)}.
                          \label{stage:empty-map}
\end{equation}
The correspondence $\beta_k$ exists for every such background because the stored old elementary elimination lists only premises that it actually used. The absence of a current focus thus permits a complete proof to be retained; it does not license projecting one component from that proof.

\emph{A noncrossing elimination.}
If all $A_k^{(q)}$ are nonempty and the right elimination does not cross $K$, replay it on one selected predecessor in each complete current input. Its actual conclusion has the analogue of~\eqref{stage:raw-left}, with no left insertion. Map input background through its old background correspondences and map every new comparable principal occurrence to its old principal occurrence. Lemma~\ref{stage:noncrossing}, together with the right induction certificate, shows that its comparable new sources lie in $\overline {I_r}$.
Let $W_q$ be all unchosen current predecessors of the used old foci. Apply Lemma~\ref{batch:scoped-clearing} to the whole current root and the fixed controls $(B_i)_{H_i^c\in I}$. The other current occurrences are temporarily protected. Only descendants of their actual occurrences retain their old maps; all new unprotected supplies are separated from $I$. This restores~\eqref{stage:rho} and removes the extra predecessors which have no old output-background address.

\emph{A crossing elimination.}
When every predecessor family is nonempty and the old right elimination crosses $K$, invoke the completed Stage~1 construction on the \emph{current} premises:
\begin{equation}
 \frac{(B_i)_{H_i^c\in I_l}\qquad
       (B_k^{(q)},A_k^{(q)})_{k=1}^{w}\qquad(B_i)_{H_i^c\in I}}
      {R_q}
       \Bigl\langle\tau_{I_l}^\star
          (\tau_{I_{\mathbf j_r}}^*;
                    (B_k^{(q)},A_k^{(q)})_k;(B_i)_i)\Bigr\rangle .
 \label{stage:right-crossing}
\end{equation}
Fresh copies of every supplied complete proof are substituted at its used leaves. Proposition~\ref{stage:first-interface} implies that every unprotected source of $R_q$ not separated from $I$ descends from an actual right input background marked $Q$ by this invocation. All current predecessor occurrences have been consumed, and all other new unprotected occurrences are separated from $I$.

Release only this invocation's $Q$-mark. For such an output occurrence $o$, let $a(o)$ be its actual ancestor in the background of the $k$th used complete right input. Let $\beta_k$ again be the old right elementary elimination's background correspondence. Define
\begin{equation}
              \rho_{\mathrm{out}}(o)
                   :=\beta_k\bigl(\rho_k^{(q)}(a(o))\bigr).
              \label{stage:crossing-map}
\end{equation}
If the ancestor is itself already separated from $I$, so is $o$ and no value of $\rho$ is required. Otherwise $\rho_k^{(q)}$ is defined. Its image is old background, since the entire predecessor family of the old focus was excluded from $Q$. Source and permanent-position preservation show that~\eqref{stage:crossing-map} satisfies every condition in~\eqref{stage:rho}. Inherited $P$-marks remain protected.

\paragraph{Step 4 (Separation along \texorpdfstring{$H_I^V$}{the common boundary}).}
Separate the actual Step~3 root along $K$, protecting inherited $P$:
\begin{equation}
                   \frac{R_q}{\widehat G_{q+1}}
                         \langle\tau_{K:R_q}^{\star}\rangle_P.
                   \label{stage:right-low}
\end{equation}
For a removed low module, use its unique complete input as $R_q$. All unprotected sources at most $K$ are eliminated by Lemma~\ref{stage:low}. Every surviving high comparable source has its old background correspondence and retains~\eqref{stage:rho}; new output is separated from $I$. If a later low focus has already disappeared, its empty predecessor family will be handled by~\eqref{stage:empty-map}.

\paragraph{Step 5 (Put back).}
Insert the actual completed derivation of $\widehat G_{q+1}$, followed by identity or a currently witnessed common-copy contraction, and return its complete root $G_{q+1}^{(q+1)}$. Transfer the occurrence maps through this boundary and mark the corresponding old boundary processed. The resulting partial reconstruction is denoted by $\tau_{I_r}^{\star(q+1)}$. Every complete prefix is substituted only at a matching current root. This proves the node induction maintaining~\eqref{stage:rho}.

Conditions (a) and (b) have the same meaning as in Stage~1. Condition (c) is the complete assertion~\eqref{stage:rho}: every current unprotected source not separated from $I$ has source in $\overline {I_r}$ and a source- and permanent-position-preserving image outside $P$ in the old right conclusion. Equations~\eqref{stage:empty-map} and~\eqref{stage:crossing-map}, the old principal correspondence in the noncrossing case, and the background correspondence in the low case prove this assertion separately for every possible replacement.

After the last old boundary has been processed, the resulting complete derivation is
\[
      \tau_I^\star
          =\tau_{I_r}^\star
                \bigl(\tau_{I_l}^\star(\tau_{I_{\mathbf j_r}}^*)\bigr),
          \qquad G_I^\star:=\operatorname{root}(\tau_I^\star).
\]
Its root is the actual returned closed hypersequent. Stage~2 supplies a derivation from fresh complete uses of the original $B_i$, since all Stage~1 calls have precisely those permitted branch and control hypotheses in addition to the current right prefixes.

\subsection{Verification of the four clauses and termination}
\label{stage:verification}

Every new principal source satisfies~\eqref{stage:upper-exclusion}. For a replayed high elimination, combine its smaller-side induction certificate with noncrossing exclusion. For a joint crossing elimination, use the actual intersection lemma and the certificates on both sides. For each elementary elimination inside a completed local clearing, the declared cut set covers $I$ from below; the fixed-cut exclusion of Lemma~\ref{ext:joint} therefore excludes sources above every member of $I$, including when some declared inputs were unused. For a low extraction, its selected source is at most $K$, so exclusion above that source implies exclusion above all of $I$.
All new actual frontiers lie in $\overline I$ and are antichains of size at most $|I|$. Existing complete prefixes keep their original finite occurrence records; they are not newly supplied principal parts of the suffix. Actual contractions are either inherited under whole-proof copying or introduced between complete passive copies. This proves clauses~(i) and~(ii), including the information needed when a larger-antichain induction step later expands this completed derivation.

Clause~(iii) is exactly Step~4 in each stage. During Stage~1, non-predecessor right background is protected by $Q$ even if it contains a source at most $K$. This is legitimate because it is explicitly returned as a parameter in Proposition~\ref{stage:first-interface}. Stage~2 releases that invocation's $Q$-marks, defines their old-right correspondence by~\eqref{stage:crossing-map}, and applies~\eqref{stage:right-low}. Thus the postponed separation is a subsequent derivation on the current root.

At the old right root, suppose a current source occurrence outside $P$ is not separated from $I$. By~\eqref{stage:rho}, its source belongs to $\overline {I_r}$ and it maps to an unprotected occurrence of the same source in the old $G_{I_r}^\star$. The latter is separated from every member of $I_r$ by the induction hypothesis. A source at most one of those members cannot be incomparable with that member. This contradiction proves~\eqref{stage:final-exclusion}. The occurrence types and allowed decorations have been preserved by complete copying and legal extraction throughout, so the root belongs to $\mathcal E(G\mid G^*)$.

The induction on $|I|$ supplies only completed smaller derivations. Each stage has a fixed finite list of refined old boundaries. Every replacement inserts a completed finite extraction, a terminating local clearing, a terminating low separation, or a Stage~1 derivation already proved finite. The number of current occurrences may increase, but no completed boundary is reinserted into that stage's list. Stage~2 never calls the unfinished parent separation theorem. A larger parent later expanding a completed derivation receives a finite tree and starts a new finite list; ended protection marks do not become inherited protection in that new construction.
Every retained root is nonempty and closed, since we use only legal complete-input derivations and, in the empty-family case, an entire proved premise. These facts finish the induction and the proof of Theorem~\ref{stage:separation}.

\begin{definition}[Derivation grafting]\label{stage:derivation-grafting}
The manipulation described in Theorem~\ref{stage:separation} is called a \emph{derivation-grafting operation}.
Its local operations are Delete, Update, Replace, Separation along $H_I^V$, and Put back, in that order in each stage.
\end{definition}

\section{Strong density and density elimination}
\label{sec:main}

Recall that in the main theorem
\begin{equation}
 G_0\equiv G'\mid\{\Gamma_i,p\Rightarrow\Delta_i\}_{i=1\cdots n}
            \mid\{\Pi_j\Rightarrow p,\Sigma_j\}_{j=1\cdots m}.
 \label{den:original-premise}
\end{equation}
Here $n,m\geq1$. The required conclusion is
\begin{equation}
 D_0(G_0)=G'\mid
       \{\Gamma_i,\Pi_j\Rightarrow\Delta_i,\Sigma_j\}_{i,j}.
 \label{den:target}
\end{equation}
The characteristic variable is absent from $G'$ and all displayed
ordinary contexts. The conclusion in~\eqref{den:target} is an exact
multiset, including equal components arising from different indices.

\begin{lemma}[Recovery of the strong-density conclusion]\label{den:terminal-recovery}
Let $G^\star$ be a nonempty finite closed hypersequent consisting
entirely of terminal occurrences of the prepared proof, with their
allowed decorations. Then
\[
                        D(G^\star)\vdash_{\GIUL}D_0(G_0).
\]
This derivation uses only bound initial sequents, cut, external
contraction and external weakening.
\end{lemma}
\begin{proof}
Every terminal occurrence is of one of the forms
\[
 S\in G',\quad
 \Gamma_i,p_a\Rightarrow\Delta_i,\quad
 \Gamma_i,\top\Rightarrow\Delta_i,\quad
 \Pi_j\Rightarrow p_a,\Sigma_j,\quad
 \Pi_j\Rightarrow\bot,\Sigma_j.
\]
The distinguished positions come from the corresponding occurrence
of $G_0$; an unrelated constant is not treated as such a position.
Every terminal has at most one permanent characteristic position.
Thus a closed unit with a label consists of precisely
\[
     \Gamma_i,p_a\Rightarrow\Delta_i
                   \mid\Pi_j\Rightarrow p_a,\Sigma_j.
\]
Its index is $1-2+1=0$, and its density image is
$C_{ij}=\Gamma_i,\Pi_j\Rightarrow\Delta_i,\Sigma_j$.
A loop is impossible, since it would require two characteristic
positions in one terminal. Every label-free unit is an isolated
component and is unchanged by $D$.

Choose any original $i_0\in\{1,\ldots,n\}$ and
$j_0\in\{1,\ldots,m\}$. Their types need not occur in
$G^\star$. With $K$ denoting the entire current background, replace
each constant-filled left position by the actual inference
\[
 \frac{K\mid\Gamma_i,\top\Rightarrow\Delta_i
       \qquad
       \overline{\Pi_{j_0}\Rightarrow\top,\Sigma_{j_0}}^{(\top_r)}}
      {K\mid\Gamma_i,\Pi_{j_0}\Rightarrow\Delta_i,\Sigma_{j_0}}(CUT).
\]
For each constant-filled right position, use
\[
 \frac{\overline{\Gamma_{i_0},\bot\Rightarrow\Delta_{i_0}}^{(\bot_l)}
       \qquad K\mid\Pi_j\Rightarrow\bot,\Sigma_j}
      {K\mid\Gamma_{i_0},\Pi_j\Rightarrow\Delta_{i_0},\Sigma_j}(CUT).
\]
The arbitrary contexts required by these cuts are supplied by bound
initial sequents. They are not introduced by internal weakening.
No inserted $t$ is present in these terminal units, and replacing
$\top,\bot$ by $t,f$ in this argument would not give the required
bound initial sequents.

After the preceding cuts, the resulting nonempty hypersequent $K_0$
contains only component formulas occurring in $D_0(G_0)$. For each
such formula $S$, compare its actual multiplicities $k_S$ in $K_0$
and $t_S$ in $D_0(G_0)$. If $k_S>t_S$, apply $k_S-t_S$ external
contractions; $t_S\geq1$, so its last required copy remains.
If $k_S<t_S$, apply external weakening $t_S-k_S$ times. This
supplies even those terminal types that were completely absent after
preparation or separation. The result is exactly~\eqref{den:target}.
The count is by component formula, so coincident pairs $(i,j)$ and
coincidences with $G'$ are handled correctly.
\end{proof}

Let
\[
 \mathcal N=\{H_1^c,\ldots,H_N^c\},\qquad
 M=\max\mathcal N,
\]
with the source positions of Section~\ref{sec:preparation}.
For each $U\subseteq M$, write $G_U^\star$ for a nonempty closed
hypersequent with a hypothesis-free $GL_\Omega^+$ proof
$\tau_U^\star$ satisfying
\begin{equation}
 S_{ju}^c\in G_U^\star
       \quad\Longrightarrow\quad
 H_j^c\parallel H_i^c\quad\hbox{for every }H_i^c\in U.
 \label{global:outer-invariant}
\end{equation}
Terminal/source distinctions and allowed decorations are retained.

\begin{lemma}[Elimination of all original source families]\label{global:source-empty}
The hypersequents $G_U^\star$ and proofs $\tau_U^\star$ exist for
all $U\subseteq M$. At $U=M$, every component is terminal.
\end{lemma}
\begin{proof}
Induct on $|U|$. Put $G_\varnothing^\star=G\mid G^*$ and
$\tau_\varnothing^\star=\tau^*$. The source condition is vacuous.
If there are no source families, this is already the required terminal
root. Suppose henceforth that $U$ is nonempty and that the proofs for
all proper subsets are constructed. For each $H_i^c\in U$, set
\[
                    B_i=G_{U\setminus\{H_i^c\}}^\star,
\]
retaining its complete proof $\tau_{U\setminus\{H_i^c\}}^\star$.

If one $B_i$ contains no occurrence with source at most $H_i^c$,
take its whole proof as $\tau_U^\star$. Every source was already
incomparable with $U\setminus\{H_i^c\}$, and no source lies
strictly above $H_i^c$, because $H_i^c\in M$. Thus it is also
incomparable with $H_i^c$, proving~\eqref{global:outer-invariant}.
The maximality of $H_i^c$ is used precisely to exclude the strict upper case.

Otherwise choose in each $B_i$ the highest occurring source
$H_{k_i}^c\leq H_i^c$. Sources below a fixed position lie on one
root path, so this highest one exists. Put
\[
                         I'=\{H_{k_i}^c:H_i^c\in U\}.
\]
The members are pairwise incomparable. Indeed, if
$H_{k_i}^c\leq H_{k_j}^c\leq H_j^c$ with $i\ne j$, then a
source of $B_i$ would be comparable with $H_j^c$, contradicting
the induction hypothesis for $U\setminus\{H_i^c\}$.
The reverse comparison gives the symmetric contradiction.
Moreover, every member of $U$ lies above a member of $I'$.
Consequently
\begin{equation}
 \bigl(H_s^c\parallel H_k^c\text{ for all }H_k^c\in I'\bigr)
 \quad\Longrightarrow\quad
 \bigl(H_s^c\parallel H_i^c\text{ for all }H_i^c\in U\bigr).
 \label{global:cover}
\end{equation}
For if $H_s^c$ were comparable with $H_i^c$, it would be
comparable with $H_{k_i}^c\leq H_i^c$: two positions below a
fixed tree position lie on one path.

In each whole $B_i$, protect exactly the source occurrences already
incomparable with every member of $U$; call this inherited protected
submultiset $P_i$. Outside $P_i$, all sources are at most
$H_{k_i}^c$, and at least one occurrence has this source. To see
the first assertion, an unprotected source is comparable with a
member of $U$ but is already incomparable with all members except
$H_i^c$. Maximality rules out a source strictly above $H_i^c$,
and the choice of $H_{k_i}^c$ then gives the asserted bound.

Use these \emph{complete} $B_i$ as the inputs of
Theorem~\ref{stage:separation}, with the occurrences $P_i$
under inherited protection. Their sources need not be incomparable
with $I'$. The relative form of the theorem applies because every
unprotected source is at most $H_{k_i}^c$ and that source occurs.

The resulting root has only descendants of the $P_i$ and sources
incomparable with every member of $I'$. Both classes satisfy
\eqref{global:outer-invariant}, the latter by~\eqref{global:cover}.
Substitute a complete fresh copy of
$\tau_{U\setminus\{H_i^c\}}^\star$ at each input occurrence
actually used. This constructs the hypothesis-free proof
$\tau_U^\star$. The protection introduced for this invocation is
then discharged; its surviving occurrences already satisfy the
outer target condition. It is not retained as an active protection
in a later invocation.

Every recursive call uses a proper subset of $U$ and the already
proved Theorem~\ref{stage:separation}. The construction is finite, and Lemma~\ref{den:closure}
preserves the proof class. If a source $H_s^c$ occurred at
$U=M$, it would lie below some maximal $H_i^c\in M$, contrary
to~\eqref{global:outer-invariant}. Hence the root is terminal.
All source occurrences have been counted, including those whose
characteristic positions contain only constants. Every construction preserves nonemptiness and closedness.
\end{proof}

Once $G_M^\star$ has been constructed, it also satisfies the source
exclusion condition for any subset of $\mathcal N$, since it contains
no source occurrences at all. Thus the source-exclusion conclusion also holds for arbitrary
subsets of $\mathcal N$.

\subsection*{Proof of Theorem \ref{main:theorem1}}
\label{global:strong-density}

Let $\vdash_{\GIUL}G_0$. Ordinary cut elimination gives a finite
cut-free proof. The preparation lemma~\ref{prep:prepared}
gives a proof $\tau^*$ of $G\mid G^*$ in $GL_\Omega$.
Apply Lemma~\ref{global:source-empty} to obtain the hypothesis-free proof
$\tau_M^\star$ of the nonempty closed root $G_M^\star$.
Lemma~\ref{den:transformation} now gives
\[
                         \vdash_{\GIUL}D(G_M^\star).
\]

The root $G_M^\star$ has no source components: a source would be
comparable with a maximal member of $\mathcal N$, contradicting
Lemma~\ref{global:source-empty}. The exhaustive terminal/source classification from
preparation therefore implies that every occurrence has an original
terminal type with an allowed decoration.

Apply Lemma~\ref{den:terminal-recovery} directly to the actual density image:
\[
     \vdash_{\GIUL}D(G_M^\star),\qquad
     D(G_M^\star)\vdash_{\GIUL}D_0(G_0)
     \quad\Longrightarrow\quad
     \vdash_{\GIUL}D_0(G_0).
\]
This establishes the exact conclusion of Theorem~\ref{main:theorem1}.
The construction above establishes existence of the output proof.
For an explicit effective transformation, encode formulas by finite
postfix lists, each of the twenty-one ordinary rule constructors by its
constructor tag and full finite parameters, and finite candidate proof
trees by natural numbers. There is a total decidable checker which
accepts exactly the codes of hypothesis-free $\GIUL$ proofs of a specified
end-hypersequent; on acceptance it constructs the actual proof tree.
Every ordinary proof, including proofs with cut and external weakening,
has such a code. Enumerate the codes in increasing order and stop at the
first accepted proof of $D_0(G_0)$. The existence just proved ensures a
successful code, so least-number search terminates after finitely many
checks. This supplies a total effective transformation on valid input
proofs, without an efficiency claim. It is an independently certified
search implementation of the effective assertion; its output need not
be the same proof tree as the grafting construction.
The density transformation and terminal recovery may
introduce cuts. If desired, ordinary cut elimination is applied to
this completed hypothesis-free proof. No relative cut-elimination
claim for arbitrary hypersequent assumptions has been used.
\hfill$\square$

\begin{theorem}[Density elimination for involutive uninorm logic]
\label{global:ordinary-density}\label{global:density-admissible}
The rule
\[
 \frac{G\mid\Gamma,p\Rightarrow\Delta
           \mid\Pi\Rightarrow p,\Sigma}
      {G\mid\Gamma,\Pi\Rightarrow\Delta,\Sigma}(D),
\]
where $p$ occurs in none of the displayed ordinary contexts or $G$,
is admissible for hypothesis-free $\GIUL$ proofs. Every hypothesis-free
$\GIUL^D$ proof can be transformed into a hypothesis-free $\GIUL$ proof
of the same end-hypersequent.
\end{theorem}
\begin{proof}
The first assertion is Theorem~\ref{main:theorem1} with $n=m=1$. For the second,
induct on the finite proof tree. Transform its premise proofs first;
replay an ordinary last rule, or apply the first assertion when the
last rule is density. This eliminates all density inferences.
The argument uses no density rule relative to unchanged arbitrary
hypersequent hypotheses.
\end{proof}

\begin{corollary}[Standard completeness]
\label{main:standard-corollary}
In a countable propositional language, IUL is strongly complete with respect to its standard chains: for every theory $T$ and formula $A$,
\[
 T\vdash_{\mathrm{IUL}}A
 \quad\Longleftrightarrow\quad
 T\models_{\operatorname{Std}(\mathcal V)}A,
\]
where $\mathcal V$ is the full-signature variety of IUL-algebras and standard chains have lattice reduct $[0,1]$.
\end{corollary}
\begin{proof}
Theorem~\ref{global:ordinary-density} and the algebraic construction
in Appendix~\ref{app:semantics} give
Theorem~\ref{sem:standard-completeness}, which is precisely the stated
equivalence.
\end{proof}

\section{Formalization in Lean}
\label{sec:formalization}

The companion development in Lean~4~\cite{Lean4,IULLean} formalizes the corrected
construction and its mathematical consequences. This section explains
the representation choices, the invariant that permits composition,
and the distinction between proof existence and executable proof output.
All code references below concern the unchanged source distribution
\texttt{IUL Lean Formalization v1.0.1}.

\subsection{Syntax, occurrences, and complete inputs}
\label{formal:representation}

Ordinary contexts and hypersequents are multisets. In the formal
\texttt{DensityProblem}, the two nonempty families are indexed by
\texttt{Fin (n+1)} and \texttt{Fin (m+1)}; the target is built by multiset
binding and mapping. Thus different pairs contributing the same sequent
retain their multiplicities. The constants for the lattice bounds,
monoid identity, and dualizing element are separate constructors.

Physical occurrences use an additional representation. A block is a
list of components, and an occurrence is an index in that list. Each
component records its ordinary contexts, live or frozen characteristic
slots, terminal or source origin, and a finite set of protection marks.
The erasure to an ordinary hypersequent forgets this administrative
information but preserves the multiset of components. A closed copy
uses one label bijection on both sides together with an occurrence
permutation. The representation therefore distinguishes two identical
sequent expressions that arise at different positions or in different
copies.

Relative labelled derivations retain an explicit hypothesis family
$P$. General density preservation transforms such a derivation into an
ordinary derivation from the density images of those hypotheses.
When a complete current proof is substituted at a used input, the
substitution supplies its whole root. It does not require a separately
provable selected background. The accepted open-input and fixed-cut
extraction constructions correspond to Lemma~\ref{ext:open} and
Construction~\ref{ext:construction}. Their contraction-free relative
extraction treats complete inputs as named hypothesis leaves; it does
not remove contractions inside arbitrary proofs subsequently substituted
at those leaves.

\subsection{The return invariant and its propagation}
\label{formal:return}

A replay token carries a component and a trace indexed by that
component. The coordinate history is generated by actual renaming,
marking, release, selection, extraction, and append operations.
An elementary extraction uses its actual copy-ancestor map. There is
no history constructor that replaces this evidence by a fresh match
of source names or sequent shapes.

For each completed return, the invariant contains a computed partial
map to a fixed historical packet, its exact relevant-source domain,
the source-domain property, and the complete invocation trace.
A position is relevant when it has source origin, is unprotected in
the active scopes, and its source fails the condition of being parallel
to every current target. The next input inherits this computed map.
Returned positions carrying a protection mark in the inherited scope
set also have actual paths to the call inputs; their references and
membership in every inherited protection scope are preserved.

The full tail matters in the crossing case. Write $f_R$ for the
returned partial map, $f_{\rm raw}$ for the map before the complete
cleanup and common-boundary return, and $i\leadsto k$ for the actual
tail ancestry relation. With the call's domain predicates and
historical packet fixed, the image law has the form
\begin{equation}
\begin{split}
 f_R(i)=j\quad\Longleftrightarrow\quad&
 i\text{ is relevant}\ \text{ and }\\
 &\exists k\;(i\leadsto k\ \text{ and }\ f_{\rm raw}(k)=j).
\end{split}
\label{formal:return-image}
\end{equation}
The resulting ancestry has an inherited-input route or an old
principal position in both saved raw masks, as appropriate to the
survivor classification. This establishes the crossing assertion for
the relevant principal occurrences, without extending it to arbitrary
background intersections.

At each elementary call, Update's predecessor family is the appropriate
fibre of the inherited historical map, restricted by active protection.
When that family is nonempty, the selected cut maps to the designated
old focus. Source calls
are recorded after their left and right child calls, while structural
and administrative returns have their own preservation laws. The
instrumented result erases exactly to the corrected public
construction, and the image law is proved at every actual call index.
Preparation and preceding returns construct the maps and geometry
needed for the next invocation. The public density theorem does not
take future maps, trees, selection success, or acceptance certificates
as additional hypotheses.

\subsection{Main interfaces and effective proof output}
\label{formal:interfaces}

Table~\ref{tab:lean-entries} gives selected entry points. The
strong-density interface quantifies over a density problem and a fresh
variable and takes only an ordinary proof of the premise. The nested
density interface takes a hypothesis-free proof in the extended
calculus; ordinary and density inferences may be nested arbitrarily
in its finite proof tree.

\begingroup
\small
\setlength{\tabcolsep}{4pt}
\renewcommand{\arraystretch}{1.15}
\begin{longtable}{@{}>{\raggedright\arraybackslash}p{0.31\textwidth}>{\raggedright\arraybackslash}p{0.64\textwidth}@{}}
\caption{Selected formal interfaces in the companion release. The code
identifiers are given in full.}\label{tab:lean-entries}\\
\toprule
Mathematical role & Lean declaration \\
\midrule
\endfirsthead
\toprule
Mathematical role & Lean declaration \\
\midrule
\endhead
\bottomrule
\endfoot
Relative density, Lemma~\ref{den:relative}
& \nolinkurl{IUL.CommunicationDensity.derivation_density} \\
Strong density, Theorem~\ref{main:theorem1}
& \nolinkurl{IUL.CommunicationDensity.strongDensity_unconditional} \\
Nested density elimination, Theorem~\ref{global:ordinary-density}
& \nolinkurl{IUL.CommunicationDensity.nestedDensityElimination} \\
Effective ordinary proof output
& \nolinkurl{IUL.Effective.strongDensityTransform} \\
All actual calls of the corrected two-stage construction
& \nolinkurl{IUL.ReplayKernel.Real.originalTwoStagePhysicalCorrespondence_holds} \\
Countable densification, Lemma~\ref{sem:densification}
& \nolinkurl{IUL.Densification.countable_dense_extension} \\
Strong standard completeness, Theorem~\ref{sem:standard-completeness}
& \nolinkurl{IUL.literature_strong_standard_completeness} \\
\end{longtable}
\endgroup

The corrected separation construction is represented by total Lean
definitions, some marked \texttt{noncomputable}. Its verification is
therefore distinct from a claim that the entire grafting construction
has been extracted as executable code. Executable ordinary proof
output is supplied separately. The development encodes finite ordinary
proof trees, defines a decidable checker, and searches for the least
accepted code of the required conclusion. The established existence
of an ordinary proof proves that this search terminates.
The function \nolinkurl{IUL.Effective.strongDensityTransform} returns
ordinary proof data for the exact strong-density target, and
\nolinkurl{IUL.Effective.densityEliminationTransform} does so for an
arbitrary finite density proof. Neither an efficiency bound nor
identity with the grafted output tree is part of this assertion.

\subsection{Verification and reproduction}
\label{formal:verification}

The companion release was checked with Lean~4.19.0 and nine
dependencies fixed by its lock file. The recorded verification
completed all 62 checks successfully and confirmed unchanged execution
inputs and dependency revisions. The logical audit permits only
\texttt{propext}, \texttt{Classical.choice}, and \texttt{Quot.sound},
with no custom project axioms. Source checks exclude proof
placeholders, handwritten unsafe or partial definitions, and
\texttt{native\_decide}. Compiler-generated nonlogical runtime
declarations are logged separately from proof dependencies.

This release run reused verified artifacts for unchanged modules and
matching dependency caches; changed modules were built and the audits
were executed. It was not a clean build. The release README supplies
the installation procedure and a command for a clean project rebuild
with dependency caches retained. The archive contains the full
commands, exit codes, input hashes, and audit logs, so the recorded
run can be distinguished from a subsequent reproduction.

The release metadata identifies its own manuscript snapshot.
The present editorial revision has a different source hash and line
numbering. Its companion correspondence report retains the stable
mathematical labels and compares the mathematical statements and
proofs with that snapshot. The earlier release audit is evidence
about the released code and its recorded inputs; it is not a new Lean
execution against the present manuscript.

\subsection{Scope of the paper correspondence}
\label{formal:scope}

The main density and completeness results, the corrected public
separation construction, and the open-input and extraction
correspondences are covered in the stated formal presentations.
Two additional algebraic interfaces in Appendix~\ref{app:semantics}
remain outside the current encoding as stated. The first is the
free full-signature algebra, generated-congruence quotient, and its
universal property, including the consequence/order equivalence
in~\eqref{sem:quotient}. The second is the uniform extension of local
deduction through the signature and filter--congruence interface when
constants are added. Fixed-language local deduction and the concrete
countable diagram constructions used by the library are formalized.
The implemented densification and completeness proofs therefore do
not supply an encoding of those more general exposition assertions.

The paper-to-code correspondence is a documented semantic review;
Lean does not parse the prose and prove its equivalence to the encoded
statements. The audit also distinguishes the internal soundness and
completeness of the encoded presentation from an external attribution
check: it did not freshly compare the literal axiom typography of
the cited 2007 article with its primary full text. These boundaries
preclude a claim that every mathematical assertion of the manuscript
has been formalized, or that the unrepaired 2019 construction has
been verified. They do not add a hypothesis to the proved
strong-density interface.

\section{Conclusions and further work}
\label{sec:remarks}

The revised proof retains the derivation-grafting method of~\cite{Wang2019}
and establishes its composition through complete current inputs,
actual occurrence histories, and protection. Strong density has the
exact multiset conclusion, and density inferences can be eliminated
from arbitrary finite hypothesis-free proofs. The semantic argument
then gives strong standard completeness in the full bounded signature.

The formalization isolates three requirements for transformations of
proof trees with copying. A component's formula does not determine
its occurrence history. A preserved background must be carried by an
actual map through the transformation. A local return property must
be propagated through the full traversal before it can justify a
global conclusion. The explicit return invariant makes these
requirements available to each subsequent call of the construction.

Termination uses induction on the number of selected branches,
induction on the vector of active source multiplicities, and induction
over the fixed list of module boundaries. The multiplicity vector is
ordered from higher source positions to lower ones. A local
transformation can increase proof size while decreasing this vector;
proof size is therefore not a termination measure for derivation grafting.

The separate effective implementation returns a proof by finite
proof-code search. Quantitative bounds for that search and for the
grafting construction remain to be investigated, as does an efficient
implementation with a proved relation to the grafted output.
The two unencoded algebraic interfaces described in
Section~\ref{formal:scope} are further formalization tasks. Extensions
to calculi with additional weakening rules or to noncommutative
uninorm calculi require their own proofs of preparation, complete-input
substitution, and simultaneous copying.

\appendix
\section{Standard completeness}
\label{app:semantics}

We derive strong standard completeness from
Theorem~\ref{global:ordinary-density}, using local deduction,
countable densification and involutive completion.

\subsection{Algebraic semantics and theorem density}

Let $\mathcal V$ denote the variety of bounded commutative semilinear
residuated lattices in the signature
\[
               (\wedge,\vee,\odot,\to,t,f,\bot,\top)
\]
satisfying $(x\to f)\to f=x$.  Thus $(A,\odot,t)$ is a commutative
monoid, $\bot,\top$ are the lattice bounds, and
\[
 x\odot y\le z\quad\Longleftrightarrow\quad y\le x\to z.
\]
Semilinearity means that every algebra is a subdirect product of chains.
The constants $t$ and $f$ are respectively the monoid identity and the
dualizing element; neither $t=\top$ nor $f=t$ is required.
A \emph{standard IUL-chain} is an algebra in $\mathcal V$ with lattice
reduct $([0,1],\min,\max,0,1)$.  Denote their class by
$\operatorname{Std}(\mathcal V)$.

A valuation designates $A$ if $t\le v(A)$.  For a class $\mathcal K$ of
algebras, $T\models_{\mathcal K}A$ means that every valuation in every
member of $\mathcal K$ designating all formulas in $T$ designates $A$.
For theorem validity we also write $\mathcal K\models t\le A$.
For a finite multiset $\Delta$, put
$\bigoplus v[\Delta]=\neg\bigodot_{B\in\Delta}\neg v(B)$,
where $\neg a=a\to f$ and the empty product is $t$.
In a chain, $\Gamma\Rightarrow\Delta$ is true if
$\bigodot v[\Gamma]\le\bigoplus v[\Delta]$; the empty succedent
therefore denotes $f$.  In particular, $\Gamma\Rightarrow A$ is
true if $\bigodot v[\Gamma]\le v(A)$.  A hypersequent is true if
at least one of its components is true under the given valuation.

We use the algebraic semantics and the soundness and completeness of
the IUL hypersequent calculus established in~\cite{MM2007}.
The interpretation of a hypersequent is the disjunction of its component
inequalities, evaluated in each chain under each valuation.

\begin{lemma}[Theorem density]
\label{sem:theorem-density}
If $p$ does not occur in $A,B,C$, then
\[
 \mathcal V\models t\le(A\to p)\vee(p\to B)\vee C
 \quad\Longrightarrow\quad
 \mathcal V\models t\le(A\to B)\vee C.
\]
\end{lemma}
\begin{proof}
On a chain, a finite join is a maximum and $t\le a\to b$ is
equivalent to $a\le b$.  The premise therefore gives validity of
\[
             \Rightarrow C\mid A\Rightarrow p\mid p\Rightarrow B
\]
in every IUL-chain.  Hypersequent completeness gives a proof of this
hypersequent.  Theorem~\ref{global:ordinary-density} gives a proof of
$\Rightarrow C\mid A\Rightarrow B$.  Soundness gives the conclusion
on chains; semilinearity extends the resulting inequality to
$\mathcal V$.
\end{proof}

\subsection{Densification in the full signature}

The density criterion of Metcalfe and Tsinakis
\cite[Lemma~4]{MT2017} characterizes densifiability of a semilinear
residuated variety by density for consequence from arbitrary theories.
For commutative varieties, theorem density suffices.  Their
Lemma~2 gives the countable construction by successive insertion of
elements into gaps.  For extended languages see also~\cite{CM2008}.  We give the
application to the full IUL signature explicitly.

First, the reduction from theorem density to theory density uses the
local deduction property for commutative residuated varieties.  If
$T\models_{\mathcal V}D$, it supplies a finite list
$D_1,\ldots,D_k\in T$, allowing repetitions, for which
\begin{equation}
 \mathcal V\models t\le\delta\to D,
 \qquad \delta=\prod_{i=1}^k(D_i\wedge t)\le t.
 \label{sem:local-deduction}
\end{equation}
The empty product is $t$.  This property also holds in constant
expansions: its algebraic proof uses the filter--congruence
correspondence for the residuated operations, and adding nullary
operations introduces no further congruence compatibility condition.

Suppose that $p$ is absent from $T,A,B,C$ and
\[
                  T\models_{\mathcal V}(A\to p)\vee(p\to B)\vee C.
\]
Choose $\delta$ by~\eqref{sem:local-deduction}.  Residuation and
semilinearity give the identity
\[
 \delta\to\bigl((A\to p)\vee(p\to B)\vee C\bigr)
 =((\delta\odot A)\to p)\vee
   (p\to(\delta\to B))\vee(\delta\to C).
\]
Lemma~\ref{sem:theorem-density} makes
$((\delta\odot A)\to(\delta\to B))\vee(\delta\to C)$
valid.  Writing $E=A\to B$, we have
\begin{align*}
 ((\delta\odot A)\to(\delta\to B))\vee(\delta\to C)
 &= (\delta^2\to E)\vee(\delta\to C)\\
 &\le (\delta^2\to E)\vee(\delta^2\to C)
   =\delta^2\to(E\vee C).
\end{align*}
The inequality follows from $\delta^2\le\delta$ and antitonicity
in the first residual coordinate.  Distribution over the finite join
holds on chains and hence throughout $\mathcal V$.  In a valuation
satisfying $T$, every $D_i\wedge t$ equals $t$, so that
$\delta^2=t$.  Consequently,
\begin{equation}
                   T\models_{\mathcal V}(A\to B)\vee C.
 \label{sem:theory-density}
\end{equation}

Second, all free algebras, quotients and embeddings in the density
criterion are taken in the full signature.  To make this precise, let
$F_{\mathcal V}(Y)$ be the free algebra on $Y$, and set
\[
 \theta_T=\operatorname{Cg}_{F_{\mathcal V}(Y)}
       \{(D\wedge t,t):D\in T\},
 \qquad A_T=F_{\mathcal V}(Y)/\theta_T.
\]
The quotient universal property yields
\begin{equation}
 T\models_{\mathcal V}A\to B
       \quad\Longleftrightarrow\quad
       [A]_{\theta_T}\le[B]_{\theta_T}.
 \label{sem:quotient}
\end{equation}
Indeed, valuations satisfying $T$ are exactly the homomorphisms
factoring through this quotient; its canonical valuation satisfies
$T$.  The relations imposed are $D\wedge t=t$, which express
designation in a possibly nonintegral algebra.

\begin{lemma}[Countable densification]
\label{sem:densification}
Every countable IUL-chain has a full-signature embedding into a
countable dense IUL-chain.
\end{lemma}
\begin{proof}
We verify the gap-insertion construction of~\cite[Lemmas~2 and~4]{MT2017}
in the present signature.  Let $L$ be a countable IUL-chain and let
$a>b$ in $L$.  Choose a countable set $Y$ of generators and a
surjective evaluation $h:F_{\mathcal V}(Y)\to L$.  Put
\[
 T_L=\{U\to V:h(U)\le h(V)\},\qquad
 \Lambda_L=\{U\to V:h(U)>h(V)\},
\]
where $U,V$ range over terms in $Y$.  The quotient associated with
$T_L$ is isomorphic to $L$ by~\eqref{sem:quotient}.  Choose terms
$A,B$ representing $a,b$, and a fresh generator $p$.  Every finite
nonempty subset $\Lambda_0\subseteq\Lambda_L$ satisfies
\[
 T_L\not\models_{\mathcal V}
      (A\to B)\vee\bigvee\Lambda_0,
\]
as witnessed by $h$.  The contrapositive of
\eqref{sem:theory-density} therefore gives
\begin{equation}
 T_L\not\models_{\mathcal V}
      (A\to p)\vee(p\to B)\vee\bigvee\Lambda_0.
 \label{sem:gap-invariant}
\end{equation}

Enumerate all pairs of terms in $Y\cup\{p\}$.  Starting with $T_L$,
extend the theory at each stage by either $U\to V$ or $V\to U$,
preserving~\eqref{sem:gap-invariant} for every finite nonempty
$\Lambda_0$.  Such a choice exists.  Otherwise the two alternatives
would yield violations with finite sets $\Lambda_1,\Lambda_2$.
In each chain one of the comparisons holds, so semilinearity would
yield a violation for $\Lambda_1\cup\Lambda_2$ in the current theory.
The union $T^*$ retains the invariant by finitarity of consequence in
an equational class.  Its quotient is a countable chain, since every
pair of terms has been compared.  The invariant says that
$[A]>[p]>[B]$ and preserves every strict inequality between old terms.
The canonical map from $L$ into this quotient is therefore an
embedding.  It preserves $t,f,\bot,\top$ and all operations because
the free algebras and quotients use the full signature.

Enumerate the pairs $a>b$ in a countable chain and perform this
construction successively.  The increasing union fills every old
gap.  Repeat this process countably many times and take the union
again.  Every pair of elements appears together at some stage and
has an element between it at the next stage.  The union is countable,
belongs to $\mathcal V$, and is dense.  If the starting chain is
trivial, its identity embedding suffices.
\end{proof}

Fresh generators may be adjoined to the countable alphabet throughout
this construction.  Consequently, a theory using all variables of
the original alphabet still permits the fresh generator required
in~\eqref{sem:theory-density}.

\subsection{Completion and arbitrary theories}

\begin{lemma}[Standard extension]
\label{sem:standard-extension}
Every nontrivial countable IUL-chain embeds, in the full signature,
into a standard IUL-chain.
\end{lemma}
\begin{proof}
By Lemma~\ref{sem:densification}, it suffices to consider a countable
dense IUL-chain $D$.  Its Dedekind--MacNeille completion $\overline D$
is order-isomorphic to $[0,1]$: $D$ is a countable dense linear order
with a least and a greatest element.

The involutive completion theorem
\cite[Corollary~4.6 of the 2017 author version]{GFSTZ2020}
endows $\overline D$ with an involutive residuated lattice structure.
The inclusion preserves products, residuals and all existing meets
and joins, and the original $f$ remains the cyclic dualizing element.
Multiplication on the completion satisfies
\[
 x\odot y=\bigvee\{a\odot b:a,b\in D,\ a\le x,\ b\le y\}.
\]
This formula and join-density give $t\odot x=x$; hence the monoid
identity is the original $t$.  Its symmetry preserves commutativity.
The original endpoints remain
the least and greatest elements, so the inclusion preserves
$\bot,\top$.  The completed order is a chain.  Hence
$\overline D$ is an IUL-chain in the full signature; transporting
its operations along an order isomorphism with $[0,1]$ proves the
claim.
\end{proof}

Write $T\vdash_{\mathrm{IUL}}A$ for ordinary Hilbert consequence.
The algebraic presentation
of IUL in~\cite{MM2007} yields
\begin{equation}
 T\vdash_{\mathrm{IUL}}A\quad\Longleftrightarrow\quad
 T\models_{\mathcal V}A.
 \label{sem:algebraic-consequence}
\end{equation}
The consequence direction can also be reduced to theorem completeness:
apply~\eqref{sem:local-deduction} to obtain the valid theorem
$\delta\to A$; theorem completeness makes it provable.  From the
finitely many selected premises, the lattice and monoid introduction
principles of IUL derive $\delta$, and modus ponens derives $A$.
Soundness gives the converse.

\begin{theorem}[Strong standard completeness]
\label{sem:standard-completeness}
In a countable propositional language, for every theory $T$ and
formula $A$,
\[
 T\vdash_{\mathrm{IUL}}A
       \quad\Longleftrightarrow\quad
 T\models_{\operatorname{Std}(\mathcal V)}A.
\]
\end{theorem}
\begin{proof}
Soundness is immediate.  If $T\nvdash_{\mathrm{IUL}}A$, then
\eqref{sem:algebraic-consequence} supplies an algebra in
$\mathcal V$ and a valuation designating every member of $T$ but
not $A$.  A chain factor of its subdirect representation witnesses
the failure of $t\le v(A)$; all premise inequalities remain true
in that factor.  Restrict to the subalgebra generated by the values
of all propositional variables and the named constants.  This is a
countable nontrivial IUL-chain and remains a countermodel to the
entire theory.  By Lemma~\ref{sem:standard-extension}, it embeds
into a standard IUL-chain.  Composing the valuation with this
embedding preserves all formula values, all premise inequalities,
and the failure of the conclusion.  Thus
$T\not\models_{\operatorname{Std}(\mathcal V)}A$.
\end{proof}

The theorem includes infinite theories: the countable subalgebra is
generated by the language, not by a finite set of premises.  Taking
$T=\varnothing$ gives theorem completeness with respect to standard
IUL-chains.

\section{Illustrations of the calculus and occurrence notation}
\label{app:illustrations}

\subsection{Independent external contexts}
\label{app:external-contexts}

A hypersequent calculus is called Pottinger-style if its two-premise rules
are in the form of
\[
 \frac{G\mid S'\qquad G\mid S''}{G\mid H'}(II)
\]
and, Avron-style if in the form of
\[
 \frac{G'\mid S'\qquad G''\mid S''}{G'\mid G''\mid H'}(II).
\]
In the viewpoint of Avron-style systems, each application of two-premise
rules contains implicitly applications of $(EC)$ in Pottinger-style
systems, as shown in the following.
\[
 \frac{G\mid S'\qquad G\mid S''}{G\mid H'}(II)
 \qquad\xrightarrow{\text{corresponds to}}\qquad
 \frac{\displaystyle
       \frac{G\mid S'\qquad G\mid S''}{G\mid G\mid H'}(II)}
      {G\mid H'}(EC^*).
\]
Here $(EC^*)$ contracts the two displayed copies of the external context
component by component in the ordinary unlabelled calculus.

The peculiarity of our method is not only to focus on controlling the
role of the external contraction rule in the hypersequent calculus but
also introduce other syntactic manipulations. For example, we label
occurrences of the eigenvariable $p$ introduced by an application of the
density rule in order to be able to trace these occurrences from the
leaves (axioms) of the derivation to the root (the derived hypersequent).

\subsection{Two communication calculations}
\label{app:communication-examples}

Let
\[
 \frac{G'\qquad G''}{G'''}(COM)
 \quad\text{be}\quad
 \frac{p_1\Rightarrow p_1\qquad A\Rightarrow A}
      {A\Rightarrow p_1\mid p_1\Rightarrow A}(COM),
\]
where $G'=S_1=p_1\Rightarrow p_1$;
$G''=S_2=A\Rightarrow A$;
$S_3=A\Rightarrow p_1$;
$S_4=p_1\Rightarrow A$ and $G'''=S_3\mid S_4$.
Then $[S_3]_{G'''}=[S_4]_{G'''}$;
$D_{G'}(S_1)={\Rightarrow t}$;
$D_{G''}(S_2)=A\Rightarrow A$; and
$D(G''')=A\Rightarrow A$.
Thus the corresponding density inference is constructed by
\[
 \frac{\displaystyle
       \frac{A\Rightarrow A}{A,t\Rightarrow A}(t_l)
       \qquad \Rightarrow t}
      {A\Rightarrow A}(CUT).
\]
The inserted occurrence of $t$ in $D_{G'}(S_1)$ is the cut formula.

For a calculation with two output units, put
\begin{align*}
 G_2={}&(p_1,p_2\Rightarrow A\odot A)
          \mid(A\Rightarrow p_1)\mid(A\Rightarrow p_3)
          \mid(p_3,p_4\Rightarrow A\odot A),\\
 S_1={}&B\Rightarrow B,\qquad
 S_2={\Rightarrow p_2,p_4,\neg A\odot\neg A},\\
 S_3={}&{\Rightarrow p_2,B},\qquad
 S_4=B\Rightarrow p_4,\neg A\odot\neg A,
 \end{align*}
and let $G'=S_1$, $G''=G_2\mid S_2$, and
$G'''=G_2\mid S_3\mid S_4$. These are the complete premise and
conclusion hypersequents of the communication instance
\[
 \frac{B\Rightarrow B\qquad
       G_2\mid{\Rightarrow p_2,p_4,\neg A\odot\neg A}}
      {G_2\mid{\Rightarrow p_2,B}
              \mid B\Rightarrow p_4,\neg A\odot\neg A}(COM).
\]
Then
\begin{align*}
 D_{G'}(S_1)&=B\Rightarrow B,\\
 D_{G''}(S_2)&=A,A\Rightarrow A\odot A,\neg A\odot\neg A,A\odot A,\\
 D_{G'''}(S_3)&=A\Rightarrow B,A\odot A,\\
 D_{G'''}(S_4)&=A,B\Rightarrow A\odot A,\neg A\odot\neg A,\\
 D(G''')&=D_{G'''}(S_3)\mid D_{G'''}(S_4).
\end{align*}
Thus the corresponding density inference is constructed by
\[
 \frac{B\Rightarrow B\qquad
       A,A\Rightarrow A\odot A,\neg A\odot\neg A,A\odot A}
      {A\Rightarrow B,A\odot A
          \mid A,B\Rightarrow A\odot A,\neg A\odot\neg A}(COM).
\]
In both calculations, communication acts on the complete density images
of its two premises.

\subsection{Equal sequents with different occurrences}
\label{app:occurrence-example}

The notation $(\neg_r)$ in the following example abbreviates a derivation
using $\neg A=A\to f$:
\[
 \frac{\displaystyle
       \frac{G\mid\Gamma,A\Rightarrow\Delta}
            {G\mid\Gamma,A\Rightarrow f,\Delta}(f_r)}
      {G\mid\Gamma\Rightarrow\neg A,\Delta}(\to_r).
\]
Consider the derivation
\[
 \frac{\displaystyle
       \frac{\displaystyle
         \frac{B\Rightarrow B\qquad A\Rightarrow A}
              {A\Rightarrow B\mid B\Rightarrow A}(COM)
         \qquad
         \frac{B\Rightarrow B\qquad A\Rightarrow A}
              {A\Rightarrow B\mid B\Rightarrow A}(COM)}
        {A\Rightarrow B\mid A\Rightarrow B
                       \mid B,B\Rightarrow A\odot A}(\odot_r)}
      {A\Rightarrow B\mid{\Rightarrow B,\neg A}
                       \mid B,B\Rightarrow A\odot A}(\neg_r).
\]
Call its root $H_1$, its premise $H_2$, the two communication conclusions
$H_4,H_5$, and their respective identity premises $H_8,H_9$ and
$H_{10},H_{11}$. Give every new principal component an identifier
$(h,k)$, where $h$ names its conclusion node and $k$ distinguishes
components introduced at that node. Take $k=0$ when there is only one
principal component. Background components retain their identifiers.
Writing $(S;h,k)$ for a sequent with its identifier, the same derivation
has the following occurrence-labelled form:
\begingroup\small
\[\resizebox{0.96\linewidth}{!}{$\displaystyle
\frac{\displaystyle
       \frac{\displaystyle
         \frac{(B\Rightarrow B;8,0)\qquad(A\Rightarrow A;9,0)}
              {(A\Rightarrow B;4,1)\mid(B\Rightarrow A;4,2)}(COM)
         \qquad
         \frac{(B\Rightarrow B;10,0)\qquad(A\Rightarrow A;11,0)}
              {(A\Rightarrow B;5,1)\mid(B\Rightarrow A;5,2)}(COM)}
        {(A\Rightarrow B;4,1)\mid(A\Rightarrow B;5,1)
                       \mid(B,B\Rightarrow A\odot A;2,0)}(\odot_r)}
      {(A\Rightarrow B;4,1)\mid({\Rightarrow B,\neg A};1,0)
                       \mid(B,B\Rightarrow A\odot A;2,0)}(\neg_r).$}\]
\endgroup
At $H_2$, the two occurrences of $A\Rightarrow B$ have identifiers
$(4,1)$ and $(5,1)$. In particular, the occurrence submultisets
\[
 H'=(A\Rightarrow B;4,1),\qquad
 H''=(A\Rightarrow B;5,1)\mid(B,B\Rightarrow A\odot A;2,0)
\]
satisfy $H_2=H'\mid H''$ and $H'\cap H''=\varnothing$.
Erasing the identifiers makes the two sequent expressions equal; it
does not identify their occurrences in this decomposition.

\section{Major corrections and correspondence with the 2019 paper}
\label{app:correspondence}

All references to the original article in this appendix refer to
Wang~\cite{Wang2019}; page numbers are its printed page numbers.
Unchanged passages are reproduced from that article under the
Creative Commons Attribution 4.0 International licence.
Mathematical glyphs, line breaks, citation keys and cross-references
have been normalized to the present \LaTeX\ conventions.
The main syntactic construction retains its original progression
and its two separation stages. Table~\ref{tab:corrections} identifies the substantive changes.
The labels and numbering in the second column refer to this paper.

The present construction makes the full-history freshness and actual-use
conditions in Lemmas~\ref{den:closure} and~\ref{ext:composition} explicit.
Cases~1 and~2 of the multiple-branch argument are source-exclusion cases
of the uniform two-stage program, not early-return shortcuts. The
strong-density proof additionally gives an explicit finite-code search
for the effective assertion. These changes do not add internal weakening
or alter the order of the five operations in either stage.

\begingroup
\small
\setlength{\tabcolsep}{4pt}
\renewcommand{\arraystretch}{1.18}
\begin{longtable}{@{}>{\raggedright\arraybackslash}p{0.23\textwidth}>{\raggedright\arraybackslash}p{0.25\textwidth}>{\raggedright\arraybackslash}p{0.47\textwidth}@{}}
\caption{Substantive corrections and their relation to Wang (2019).}\label{tab:corrections}\\
\toprule
Original location & Present location & Principal change \\
\midrule
\endfirsthead
\toprule
Original location & Present location & Principal change \\
\midrule
\endhead
\bottomrule
\endfoot

Theorems 1 and 3, pp.~2 and 42; Definition 18, pp.~18--19
& Theorems~\ref{main:theorem1} and~\ref{global:ordinary-density}; Definition~\ref{calc:strict-class}
& The theorem is stated for $\GIUL$. The additional rules of the other calculi named in the original article require separate checks. Cut elimination is applied to ordinary hypothesis-free proofs, not to arbitrary relative derivations. \\

Definitions 1--11, pp.~3--6; Construction 3, p.~24
& Section~\ref{sec:prelim}; Construction~\ref{ext:distinguished-occurrences}
& Component occurrences are distinct from their sequent formulas. Multiset multiplicities, ancestry maps, and the two ends of each label are explicit. Source positions are tree positions, not an arbitrary order on indices. \\

Lemma 3 and preparation Steps 2--4, pp.~14--16
& Lemmas~\ref{prep:prune} and~\ref{prep:unfold}; Definition~\ref{prep:threads}
& External weakening is removed before generalized lattice rules and contraction unfolding. Contractions with a common future focus form one source family. A frozen representative retains its source and permanent positions, even if no live label remains. \\

Definition 18 and Lemma 5, pp.~18--19
& Definitions~\ref{prep:interfaces}, \ref{calc:strict-class}, \ref{prep:protection}; Lemma~\ref{prep:prepared}
& A permitted family of decorated occurrences replaces a fixed literal-copy condition. Complete nodes are closed; binary premises use disjoint labels. Actual contraction requires one common bijection on both ends of the complete closed copies, preserving the stipulated occurrence data. \\

Definitions 19--20 and Lemmas 6--10, pp.~19--23
& Section~\ref{sec:density}
& Closed units are treated as occurrence graphs. Their exponent is $e-v+1$. The communication case uses complete density premises and an explicit graph calculation. The generalized lattice rules are derived in ordinary $\GIUL$ with cut. Independent left- and right-label bijections do not justify contraction. \\

Lemma 11 through Lemma 17, pp.~24--27
& Lemmas~\ref{ext:masks}, \ref{ext:open}, \ref{ext:joint}, \ref{ext:composition}
& Original occurrence masks are distinguished from complete current inputs. Declared cuts remain fixed even when an input is unused. Extraction excludes all declared source regions, carries the actual background once, and supplies legal complete-input substitutions. \\

Construction 5 and Lemmas 18--19, pp.~28--30
& Lemmas~\ref{one:termination}, \ref{one:low}, \ref{batch:finite}
& One old focus may have several current predecessors. A separate finite construction handles all active copies, by induction on antichain size and the source-count vector. Shared lower sources are removed before the private-unit argument; copy multiplicities are counted within the relevant complete-copy history. \\

Lemma 19(iv),(v) and their replacement uses, pp.~30 and 37--40
& Lemma~\ref{batch:scoped-clearing}
& Clearing acts on a specified current submultiset of a whole closed root. Other outstanding occurrences are temporarily protected. Good sources in the control inputs are also temporarily protected before each batch call. Only the marks introduced by that call are released. \\

Theorem 2, pp.~32--33
& Theorem~\ref{stage:separation}
& The inputs are complete currently proved roots, with inherited protected occurrences. The conclusion preserves permitted decorations and excludes the selected source region outside protection. Neither the original literal fixed-root copy clause nor its unrestricted global projection inequality is asserted. \\

Cases 1--3 and Lemmas 24--28, pp.~33--36
& Lemmas~\ref{stage:noncrossing}, \ref{stage:intersection}, \ref{stage:frontier}, \ref{stage:low}, \ref{stage:continuation}
& Crossing is decided by actual retained foci. The intersection assertion concerns principal occurrences of two crossing extractions, not arbitrary complete input backgrounds. Used frontiers, low modules, refined identity boundaries, and finite continuations replace unsupported global projection claims. \\

Stage 1, pp.~35--38
& Section~\ref{stage:first}; Proposition~\ref{stage:first-interface}
& The five operations retain their order. Update records complete roots and full predecessor families. Replace consumes or clears every predecessor of each used focus while protecting the current right background. Source exclusion follows from current ancestry maps and finite scoped clearing. Low and structural modules also return explicit complete roots. \\

Stage 2, pp.~38--40
& Section~\ref{stage:second}
& The same five operations invoke the completed Stage~1 construction with actual current inputs. Only that invocation's right-background marks are discharged. The old right-derivation correspondence proves final exclusion. Empty predecessor families retain an entire proved input. \\

Final verification of Theorem 2, pp.~40--41
& Section~\ref{stage:verification}
& Each stage traverses a fixed finite list of old boundaries. Its inserted local derivations are not re-enqueued. Finite batch elimination and lower-source separation provide the local termination arguments; proof size need not decrease. \\

Lemma 29, pp.~41--42
& Lemma~\ref{den:terminal-recovery}
& Arbitrary permitted terminal decorations are recovered by explicit bound axioms and cut. The opposite endpoint type may be chosen from the original premise even if absent from the current root. External contraction and weakening then restore the exact target multiplicities. \\

Lemma 30 and the main-theorem proof, p.~42
& Lemma~\ref{global:source-empty}; Section~\ref{sec:main}
& The outer induction ranges over subsets of maximal source families and uses complete previously proved roots. Already separated occurrences are protected. Highest remaining sources form the required covering antichain; separation and terminal recovery yield the exact strong-density conclusion. \\

Standard-completeness consequence, p.~3
& Appendix~\ref{app:semantics}
& The passage from theorem density to theory density, countable densification in the full signature, involutive completion and arbitrary-theory consequence is supplied explicitly, using the cited algebraic results. \\

Section 3, pp.~6--13; Appendix A, pp.~44--50
& Section~\ref{sec:example}; Appendix~\ref{app:illustrations}
& The initial example has an explicit proof. Valid auxiliary communication and occurrence examples are retained. Diagrams and author responses that rely on withdrawn fixed-copy or projection assertions are superseded by the complete constructions in Sections~\ref{sec:preparation}--\ref{sec:main}. \\

\end{longtable}
\endgroup

Definitions and valid auxiliary arguments adapted from~\cite{Wang2019}
are identified above. The introduction and the account of formal
verification have been written for the present article. Retained
mathematical material is attributed to its original sources; the
bibliography contains the works cited in this manuscript. Funding,
interests, and author declarations concern the present work alone.

The revised separation statement is used with all of its interface
conditions. The final strong-density conclusion is the exact multiset
conclusion stated in Theorem~\ref{main:theorem1}; it is not conditional
on recovering the original fixed-copy assertion.

\section*{Statements and declarations}

\paragraph{Funding.}
No specific funding was received for this work.

\paragraph{Competing interests.}
The author declares no competing interests.

\paragraph{Author contribution.}
S.-M. Wang is the sole author of this work and is responsible for its
research direction, mathematical claims, and final manuscript.
AI assistance is described below.

\paragraph{Code and data availability.}
The companion distribution \texttt{IUL Lean Formalization v1.0.1}
contains the Lean sources, fixed dependency lock, statement
correspondence documents, reproduction instructions, and recorded
verification logs. It is supplied as the accompanying source archive
\nolinkurl{IUL_Lean_v1.0.1.zip} (Online Resource~1).
This exact release is publicly archived on Zenodo under DOI
\url{https://doi.org/10.5281/zenodo.24747230}. The manuscript revision
and its correspondence report are distributed separately; the v1.0.1
archive is unchanged. No empirical datasets were used.

\paragraph{Use of generative AI.}
ChatGPT (OpenAI) was used to assist with proof exploration, Lean code
development, and manuscript drafting and editing. Claims of machine
verification refer to the Lean checks documented in
Section~\ref{formal:verification}. The author is responsible for the
mathematical content, the interpretation of those checks, and the
final text.


\begin{thebibliography}{99}
\raggedright

\bibitem{MM2007}
G.~Metcalfe and F.~Montagna,
\emph{Substructural fuzzy logics},
The Journal of Symbolic Logic \textbf{72}(3) (2007), 834--864.
\url{https://doi.org/10.2178/jsl/1191333844}.

\bibitem{Wang2019}
S.~M.~Wang,
\emph{A Proof of the Standard Completeness for the Involutive Uninorm Logic},
Symmetry \textbf{11}(4) (2019), article 445.
\url{https://doi.org/10.3390/sym11040445}.

\bibitem{Lean4}
L.~de Moura and S.~Ullrich,
\emph{The Lean 4 theorem prover and programming language},
in: Automated Deduction--CADE~28,
Lecture Notes in Computer Science, vol.~12699,
Springer (2021), pp.~625--635.
\url{https://doi.org/10.1007/978-3-030-79876-5_37}.

\bibitem{IULLean}
S.~M.~Wang,
\emph{IUL Lean Formalization v1.0.1},
Zenodo, software release.
\url{https://doi.org/10.5281/zenodo.24747230}.

\bibitem{Orig11}
G.~Takeuti and T.~Titani,
\emph{Intuitionistic fuzzy logic and intuitionistic fuzzy set theory},
The Journal of Symbolic Logic \textbf{49} (1984), 851--866.
\url{https://doi.org/10.2307/2274139}.

\bibitem{CM2008}
A.~Ciabattoni and G.~Metcalfe,
\emph{Density elimination},
Theoretical Computer Science \textbf{403}(2--3) (2008), 328--346.
\url{https://doi.org/10.1016/j.tcs.2008.05.019}.

\bibitem{MT2017}
G.~Metcalfe and C.~Tsinakis,
\emph{Density revisited},
Soft Computing \textbf{21}(1) (2017), 175--189.
\url{https://doi.org/10.1007/s00500-016-2420-7}.

\bibitem{GFSTZ2020}
J.~Gil-F\'erez, L.~Spada, C.~Tsinakis and H.~Zhou,
\emph{Join-completions of partially ordered algebras},
Annals of Pure and Applied Logic \textbf{171}(10) (2020), article 102842.
\url{https://doi.org/10.1016/j.apal.2020.102842}.
Author version: \emph{Join-completions of ordered algebras} (2017),
\href{https://arxiv.org/abs/1708.04990v1}{arXiv:1708.04990v1}.

\bibitem{Orig12}
A.~Avron,
\emph{A constructive analysis of RM},
The Journal of Symbolic Logic \textbf{52} (1987), 939--951.
\url{https://doi.org/10.2307/2273828}.

\end{thebibliography}
\end{document}